\documentclass[reqno]{amsart}
\usepackage{amsmath}
\usepackage{amsthm}
\usepackage{amssymb}
\usepackage{stmaryrd}
\usepackage{afterpage}
\usepackage{rotating}    
\usepackage{adjustbox}   
\usepackage{booktabs}
\usepackage[utf8]{inputenc}
\usepackage[T1]{fontenc}
\usepackage{lmodern}
\usepackage{eucal}
\pdfoutput=1 
\usepackage[expansion=false]{microtype}
\usepackage{url}
\usepackage{enumitem}
\usepackage{tikz}
\usetikzlibrary{arrows.meta}
\usepackage{tikz-cd}
\usepackage{bbm}
\usepackage{longtable,booktabs}
\usepackage[all]{xy}
\usepackage{leftindex}
\usepackage{float}
\usepackage{caption}

\usepackage[letterpaper, left = 1.5in, right = 1.5in, top = 1.5in, bottom = 1.5in]{geometry}

\usepackage{pdflscape}

\usepackage{hyperref}

\usepackage{xcolor}
\hypersetup{
    colorlinks,
    linkcolor={red!50!black},
    citecolor={blue!50!black},
    urlcolor={blue!80!black}
}
\definecolor{chartgray}{gray}{0.4}
\definecolor{darkcyan}{rgb}{0, 0.7, 0.7}
\definecolor{darkblue}{rgb}{0, 0.65, 0}
\definecolor{truemagenta}{rgb}{1, 0, 1}

\usepackage{graphicx}

\usepackage{lipsum}     
\usepackage{booktabs} 
\usepackage{rotating}
\usepackage{tabularx}

\usepackage[colorinlistoftodos]{todonotes}

\usepackage{aliascnt}
\usepackage[capitalise,nameinlink]{cleveref}
\crefname{section}{Section}{Sections}
\crefname{subsection}{Subsection}{Subsections}

\theoremstyle{definition}
\newtheorem{theorem}{Theorem}[section]

\newaliascnt{prop}{theorem}
\newtheorem{prop}[prop]{Proposition}
\aliascntresetthe{prop}

\crefname{prop}{Proposition}{Propositions}
\Crefname{prop}{Proposition}{Propositions}

\newaliascnt{lemma}{theorem}
\newtheorem{lemma}[lemma]{Lemma}
\aliascntresetthe{lemma}

\crefname{lemma}{Lemma}{Lemmas}
\Crefname{lemma}{Lemma}{Lemmas}

\newaliascnt{cor}{theorem}
\newtheorem{cor}[cor]{Corollary}
\aliascntresetthe{cor}

\crefname{cor}{Corollary}{Corollaries}
\Crefname{cor}{Corollary}{Corollaries}

\newaliascnt{ex}{theorem}

\aliascntresetthe{ex}

\crefname{ex}{Example}{Examples}
\Crefname{ex}{Example}{Examples}

\newtheorem{rmk}[theorem]{Remark}

\newtheorem*{rmk*}{Remark}
\newtheorem*{ex*}{Example}
\newtheorem*{theorem*}{Theorem}
\newtheorem*{defn*}{Definition}
\newtheorem*{question*}{Question}
\newtheorem{thmx}{Theorem}

\crefformat{questionmanual}{#2Question#3}
\Crefformat{questionmanual}{#2Question#3}

\newcommand{\bbZ}{\mathbb{Z}}

\newcommand{\bbF}{\mathbb{F}}

\newcommand{\bbR}{\mathbb{R}}

\newcommand{\bbC}{\mathbb{C}}

\newcommand{\calA}{\mathcal{A}}

\newcommand{\Res}{\operatorname{Res}}

\newcommand{\AF}{\mathrm{AF}}

\newcommand{\Ext}{\operatorname{Ext}}
\newcommand{\Cof}{\operatorname{Cof}}
\newcommand{\coker}{\operatorname{coker}}

\newcommand{\im}{\operatorname{im}}
\renewcommand{\ker}{\operatorname{ker}}

\newcommand{\Th}{\operatorname{Th}}

\newcommand\xqed[1]{%
  \leavevmode\unskip\penalty9999 \hbox{}\nobreak\hfill
  \quad\hbox{#1}}
\newcommand\tqed{\xqed{$\triangleleft$}}

\makeatletter
\DeclareRobustCommand{\tvdots}{%
  \vbox{\baselineskip4\p@\lineskiplimit\bbZ@\kern0\p@\hbox{.}\hbox{.}\hbox{.}}}
\makeatother

\makeatletter
\@namedef{subjclassname@2020}{\textup{2020} Mathematics Subject Classification}
\makeatother

\makeatletter
\newcommand{\raisemath}[1]{\mathpalette{\raisem@th{#1}}}
\newcommand{\raisem@th}[3]{\raisebox{#1}{$#2#3$}}
\makeatother

\begin{document}

\title[Arbitrarily long differentials in the $C_2$-equivariant and $\mathbb R$-motivic Adams SS]{Differentials of arbitrary length in the $C_2$-equivariant and $\mathbb R$-motivic Adams spectral sequences}

\author[H.~Kong]{Hana Jia Kong}
\address{School of Mathematical Sciences, Zhejiang University, Hangzhou, China}
\email{hana.jia.kong@gmail.com}

\author[S.~Ma]{Sihao Ma}
\address{Department of Mathematics, UCLA, Los Angeles, CA 90095-1555, USA}
\email{masihao@math.ucla.edu}

\author[Z.~Xu]{Zhouli Xu}
\address{Department of Mathematics, UCLA, Los Angeles, CA 90095-1555, USA}
\email{xuzhouli@ucla.edu}

\author[S.~Zhang]{Shangjie Zhang}
\address{Department of Mathematics, University of Washington, Seattle, WA 98195, USA}
\email{sjzh@uw.edu}

\begin{abstract}
  We determine the $RO(C_2)$-graded Hurewicz image of the connective $C_2$ equivariant real $K$-theory $ko_{C_2}$.

  Moreover, for every $f\geq 1$ and every $r\geq 2$, we show that there exist nonzero $d_r$ differentials originating in filtration $f$ in the genuine $C_2$-equivariant, the Borel $C_2$-equivariant, and the $\bbR$-motivic Adams spectral sequences. This extends the filtration-$0$ result of~\cite{gllmwxyz2026hurewicz}.
\end{abstract}

\maketitle

\tableofcontents

\section{Introduction}
At the prime 2, the Adams spectral sequence \cite{adams1958AdamsSS}
\[E_2^{s,f}=\Ext_\calA^{s, f}(\bbF_2, \bbF_2)\implies (\pi_s)_2^\wedge\] is a fundamental tool for computing the stable homotopy groups of the spheres. Recent advances by \cite{isaksenwangxu2023stable, burklundisaksenxu2024, linwangxu2025lastkervaire} have extended the knowledge of the spectral sequence up to 90 and beyond. 

Equivariantly, the study of the $C_2$-equivariant stable stems dates back to Bredon \cite{bredon1967equivariant,bredon1968equivariant} and Araki--Iriye \cite{arakiiriye1982equivariant}. There are also two types of Adams spectral sequences that systematically compute the $RO(C_2)$-graded equivariant stable stems: the Borel Adams spectral sequence \cite{greenlees1990borelhomology} and the genuine Adams spectral sequence \cite{hukriz2001real, guillouisaksen2024c2}. 

In this paper, we establish the following surprising phenomena in both $C_2$-equivariant Adams spectral sequences. Throughout, we work $2$-completely.

\begin{thmx}\label{thm:mainarbitrary}
    For \emph{every} $r\geq 2$ and \emph{every} $f\geq 1$, there exist nontrivial $d_r$-differentials supported by filtration-$f$ elements in both the genuine and the Borel $C_2$-equivariant Adams spectral sequences of the sphere. \tqed
\end{thmx}

Together with the filtration-$0$ result of \cite{gllmwxyz2026hurewicz}, \cref{thm:mainarbitrary} implies the existence of differentials of arbitrary length at all filtrations in the \emph{genuine} $C_2$-equivariant Adams spectral sequence.

As there is a close relationship between the genuine $C_2$-equivariant Adams spectral sequence and the Adams spectral sequence in the $\bbR$-motivic homotopy category \cite{guillouhillisaksenravenel2020cohomology,belmontguillouisaksen2021c2}, we also prove an analogous arbitrarily-long-differential phenomenon in the $\bbR$-motivic Adams spectral sequence at positive Adams filtration.

\begin{thmx}\label{thm:mainrmotivicdiff}
    For \emph{every} $r\geq 2$ and \emph{every} $f\geq 1$, there exist nontrivial $d_r$-differentials supported by filtration-$f$ elements in the $\bbR$-motivic Adams spectral sequence of the sphere. \tqed
\end{thmx}

\subsection{Previous results about $C_2$-equivariant Adams spectral sequences}

In \cite{greenlees1988stable, greenlees1990borelhomology},
Greenlees first developed the Borel Adams spectral sequence
\[\leftindex^{h}E_2^{s,f,w} = \Ext_{\calA^h}^{s,f,w}({H\bbF_2}^h_{*, *}, {H\bbF_2}^h_{*, *})\implies (\pi_{s,w}^{C_2})^\wedge_2, \]
which converges to the $2$-completed $C_2$-equivariant stable stems. Here $s$ is the stem, $f$ the Adams filtration, $w$ the weight, and $s-w$ the coweight. Szymik computed this spectral sequence for $-1\leq w\leq 1$ and $0\leq s-w \leq 13$, and in particular, there are no Adams differentials in this range \cite{szymik2007equivariant}. In \cite{balderramaculverquigley2025motivic}, Balderrama, Culver, and Quigley have determined all permanent cycles of filtration $1$; on the other hand, except for $d_2$-differentials, their result does not generally specify the length of differentials supported by the remaining classes.

The genuine $C_2$-equivariant Adams spectral sequence is based on the Eilenberg--MacLane spectrum $H\underline{\bbF_2}$. Its $E_2$-page is computed from the equivariant dual Steenrod algebra of Hu--Kriz
\cite{hukriz2001real}:
\[
    \leftindex^{C_2}E_2^{s,f,w}
    =\Ext_{\calA^{C_2}}^{s,f,w}
    ({H\underline{\bbF_2}}_{*,*},{H\underline{\bbF_2}}_{*,*})
    \implies (\pi_{s,w}^{C_2})^\wedge_2.
\]
By Lin's theorem \cite{lin1980on}, the genuine and Borel Adams spectral sequences have the same abutment after $2$-completion, although their Adams filtrations need not agree. The second author gave a detailed comparison of both spectral sequences with the classical Adams spectral sequences of stunted real projective spectra \cite{ma2026borel}. Guillou and Isaksen used the genuine $C_2$-Adams spectral sequence to compute the $C_2$-stable stems for $0\leq s\leq25$ and $-9\leq s-w\leq7$ \cite{guillouisaksen2024c2}. The longest differentials appearing in their computations are $d_4$-differentials.

The genuine $C_2$-equivariant Adams spectral sequence has a close connection with the $\bbR$-motivic Adams spectral sequence
\[\leftindex^{\bbR}E_2^{s, f, w}=\Ext_{\calA^{\bbR}}^{s,f,w}({H\bbF_2}^\bbR_{*, *}, {H\bbF_2}^\bbR_{*, *})\implies (\pi_{s,w}^\bbR)^\wedge_2.\]
In fact, not only is $\leftindex^{\bbR}E_2^{s, f, w}$ a direct summand of $\leftindex^{C_2}E_2^{s, f, w}$ \cite{guillouhillisaksenravenel2020cohomology}, but the two spectral sequences are isomorphic in the range $2w-s < 5$, except when $(s,w)=(0,2)$ \cite{belmontguillouisaksen2021c2}. Dugger--Isaksen \cite{duggerisaksen2010motivic, duggerisaksen2017low} computed the $\bbR$-motivic Adams spectral sequence up to coweight $s-w\leq 3$, and later Belmont--Isaksen \cite{belmontisaksen2020rmotivic} extended this computation to $s-w\leq 11$ and determined the Adams differentials through $s-w\leq 12$. The longest differentials in that range are $d_3$-differentials. As in the Borel case, Balderrama, Culver, and Quigley fully determined the permanent cycles of the $\bbR$-motivic Adams spectral sequence at filtration $1$, plus all $d_2$-differentials supported by filtration-$1$ classes \cite{balderramaculverquigley2025motivic}.

In summary, the lengths of explicitly known nonzero differentials in these three Adams spectral sequences are summarized in \cref{table:knowndiff}.

\begin{table}[ht]
    \centering
    \begin{tabular}{@{}llll@{}}
        \toprule
        Adams spectral sequence
        & Differential lengths
        & Known source filtrations $f$
        & References \\
        \midrule

        Borel $C_2$-equivariant
        & $d_2$ & $1$
        & \cite{balderramaculverquigley2025motivic} \\

        \midrule

        Genuine $C_2$-equivariant
        & $d_2$ & $1,3,4,5,6,7,8,9,10$
        & \cite{guillouisaksen2024c2} \\

        & $d_3$ & $2,5,6,8$
        & \cite{guillouisaksen2024c2} \\

        & $d_3$ & $7$
        & \cite{belmontisaksen2020rmotivic}\\

        & $d_4$ & $6$
        & \cite{guillouisaksen2024c2} \\

        \midrule

        $\bbR$-motivic
        & $d_2$ & $1,3,4,5,7,8$
        & \cite{belmontisaksen2020rmotivic} \\

        & $d_3$ & $2,6,7$
        & \cite{belmontisaksen2020rmotivic} \\

        \bottomrule
    \end{tabular}
    \caption{Lengths and filtrations of known explicit nonzero differentials}
    \label{table:knowndiff}
\end{table}

In the recent work \cite{gllmwxyz2026hurewicz}, the authors proved that in the genuine $C_2$-equivariant Adams spectral sequence, there exist nontrivial $d_r$-differentials supported by filtration-$0$ elements for \emph{any} $r\geq 2$. Classically, the $0$-line of the Adams spectral sequence of the sphere consists only of the unit, which is a permanent cycle and detects the identity map. By contrast, in the genuine $C_2$-equivariant Adams spectral sequence, filtration-$0$ classes already support nontrivial differentials, and the lengths of the differentials can be arbitrary.

In this paper, we upgrade the phenomenon of differentials of arbitrary length to arbitrary positive filtration in \emph{all} three spectral sequences mentioned above.

\cref{thm:mainarbitrary} demonstrates the existence of arbitrarily long differentials not only at filtration 0, but also at each positive filtration. This behavior of the $C_2$-equivariant Adams spectral sequence contrasts drastically with the classical case, since, for example, there are no differentials longer than $d_2$ supported at filtration 1 classically. Moreover, \cref{thm:mainrmotivicdiff} shows an exotic phenomenon for the $\bbR$-motivic Adams spectral sequence, which is very different from the $\bbC$-motivic case \cite{isaksenwangxu2023stable}: by comparing with the classical case, there are no $\bbC$-motivic Adams differentials longer than $d_2$ supported at filtration 1 either; on the other hand, there do exist arbitrarily long differentials $\bbC$-motivically by considering the image-of-$J$ tower, but this does not hold at any Adams filtration.

\cref{thm:mainarbitrary} follows as a corollary of \cref{thm:mainarbitrarylongdiff}, which specifies the explicit sources of certain genuine $C_2$-equivariant Adams $d_r$-differentials for each $r\geq 2$. A key step in the proof of \cref{thm:mainarbitrarylongdiff} uses the systematic correspondence between the genuine $C_2$-equivariant Adams spectral sequence and the classical Adams spectral sequences of stunted real projective spectra by the second author \cite{ma2026borel}. Similar to the filtration-$0$ case in \cite{gllmwxyz2026hurewicz} where these arbitrarily long differentials are discovered by studying the $RO(C_2)$-graded $H\underline{\bbF_2}$-Hurewicz image, the candidates supporting these arbitrarily long differentials in \cref{thm:mainarbitrary} are suggested by computing the $RO(C_2)$-graded Hurewicz image of $ko_{C_2}$, the connective $C_2$-equivariant real $K$-theory \cite{guillouhillisaksenravenel2020cohomology}. In particular, we also fully determine the $RO(C_2)$-graded $ko_{C_2}$-Hurewicz image.

\subsection{The equivariant Hurewicz image}\label{sec:subsec1}

For a genuine $C_2$-equivariant ring spectrum $E$, the image of the $RO(C_2)$-graded Hurewicz map
\[
    \iota_E:\pi_{s,w}^{C_2}S^0\longrightarrow\pi_{s,w}^{C_2}E,
\]
records the stable maps between representation spheres that
are detected by $E$-homology. We use the bi-grading $(s, w)$ to indicate the $RO(C_2)$-degree $(s-w)+w\sigma$. We refer to $s$ as the \textit{stem}, $w$ as the \textit{weight}, and $s-w$ as the \textit{coweight}. In \cite{gllmwxyz2026hurewicz}, the authors determine the $RO(C_2)$-graded Hurewicz images of $H\underline{\bbF_2}$, $H\underline{\bbZ}$, and $H\underline A$, and in a subsequent work \cite{mashixuyangzhang2026kr}, the $RO(C_2)$-graded Hurewicz image of Atiyah's real $K$-theory $k\bbR$ is computed. 

\begin{figure}[!p]
    \centering
    \begin{tikzpicture}
        [
		>=stealth,
		label distance=0.00001cm,
		label position=below,
		every label/.style={
			inner sep=0,
			scale=0.7},
		every path/.style={very thin},
		dot/.style={circle,
			inner sep=0,
			minimum size=0.15cm,
			scale=0.44},
		sq/.style={rectangle, 
			inner sep=0,
			draw={chartgray},
			minimum size=0.1cm,
			scale=0.44*2},
            tri/.style={triangle, 
			inner sep=0,
			draw={chartgray},
			minimum size=0.1cm,
			scale=0.44*2},
		tau0/.style={
			draw={gray!70},
			fill={gray!70}},
		tau1/.style={
			draw={red},
			fill={red}},
		tau2/.style={
			draw={blue},
			fill={blue}},
		tau3/.style={
			draw={darkgreen},
			fill={darkgreen}},
		tau4/.style={
			draw={gray},
			fill={gray}},
		tau6/.style={
			draw={purple},
			fill={purple}},
		tau9/.style={
			draw={purple},
			fill={purple}},
		tau11/.style={
			draw={purple},
			fill={purple}},
		tauextn/.style={draw={truemagenta}},
		tau2extn/.style={draw={orange}},
		tau3extn/.style={draw={orange}},
		tau4extn/.style={draw={orange}},
		tau5extn/.style={draw={orange}},
		tau6extn/.style={draw={orange}},
		cl/.style={},
		mot/.style={},
		tower/.style={-{Stealth}},
		h0/.style={draw={chartgray}},
		h1/.style={draw={chartgray}},
		h2/.style={draw={chartgray}},
		d1/.style={draw={red}},
		d2/.style={draw={blue}},
		d3/.style={draw={darkgreen}},
		d4/.style={draw={darkgreen}},
		d5/.style={draw={blue}},
		d7/.style={draw={orange}},
		d8/.style={draw={red}},
		d9/.style={draw={orange}},
		d12/.style={draw={brown}},
		d13/.style={draw={truemagenta}},
            d17/.style={draw={blue}},
		d23/.style={draw={darkgreen}},
		h0tower/.style={draw={gray}, tower},
		h1tower/.style={draw={red}, tower},
		h1graytower/.style={draw={gray}, tower}]

        \begin{scope}

        \draw[step=1cm, black!20, very thin] (0, 4) grid (12,0);
			\foreach \x  in {0,2, ..., 24}
				\draw (\x/2, -0.6) node[scale=0.7]{\x};
			\foreach \y in {0, 2,..., 8}
				\draw (-0.6, \y/2) node[scale=0.7]{\y};

            \draw (0.7, 3.5) node[scale=0.7]{$\bullet\mathbb F_2[\tau^8]/\tau^\infty$};

        \draw (0, 0) node[scale=0.8, label={$\frac{\theta}{\tau^3}$}]{$\bullet$}; 
		\foreach \x in {0, ..., 3}
            \draw (\x/2, 0) node[scale=0.8]{$\color{blue}\bullet$};
        \foreach \x in {4, ..., 15}
            \draw (\x/2, 0) node[scale=0.8]{$\color{gray!70}\bullet$};
        \foreach \x in {0, ..., 5}
            \draw (0.5+\x/2, 0.5) node[scale=0.8]{$\color{blue}\bullet$};
        \foreach \x in {6, ..., 15}
            \draw (0.5+\x/2, 0.5) node[scale=0.8]{$\color{gray!70}\bullet$};
        \foreach \x in {0, ..., 6}
            \draw (1+\x/2, 1) node[scale=0.8]{$\color{blue}\bullet$};
        \foreach \x in {7, ..., 15}
            \draw (1+\x/2, 1) node[scale=0.8]{$\color{gray!70}\bullet$};          
        \foreach \x in {1, ..., 6}
            \draw (1.5+\x/2, 1.5) node[scale=0.8]{$\color{blue}\bullet$};
        \foreach \x in {7, ..., 15}
            \draw (1.5+\x/2, 1.5) node[scale=0.8]{$\color{gray!70}\bullet$};       
        \foreach \x in {4, ..., 7}
            \draw (2+\x/2, 2) node[scale=0.8]{$\color{blue}\bullet$};
        \foreach \x in {8,...,15}
            \draw (2+\x/2, 2) node[scale=0.8]{$\color{gray!70}\bullet$};
            
        \foreach \x in {4, ..., 10}
            \draw (2.5+\x/2, 2.5) node[scale=0.8]{$\color{blue}\bullet$};
        \foreach \x in {11, ..., 15}
            \draw (2.5+\x/2, 2.5) node[scale=0.8]{$\color{gray!70}\bullet$};
            
        \foreach \x in {4, ..., 10}
            \draw (3+\x/2, 3) node[scale=0.8]{$\color{blue}\bullet$};
        \foreach \x in {11, ..., 15}
            \draw (3+\x/2, 3) node[scale=0.8]{$\color{gray!70}\bullet$};
        \foreach \x in {5, ..., 10}
            \draw (3.5+\x/2, 3.5) node[scale=0.8]{$\color{blue}\bullet$};
        \foreach \x in {11, ..., 15}
            \draw (3.5+\x/2, 3.5) node[scale=0.8]{$\color{gray!70}\bullet$};
        \foreach \x in {8, ..., 11}
            \draw (4+\x/2, 4) node[scale=0.8]{$\color{blue}\bullet$};
        \foreach \x in {12,..., 15}
            \draw (4+\x/2, 4) node[scale=0.8]{$\color{gray!70}\bullet$};

        \foreach \x in {0, ..., 8}
            \draw[tau0, tower, line width=0.6pt] (7.5+\x/2, \x/2) --(7.9+\x/2, \x/2);

        \foreach \x in {0,...,2}
            \draw[tau2, line width=0.6pt]
                (\x/2, 0) -- (0.5+\x/2, 0);
        \foreach \x in {3,...,14}
            \draw[tau0, line width=0.6pt]
                (\x/2, 0) -- (0.5+\x/2, 0);
        \foreach \x in {0,...,4}
            \draw[tau2, line width=0.6pt]
                (0.5+\x/2, 0.5) -- (1+\x/2, 0.5);
        \foreach \x in {5,...,14}
            \draw[tau0,line width=0.6pt]
                (0.5+\x/2, 0.5) -- (1+\x/2, 0.5);
        \foreach \x in {0,...,5}
            \draw[tau2, line width=0.6pt]
                (1+\x/2, 1) -- (1.5+\x/2, 1);
        \foreach \x in {6,...,14}
            \draw[tau0,line width=0.6pt]
                (1+\x/2, 1) -- (1.5+\x/2, 1);
        \foreach \x in {1,...,5}
            \draw[tau2, line width=0.6pt]
                (1.5+\x/2, 1.5) -- (2+\x/2, 1.5);
        \foreach \x in {6,...,14}
            \draw[tau0,line width=0.6pt]
                (1.5+\x/2, 1.5) -- (2+\x/2, 1.5);
        \foreach \x in {4,...,6}
            \draw[tau2, line width=0.6pt]
                (2+\x/2, 2) -- (2.5+\x/2, 2);
        \foreach \x in {7,...,14}
            \draw[tau0,line width=0.6pt]
                (2+\x/2, 2) -- (2.5+\x/2, 2);
        \foreach \x in {4,...,9}
            \draw[tau2, line width=0.6pt]
                (2.5+\x/2, 2.5) -- (3+\x/2, 2.5);
        \foreach \x in {10,...,14}
            \draw[tau0,line width=0.6pt]
                (2.5+\x/2, 2.5) -- (3+\x/2, 2.5);
        \foreach \x in {4,...,9}
            \draw[tau2, line width=0.6pt]
                (3+\x/2, 3) -- (3.5+\x/2, 3);
        \foreach \x in {10,...,14}
            \draw[tau0,line width=0.6pt]
                (3+\x/2, 3) -- (3.5+\x/2, 3);
        \foreach \x in {5,...,9}
            \draw[tau2, line width=0.6pt]
                (3.5+\x/2, 3.5) -- (4+\x/2, 3.5);
        \foreach \x in {10,...,14}
            \draw[tau0,line width=0.6pt]
                (3.5+\x/2, 3.5) -- (4+\x/2, 3.5);
        \foreach \x in {8,...,10}
            \draw[tau2, line width=0.6pt]
                (4+\x/2, 4) -- (4.5+\x/2, 4);
        \foreach \x in {11,...,14}
            \draw[tau0,line width=0.6pt]
                (4+\x/2, 4) -- (4.5+\x/2, 4);

        \foreach \x in {0, 1}
            \draw[tau2, line width=0.6pt]
                (\x/2, \x/2) -- (0.5+\x/2, 0.5+\x/2);
        \foreach \x in {0, ..., 2}
            \draw[tau2, line width=0.6pt]
                (0.5+\x/2, \x/2) -- (1+\x/2, 0.5+\x/2);
        \foreach \x in {0, ..., 2}
            \draw[tau2, line width=0.6pt]
                (1+\x/2, \x/2) -- (1.5+\x/2, 0.5+\x/2);
        \foreach \x in {0, ..., 2}
            \draw[tau2, line width=0.6pt]
                (1.5+\x/2, \x/2) -- (2+\x/2, 0.5+\x/2);
        \foreach \x in {0}
            \draw[tau0,line width=0.6pt]
                (2+\x/2, \x/2) -- (2.5+\x/2, 0.5+\x/2);
        \foreach \x in {1, ..., 5}
            \draw[tau2, line width=0.6pt]
                (2+\x/2, \x/2) -- (2.5+\x/2, 0.5+\x/2);
        \foreach \x in {0}
            \draw[tau0,line width=0.6pt]
                (2.5+\x/2, \x/2) -- (3+\x/2, 0.5+\x/2);
        \foreach \x in {1, ..., 6}
            \draw[tau2, line width=0.6pt]
                (2.5+\x/2, \x/2) -- (3+\x/2, 0.5+\x/2);
        \foreach \x in {0, ..., 1}
            \draw[tau0,line width=0.6pt]
                (3+\x/2, \x/2) -- (3.5+\x/2, 0.5+\x/2);
        \foreach \x in {2, ..., 6}
            \draw[tau2, line width=0.6pt]
                (3+\x/2, \x/2) -- (3.5+\x/2, 0.5+\x/2);
        \foreach \x in {0, ..., 3}
            \draw[tau0,line width=0.6pt]
                (3.5+\x/2, \x/2) -- (4+\x/2, 0.5+\x/2);
        \foreach \x in {4, ..., 6}
            \draw[tau2, line width=0.6pt]
                (3.5+\x/2, \x/2) -- (4+\x/2, 0.5+\x/2);
        \foreach \x in {0, ..., 4}
            \draw[tau0,line width=0.6pt]
                (4+\x/2, \x/2) -- (4.5+\x/2, 0.5+\x/2);
        \foreach \x in {5, ..., 7}
            \draw[tau2, line width=0.6pt]
                (4+\x/2, \x/2) -- (4.5+\x/2, 0.5+\x/2);
        \foreach \x in {0, ..., 4}
            \draw[tau0,line width=0.6pt]
                (4.5+\x/2, \x/2) -- (5+\x/2, 0.5+\x/2);
        \foreach \x in {5, ..., 7}
            \draw[tau2, line width=0.6pt]
                (4.5+\x/2, \x/2) -- (5+\x/2, 0.5+\x/2);
        \foreach \x in {0, ..., 4}
            \draw[tau0,line width=0.6pt]
                (5+\x/2, \x/2) -- (5.5+\x/2, 0.5+\x/2);
        \foreach \x in {5, ..., 7}
            \draw[tau2, line width=0.6pt]
                (5+\x/2, \x/2) -- (5.5+\x/2, 0.5+\x/2);
        \foreach \x in {0, ..., 7}
            \draw[tau0,line width=0.6pt]
                (5.5+\x/2, \x/2) -- (6+\x/2, 0.5+\x/2);
        \foreach \x in {0, ..., 7}
            \draw[tau0,line width=0.6pt]
                (6+\x/2, \x/2) -- (6.5+\x/2, 0.5+\x/2);
        \foreach \x in {0, ..., 7}
            \draw[tau0,line width=0.6pt]
                (6.5+\x/2, \x/2) -- (7+\x/2, 0.5+\x/2);
        \foreach \x in {0, ..., 7}
            \draw[tau0,line width=0.6pt]
                (7+\x/2, \x/2) -- (7.5+\x/2, 0.5+\x/2);
        \foreach \x in {0, ..., 7}
            \draw[tau0,line width=0.6pt]
                (7.5+\x/2, \x/2) -- (8+\x/2, 0.5+\x/2);

        \draw (1.3, 4.2) node[scale=0.7]{$E^{NC}_\infty$, $cw\equiv 3 \pmod 8$};

        \end{scope}

        \begin{scope}[shift={(0,-6.5)}]

        \draw[step=1cm, black!20, very thin] (0, 4) grid (12,0);
			\foreach \x  in {0,2, ..., 24}
				\draw (\x/2, -0.6) node[scale=0.7]{\x};
			\foreach \y in {0, 2,..., 8}
				\draw (-0.6, \y/2) node[scale=0.7]{\y};

            \draw (0.7, 3.5) node[scale=0.7]{$\bullet\mathbb F_2[\tau^{16}]/\tau^\infty$};

        \draw (0, 0) node[scale=0.8, label={$\frac{\theta}{\tau^7}$}]{$\bullet$}; 
		\foreach \x in {0, ..., 7}
            \draw (\x/2, 0) node[scale=0.8]{$\color{blue}\bullet$};
        \foreach \x in {8, ..., 15}
            \draw (\x/2, 0) node[scale=0.8]{$\color{gray!70}\bullet$};
        \foreach \x in {0, ..., 7}
            \draw (0.5+\x/2, 0.5) node[scale=0.8]{$\color{blue}\bullet$};
        \foreach \x in {8, ..., 15}
            \draw (0.5+\x/2, 0.5) node[scale=0.8]{$\color{gray!70}\bullet$};
        \foreach \x in {0, ..., 7}
            \draw (1+\x/2, 1) node[scale=0.8]{$\color{blue}\bullet$};
        \foreach \x in {8, ..., 15}
            \draw (1+\x/2, 1) node[scale=0.8]{$\color{gray!70}\bullet$};          
        \foreach \x in {1, ..., 8}
            \draw (1.5+\x/2, 1.5) node[scale=0.8]{$\color{blue}\bullet$};
        \foreach \x in {9, ..., 15}
            \draw (1.5+\x/2, 1.5) node[scale=0.8]{$\color{gray!70}\bullet$};       
        \foreach \x in {4, ..., 11}
            \draw (2+\x/2, 2) node[scale=0.8]{$\color{blue}\bullet$};
        \foreach \x in {12,...,15}
            \draw (2+\x/2, 2) node[scale=0.8]{$\color{gray!70}\bullet$};
            
        \foreach \x in {4, ..., 11}
            \draw (2.5+\x/2, 2.5) node[scale=0.8]{$\color{blue}\bullet$};
        \foreach \x in {12, ..., 15}
            \draw (2.5+\x/2, 2.5) node[scale=0.8]{$\color{gray!70}\bullet$};
            
        \foreach \x in {4, ..., 11}
            \draw (3+\x/2, 3) node[scale=0.8]{$\color{blue}\bullet$};
        \foreach \x in {12, ..., 15}
            \draw (3+\x/2, 3) node[scale=0.8]{$\color{gray!70}\bullet$};
        \foreach \x in {5, ..., 12}
            \draw (3.5+\x/2, 3.5) node[scale=0.8]{$\color{blue}\bullet$};
        \foreach \x in {13, ..., 15}
            \draw (3.5+\x/2, 3.5) node[scale=0.8]{$\color{gray!70}\bullet$};
        \foreach \x in {8, ..., 15}
            \draw (4+\x/2, 4) node[scale=0.8]{$\color{blue}\bullet$};

        \foreach \x in {0, ..., 8}
            \draw[tau0, tower, line width=0.6pt] (7.5+\x/2, \x/2) --(7.9+\x/2, \x/2);

        \foreach \x in {0,...,6}
            \draw[tau2, line width=0.6pt]
                (\x/2, 0) -- (0.5+\x/2, 0);
        \foreach \x in {7,...,14}
            \draw[tau0, line width=0.6pt]
                (\x/2, 0) -- (0.5+\x/2, 0);
        \foreach \x in {0,...,6}
            \draw[tau2, line width=0.6pt]
                (0.5+\x/2, 0.5) -- (1+\x/2, 0.5);
        \foreach \x in {7,...,14}
            \draw[tau0,line width=0.6pt]
                (0.5+\x/2, 0.5) -- (1+\x/2, 0.5);
        \foreach \x in {0,...,6}
            \draw[tau2, line width=0.6pt]
                (1+\x/2, 1) -- (1.5+\x/2, 1);
        \foreach \x in {7,...,14}
            \draw[tau0,line width=0.6pt]
                (1+\x/2, 1) -- (1.5+\x/2, 1);
        \foreach \x in {1,...,7}
            \draw[tau2, line width=0.6pt]
                (1.5+\x/2, 1.5) -- (2+\x/2, 1.5);
        \foreach \x in {8,...,14}
            \draw[tau0,line width=0.6pt]
                (1.5+\x/2, 1.5) -- (2+\x/2, 1.5);
        \foreach \x in {4,...,10}
            \draw[tau2, line width=0.6pt]
                (2+\x/2, 2) -- (2.5+\x/2, 2);
        \foreach \x in {11,...,14}
            \draw[tau0,line width=0.6pt]
                (2+\x/2, 2) -- (2.5+\x/2, 2);
        \foreach \x in {4,...,10}
            \draw[tau2, line width=0.6pt]
                (2.5+\x/2, 2.5) -- (3+\x/2, 2.5);
        \foreach \x in {11,...,14}
            \draw[tau0,line width=0.6pt]
                (2.5+\x/2, 2.5) -- (3+\x/2, 2.5);
        \foreach \x in {4,...,10}
            \draw[tau2, line width=0.6pt]
                (3+\x/2, 3) -- (3.5+\x/2, 3);
        \foreach \x in {11,...,14}
            \draw[tau0,line width=0.6pt]
                (3+\x/2, 3) -- (3.5+\x/2, 3);
        \foreach \x in {5,...,11}
            \draw[tau2, line width=0.6pt]
                (3.5+\x/2, 3.5) -- (4+\x/2, 3.5);
        \foreach \x in {12,...,14}
            \draw[tau0,line width=0.6pt]
                (3.5+\x/2, 3.5) -- (4+\x/2, 3.5);
        \foreach \x in {8,...,14}
            \draw[tau2, line width=0.6pt]
                (4+\x/2, 4) -- (4.5+\x/2, 4);

        \foreach \x in {0, 1}
            \draw[tau2, line width=0.6pt]
                (\x/2, \x/2) -- (0.5+\x/2, 0.5+\x/2);
        \foreach \x in {0, ..., 2}
            \draw[tau2, line width=0.6pt]
                (0.5+\x/2, \x/2) -- (1+\x/2, 0.5+\x/2);
        \foreach \x in {0, ..., 2}
            \draw[tau2, line width=0.6pt]
                (1+\x/2, \x/2) -- (1.5+\x/2, 0.5+\x/2);
        \foreach \x in {0, ..., 2}
            \draw[tau2, line width=0.6pt]
                (1.5+\x/2, \x/2) -- (2+\x/2, 0.5+\x/2);
        \foreach \x in {0, ..., 5}
            \draw[tau2, line width=0.6pt]
                (2+\x/2, \x/2) -- (2.5+\x/2, 0.5+\x/2);
        
        \foreach \x in {0, ..., 6}
            \draw[tau2, line width=0.6pt]
                (2.5+\x/2, \x/2) -- (3+\x/2, 0.5+\x/2);
        \foreach \x in {0, ..., 6}
            \draw[tau2, line width=0.6pt]
                (3+\x/2, \x/2) -- (3.5+\x/2, 0.5+\x/2);
        \foreach \x in {0, ..., 6}
            \draw[tau2, line width=0.6pt]
                (3.5+\x/2, \x/2) -- (4+\x/2, 0.5+\x/2);
        \foreach \x in {0, ..., 2}
            \draw[tau0,line width=0.6pt]
                (4+\x/2, \x/2) -- (4.5+\x/2, 0.5+\x/2);
        \foreach \x in {3, ..., 7}
            \draw[tau2, line width=0.6pt]
                (4+\x/2, \x/2) -- (4.5+\x/2, 0.5+\x/2);
        \foreach \x in {0, ..., 3}
            \draw[tau0,line width=0.6pt]
                (4.5+\x/2, \x/2) -- (5+\x/2, 0.5+\x/2);
        \foreach \x in {4, ..., 7}
            \draw[tau2, line width=0.6pt]
                (4.5+\x/2, \x/2) -- (5+\x/2, 0.5+\x/2);
        \foreach \x in {0, ..., 3}
            \draw[tau0,line width=0.6pt]
                (5+\x/2, \x/2) -- (5.5+\x/2, 0.5+\x/2);
        \foreach \x in {4, ..., 7}
            \draw[tau2, line width=0.6pt]
                (5+\x/2, \x/2) -- (5.5+\x/2, 0.5+\x/2);
        \foreach \x in {0, ..., 3}
            \draw[tau0,line width=0.6pt]
                (5.5+\x/2, \x/2) -- (6+\x/2, 0.5+\x/2);
        \foreach \x in {4,...,7}
            \draw[tau2, line width=0.6pt]
                (5.5+\x/2, \x/2) -- (6+\x/2, 0.5+\x/2);
        \foreach \x in {0, ..., 6}
            \draw[tau0,line width=0.6pt]
                (6+\x/2, \x/2) -- (6.5+\x/2, 0.5+\x/2);
        \foreach \x in {7}
            \draw[tau2, line width=0.6pt]
                (6+\x/2, \x/2) -- (6.5+\x/2, 0.5+\x/2);
        \foreach \x in {0, ..., 7}
            \draw[tau0,line width=0.6pt]
                (6.5+\x/2, \x/2) -- (7+\x/2, 0.5+\x/2);
        \foreach \x in {0, ..., 7}
            \draw[tau0,line width=0.6pt]
                (7+\x/2, \x/2) -- (7.5+\x/2, 0.5+\x/2);
        \foreach \x in {0, ..., 7}
            \draw[tau0,line width=0.6pt]
                (7.5+\x/2, \x/2) -- (8+\x/2, 0.5+\x/2);

        \draw (1.3, 4.2) node[scale=0.7]{$E^{NC}_\infty$, $cw\equiv 7 \pmod {16}$};
        
    \end{scope}

    \begin{scope}[shift={(0,-13)}]

        \draw[step=1cm, black!20, very thin] (0, 4) grid (12,0);
			\foreach \x  in {0,2, ..., 24}
				\draw (\x/2, -0.6) node[scale=0.7]{\x};
			\foreach \y in {0, 2,..., 8}
				\draw (-0.6, \y/2) node[scale=0.7]{\y};

            \draw (0.7, 3.5) node[scale=0.7]{$\bullet\mathbb F_2[\tau^{32}]/\tau^\infty$};

        \draw (0, 0) node[scale=0.8, label={$\frac{\theta}{\tau^{15}}$}]{$\bullet$}; 
		\foreach \x in {0, ..., 8}
            \draw (\x/2, 0) node[scale=0.8]{$\color{blue}\bullet$};
        \foreach \x in {9, ..., 15}
            \draw (\x/2, 0) node[scale=0.8]{$\color{gray!70}\bullet$};
        \foreach \x in {0, ..., 8}
            \draw (0.5+\x/2, 0.5) node[scale=0.8]{$\color{blue}\bullet$};
        \foreach \x in {9, ..., 15}
            \draw (0.5+\x/2, 0.5) node[scale=0.8]{$\color{gray!70}\bullet$};
        \foreach \x in {0, ..., 9}
            \draw (1+\x/2, 1) node[scale=0.8]{$\color{blue}\bullet$};
        \foreach \x in {10, ..., 15}
            \draw (1+\x/2, 1) node[scale=0.8]{$\color{gray!70}\bullet$};          
        \foreach \x in {1, ..., 12}
            \draw (1.5+\x/2, 1.5) node[scale=0.8]{$\color{blue}\bullet$};
        \foreach \x in {13, ..., 15}
            \draw (1.5+\x/2, 1.5) node[scale=0.8]{$\color{gray!70}\bullet$};       
        \foreach \x in {4, ..., 12}
            \draw (2+\x/2, 2) node[scale=0.8]{$\color{blue}\bullet$};
        \foreach \x in {13,...,15}
            \draw (2+\x/2, 2) node[scale=0.8]{$\color{gray!70}\bullet$};
            
        \foreach \x in {4, ..., 12}
            \draw (2.5+\x/2, 2.5) node[scale=0.8]{$\color{blue}\bullet$};
        \foreach \x in {13, ..., 15}
            \draw (2.5+\x/2, 2.5) node[scale=0.8]{$\color{gray!70}\bullet$};
            
        \foreach \x in {4, ..., 13}
            \draw (3+\x/2, 3) node[scale=0.8]{$\color{blue}\bullet$};
        \foreach \x in {14, ..., 15}
            \draw (3+\x/2, 3) node[scale=0.8]{$\color{gray!70}\bullet$};
        \foreach \x in {5, ..., 15}
            \draw (3.5+\x/2, 3.5) node[scale=0.8]{$\color{blue}\bullet$};
        \foreach \x in {8, ..., 15}
            \draw (4+\x/2, 4) node[scale=0.8]{$\color{blue}\bullet$};

        \foreach \x in {0, ...,6}
            \draw[tau0, tower, line width=0.6pt] (7.5+\x/2, \x/2) --(7.9+\x/2, \x/2);
        \foreach \x in {7, 8}
            \draw[tau2, tower, line width=0.6pt] (7.5+\x/2, \x/2) --(7.9+\x/2, \x/2);

        \foreach \x in {0,...,7}
            \draw[tau2, line width=0.6pt]
                (\x/2, 0) -- (0.5+\x/2, 0);
        \foreach \x in {8,...,14}
            \draw[tau0, line width=0.6pt]
                (\x/2, 0) -- (0.5+\x/2, 0);
        \foreach \x in {0,...,7}
            \draw[tau2, line width=0.6pt]
                (0.5+\x/2, 0.5) -- (1+\x/2, 0.5);
        \foreach \x in {8,...,14}
            \draw[tau0,line width=0.6pt]
                (0.5+\x/2, 0.5) -- (1+\x/2, 0.5);
        \foreach \x in {0,...,8}
            \draw[tau2, line width=0.6pt]
                (1+\x/2, 1) -- (1.5+\x/2, 1);
        \foreach \x in {9,...,14}
            \draw[tau0,line width=0.6pt]
                (1+\x/2, 1) -- (1.5+\x/2, 1);
        \foreach \x in {1,...,11}
            \draw[tau2, line width=0.6pt]
                (1.5+\x/2, 1.5) -- (2+\x/2, 1.5);
        \foreach \x in {12,...,14}
            \draw[tau0,line width=0.6pt]
                (1.5+\x/2, 1.5) -- (2+\x/2, 1.5);
        \foreach \x in {4,...,11}
            \draw[tau2, line width=0.6pt]
                (2+\x/2, 2) -- (2.5+\x/2, 2);
        \foreach \x in {12,...,14}
            \draw[tau0,line width=0.6pt]
                (2+\x/2, 2) -- (2.5+\x/2, 2);
        \foreach \x in {4,...,11}
            \draw[tau2, line width=0.6pt]
                (2.5+\x/2, 2.5) -- (3+\x/2, 2.5);
        \foreach \x in {12,...,14}
            \draw[tau0,line width=0.6pt]
                (2.5+\x/2, 2.5) -- (3+\x/2, 2.5);
        \foreach \x in {4,...,12}
            \draw[tau2, line width=0.6pt]
                (3+\x/2, 3) -- (3.5+\x/2, 3);
        \foreach \x in {13,...,14}
            \draw[tau0,line width=0.6pt]
                (3+\x/2, 3) -- (3.5+\x/2, 3);
        \foreach \x in {5,...,14}
            \draw[tau2, line width=0.6pt]
                (3.5+\x/2, 3.5) -- (4+\x/2, 3.5);
        \foreach \x in {8,...,14}
            \draw[tau2, line width=0.6pt]
                (4+\x/2, 4) -- (4.5+\x/2, 4);

        \foreach \x in {0, 1}
            \draw[tau2, line width=0.6pt]
                (\x/2, \x/2) -- (0.5+\x/2, 0.5+\x/2);
        \foreach \x in {0, ..., 2}
            \draw[tau2, line width=0.6pt]
                (0.5+\x/2, \x/2) -- (1+\x/2, 0.5+\x/2);
        \foreach \x in {0, ..., 2}
            \draw[tau2, line width=0.6pt]
                (1+\x/2, \x/2) -- (1.5+\x/2, 0.5+\x/2);
        \foreach \x in {0, ..., 2}
            \draw[tau2, line width=0.6pt]
                (1.5+\x/2, \x/2) -- (2+\x/2, 0.5+\x/2);
        \foreach \x in {0, ..., 5}
            \draw[tau2, line width=0.6pt]
                (2+\x/2, \x/2) -- (2.5+\x/2, 0.5+\x/2);
        \foreach \x in {0, ..., 6}
            \draw[tau2, line width=0.6pt]
                (2.5+\x/2, \x/2) -- (3+\x/2, 0.5+\x/2);
        \foreach \x in {0, ..., 6}
            \draw[tau2, line width=0.6pt]
                (3+\x/2, \x/2) -- (3.5+\x/2, 0.5+\x/2);
        \foreach \x in {0, ..., 6}
            \draw[tau2, line width=0.6pt]
                (3.5+\x/2, \x/2) -- (4+\x/2, 0.5+\x/2);
        \foreach \x in {0, ..., 7}
            \draw[tau2, line width=0.6pt]
                (4+\x/2, \x/2) -- (4.5+\x/2, 0.5+\x/2);
        \foreach \x in {0, ..., 1}
            \draw[tau0,line width=0.6pt]
                (4.5+\x/2, \x/2) -- (5+\x/2, 0.5+\x/2);
        \foreach \x in {2, ..., 7}
            \draw[tau2, line width=0.6pt]
                (4.5+\x/2, \x/2) -- (5+\x/2, 0.5+\x/2);
        \foreach \x in {0, ..., 2}
            \draw[tau0,line width=0.6pt]
                (5+\x/2, \x/2) -- (5.5+\x/2, 0.5+\x/2);
        \foreach \x in {3, ..., 7}
            \draw[tau2, line width=0.6pt]
                (5+\x/2, \x/2) -- (5.5+\x/2, 0.5+\x/2);
        \foreach \x in {0, ..., 2}
            \draw[tau0,line width=0.6pt]
                (5.5+\x/2, \x/2) -- (6+\x/2, 0.5+\x/2);
        \foreach \x in {3,...,7}
            \draw[tau2, line width=0.6pt]
                (5.5+\x/2, \x/2) -- (6+\x/2, 0.5+\x/2);
        \foreach \x in {0, ..., 2}
            \draw[tau0,line width=0.6pt]
                (6+\x/2, \x/2) -- (6.5+\x/2, 0.5+\x/2);
        \foreach \x in {3,...,7}
            \draw[tau2, line width=0.6pt]
                (6+\x/2, \x/2) -- (6.5+\x/2, 0.5+\x/2);
        \foreach \x in {0, ..., 5}
            \draw[tau0,line width=0.6pt]
                (6.5+\x/2, \x/2) -- (7+\x/2, 0.5+\x/2);
        \foreach \x in {6,7}
            \draw[tau2,line width=0.6pt]
                (6.5+\x/2, \x/2) -- (7+\x/2, 0.5+\x/2);
        \foreach \x in {0, ..., 6}
            \draw[tau0,line width=0.6pt]
                (7+\x/2, \x/2) -- (7.5+\x/2, 0.5+\x/2);
        \foreach \x in {7}
            \draw[tau2,line width=0.6pt]
                (7+\x/2, \x/2) -- (7.5+\x/2, 0.5+\x/2);
        \foreach \x in {0, ..., 6}
            \draw[tau0,line width=0.6pt]
                (7.5+\x/2, \x/2) -- (8+\x/2, 0.5+\x/2);
        \foreach \x in {7}
            \draw[tau2,line width=0.6pt]
                (7.5+\x/2, \x/2) -- (8+\x/2, 0.5+\x/2);

        \draw (1.3, 4.2) node[scale=0.7]{$E^{NC}_\infty$, $cw\equiv 15 \pmod {32}$};
        
    \end{scope}
            
\end{tikzpicture}
    \caption{Hurewicz image of $ko_{C_2}$ at coweight $\equiv 3\pmod 4$}
    \label{fig:hurimcw3}
\end{figure}
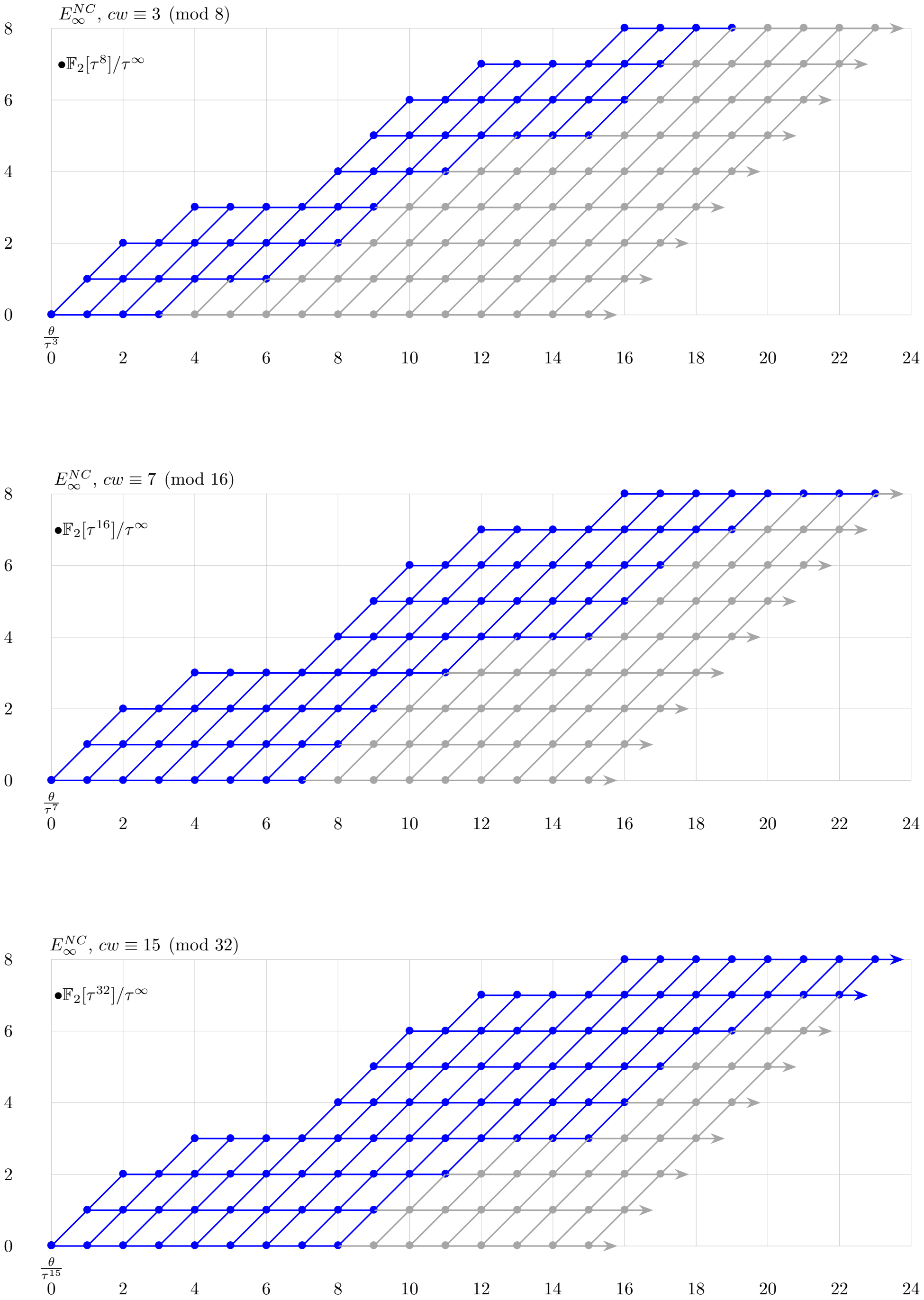

In this paper, we completely determine the $RO(C_2)$-graded Hurewicz image of $ko_{C_2}$. The $RO(C_2)$-graded homotopy groups of $ko_{C_2}$ are computed by Guillou--Hill--Isaksen--Ravenel \cite{guillouhillisaksenravenel2020cohomology} using the $C_2$-equivariant Adams spectral sequence 
\[\Ext_{\calA^{C_2}(1)}^{s, f, w}(\bbF_2, \bbF_2) \implies \pi_{s, w}^{C_2}ko_{C_2}.\] 
Its $E_\infty$-page is depicted in \cref{fig:hurimcw12} and \cref{fig:hurimcw3}, where each dot, regardless of color, represents a generator of $\bbF_2$ corresponding to a surviving permanent cycle. Our goal is to show that the only classes that are surviving permanent cycles of the genuine Adams spectral sequence of the sphere are represented by the blue dots, and thus have nontrivial $ko_{C_2}$-Hurewicz image.

The factorization
\begin{equation}\label{eq: kotokR}
            S^0 \overset{\iota_{ko_{C_2}}}{\longrightarrow} ko_{C_2}\overset{c}{\longrightarrow} k\bbR \longrightarrow H\underline{\bbZ} \longrightarrow H\underline{\bbF_2},
    \end{equation}
implies that the $ko_{C_2}$-Hurewicz image must map onto the previously computed Hurewicz images, and can detect more elements of the $C_2$-equivariant stable stems. In fact, we show that in the negative cone at coweight congruent to $3\pmod 4$, there are families of elements of arbitrarily large order in the stable stems detected by $ko_{C_2}$, as we describe now.

For any integer $n>0$, write $n=(2a+1)2^{c+4d}$ with $a, c, d \in \bbZ$ and $0\leq c\leq 3$. Let 
\[\psi(n):=2^c+8d\] denote the $n$-th Radon--Hurwitz number \cite{eckmann1942gruppen, adams1962vector}.

\begin{theorem}\label{thm:mainkoc2Hurewicz}
    The $RO(C_2)$-graded Hurewicz image of $ko_{C_2}$ consists of the following classes.
    \begin{itemize}
        \item \textbf{coweight} $\mathbf{\equiv 0} \pmod 4$. If $s-w=0$, the Hurewicz image is given in \cref{table:cw=0}. If $s-w\neq  0$, the Hurewicz image is given in \cref{table:cwneq0}.

    \item \textbf{coweight} $\mathbf{\equiv 1} \pmod 4$, the Hurewicz image is given in \cref{table:cw1}.

    \item \textbf{coweight} $\mathbf{\equiv 2} \pmod 4$, the Hurewicz image is given in \cref{table:cw2}.

    \item[$\bullet$] \textbf{coweight} $\mathbf{\equiv 3} \pmod 4$. The Hurewicz image is trivial if $s-w \geq -1$. For $s-w \leq -5$, assume that $s-w=-2^{n}-1-i\cdot 2^{n+1}$ for some $i\geq 0$. Then for $n\geq 2$, $s_2\geq 0$, the element
    \[\{\frac{\theta}{\rho^{s_1}\tau^{2^{n}-1+i\cdot 2^{n+1}}}h_1^{s_2}\} \in \pi_{s_1+s_2, w}^{C_2}ko_{C_2}\]
    is in the $ko_{C_2}$-Hurewicz image if and only if $i(s_2)\le s_1 < \psi(2^{n+s_2})-s_2$, with an exception when $(n, s_2)=(2,1)$. Here $i(s_2)$ is defined as
    \[i(s_2)=\begin{cases}
        4r\quad &\mathrm{if}\ s_2=4r, 4r+1 \ \text{or}\ 4r+2\\
        4r+1\quad &\mathrm{if}\ s_2=4r+3.       
    \end{cases}\]
    For the exception when $(n, s_2)=(2, 1)$, 
    \[\frac{\theta}{\rho^{s_1}\tau^{8i+3}}h_1 \in \im(\iota_{ko_{C_2}})\]
    if and only if $0\leq s_1\leq 5$. 
    
    Equivalently, for $s-w\equiv 2^{n}-1 \pmod {2^{n+1}}$ and $(n, s)\neq (2, 7)$,
    \[\im(\iota_{ko_{C_2}})_{s, w}=\begin{cases}
        \pi_{s, w}ko_{C_2} \quad & \mathrm{if}\ s< \psi(2^n)\\
        \bbZ/2^{n+1} \quad & \mathrm{if}\ s\geq \psi(2^n). \\
    \end{cases}\]
    For the exception when $(n, s)=(2, 7)$,
    \[\im(\iota_{ko_{C_2}})_{7, 12+8i}=\bbZ/4. \rlap{\hspace{13.2em} \tqed}\]
    \end{itemize}
\end{theorem}

\begin{figure}[!p]
    \centering
    \begin{tikzpicture}
        [
		>=stealth,
		label distance=0.00001cm,
		label position=below,
		every label/.style={
			inner sep=0,
			scale=0.7},
		every path/.style={very thin},
		dot/.style={circle,
			inner sep=0,
			minimum size=0.15cm,
			scale=0.44},
		sq/.style={rectangle, 
			inner sep=0,
			draw={chartgray},
			minimum size=0.1cm,
			scale=0.44*2},
            tri/.style={triangle, 
			inner sep=0,
			draw={chartgray},
			minimum size=0.1cm,
			scale=0.44*2},
		tau0/.style={
			draw={gray!70},
			fill={gray!70}},
		tau1/.style={
			draw={red},
			fill={red}},
		tau2/.style={
			draw={blue},
			fill={blue}},
		tau3/.style={
			draw={darkgreen},
			fill={darkgreen}},
		tau4/.style={
			draw={purple},
			fill={purple}},
		tau6/.style={
			draw={purple},
			fill={purple}},
		tau9/.style={
			draw={purple},
			fill={purple}},
		tau11/.style={
			draw={purple},
			fill={purple}},
		tauextn/.style={draw={truemagenta}},
		tau2extn/.style={draw={orange}},
		tau3extn/.style={draw={orange}},
		tau4extn/.style={draw={orange}},
		tau5extn/.style={draw={orange}},
		tau6extn/.style={draw={orange}},
		cl/.style={},
		mot/.style={},
		tower/.style={-{Stealth}},
		h0/.style={draw={chartgray}},
		h1/.style={draw={chartgray}},
		h2/.style={draw={chartgray}},
		d1/.style={draw={red}},
		d2/.style={draw={blue}},
		d3/.style={draw={darkgreen}},
		d4/.style={draw={darkgreen}},
		d5/.style={draw={blue}},
		d7/.style={draw={orange}},
		d8/.style={draw={red}},
		d9/.style={draw={orange}},
		d12/.style={draw={brown}},
		d13/.style={draw={truemagenta}},
            d17/.style={draw={blue}},
		d23/.style={draw={darkgreen}},
		h0tower/.style={draw={gray!70}, tower},
		h1tower/.style={draw={red}, tower},
		h1graytower/.style={draw={gray!70}, tower}]

        \draw[step=1cm, black!20, very thin] (0, 4) grid (6,0);
			\foreach \x  in {0,2, ..., 12}
				\draw (\x/2, -0.6) node[scale=0.7]{\x};
			\foreach \y in {0, 2,..., 8}
				\draw (-0.3, \y/2) node[scale=0.7]{\y};

            \draw (0.5, 3.5) node[scale=0.7]{$\bullet\mathbb F_2[\tau^4]$};

				\draw (0, 0.5) node[scale=0.8]{$\color{blue}\bullet$};
                \draw (0.5, 0.5) node[scale=0.8, label={$\tau h_1$}]{$\color{blue}\bullet$};
                \draw (0.5, 1) node[scale=0.8]{$\color{blue}\bullet$};
                \draw (1, 1) node[scale=0.8]{$\color{blue}\bullet$};
                \draw [tau2, line width=0.6pt](0, 0.5) -- (0.5,0.5);
                \draw [tau2, line width=0.6pt](0.5, 1) -- (0,0.5);
                \draw [tau2, line width=0.6pt](0.5, 1) -- (1,1);
                \draw [tau2, line width=0.6pt](0.5, 0.5) -- (1,1);
                \draw [tau2, line width=0.6pt](0.5, 0.5) -- (0.5,1);

                \draw (4, 2.5) node[scale=0.8]{$\color{blue}\bullet$};
                \draw (4.5, 2.5) node[scale=0.8, label={$\tau h_1 b$}]{$\color{blue}\bullet$};
                \draw (4.5, 3) node[scale=0.8]{$\color{blue}\bullet$};
                \draw (5, 3) node[scale=0.8]{$\color{blue}\bullet$};
                \draw [tau2, line width=0.6pt] (4, 2.5) -- (4.5,2.5);
                \draw [tau2, line width=0.6pt](4.5, 3) -- (4,2.5);
                \draw [tau2, line width=0.6pt](4.5, 3) -- (5,3);
                \draw [tau2, line width=0.6pt](4.5, 2.5) -- (5,3);
                \draw [tau2, line width=0.6pt](4.5, 2.5) -- (4.5,3);

            \draw (1.4, 4.2) node[scale=0.7]{$E^{\calA^\bbR(1)}_\infty$, $cw\equiv 1 \pmod 4$};

        \draw[step=1cm, black!20, very thin] (7, 4) grid (13,0);
			\foreach \x  in {0,2, ..., 12}
				\draw (\x/2+7, -0.6) node[scale=0.7]{\x};
			\foreach \y in {0, 2,..., 8}
				\draw (6.7, \y/2) node[scale=0.7]{\y};

            \draw (7.5, 3.5) node[scale=0.7]{$\bullet\mathbb F_2[\tau^4]$};

				\draw (7, 0.5) node[scale=0.8, label={$\tau^2 h_0$}]{$\color{blue}\bullet$};
                \draw (7, 1) node[scale=0.8]{$\color{blue}\bullet$};
                \draw (7.5, 1) node[scale=0.8]{$\color{blue}\bullet$};
                \draw (8, 1) node[scale=0.8, label={$\tau^2 h_1^2$} ]{$\color{blue}\bullet$};
                \draw (8, 1.5) node[scale=0.8]{$\color{blue}\bullet$};
                \draw (8.5, 1.5) node[scale=0.8]{$\color{blue}\bullet$};
                \draw (9, 1.5) node[scale=0.8, label={$a$}]{$\color{gray!70}\bullet$};
                \draw (9, 2) node[scale=0.8]{$\color{gray!70}\bullet$};
                \draw[tau2, tower, line width=0.6pt] (7, 1) --(7,1.4);
                \draw [tau2, line width=0.6pt](7, 0.5) -- (7,1);
                \draw [tau2, line width=0.6pt](7, 0.5) -- (7.5,1);
                \draw [tau2, line width=0.6pt](7.5, 1) -- (8,1);
                \draw [tau2, line width=0.6pt](7.5, 1) -- (8,1.5);
                \draw [tau2, line width=0.6pt](8, 1.5) -- (8.5,1.5);
                \draw [tau2, line width=0.6pt](8, 1) -- (8.5,1.5);
                \draw [tau0, line width=0.6pt](8.5, 1.5) -- (9,1.5);
                \draw [tau0, line width=0.6pt](9, 2) -- (9,1.5);
                \draw[tau0, tower, line width=0.6pt] (9, 2) --(9,2.4);
                \draw [tau2, line width=0.6pt](8, 1) -- (8,1.5);

                \draw (11, 2.5) node[scale=0.8, label={$\tau^2 h_0 b$}]{$\color{gray!70}\bullet$};
                \draw (11, 3) node[scale=0.8]{$\color{gray!70}\bullet$};
                \draw (11.5, 3) node[scale=0.8]{$\color{blue}\bullet$};
                \draw (12, 3) node[scale=0.8, label={$\tau^2 h_1^2 b$}]{$\color{blue}\bullet$};
                \draw (12, 3.5) node[scale=0.8]{$\color{blue}\bullet$};
                \draw (12.5, 3.5) node[scale=0.8]{$\color{blue}\bullet$};
                \draw (13, 3.5) node[scale=0.8, label={$ab$}]{$\color{gray!70}\bullet$};
                \draw (13, 4) node[scale=0.8]{$\color{gray!70}\bullet$};
                \draw[tau0, tower, line width=0.6pt] (11, 3) --(11,3.4);
                \draw [tau0, line width=0.6pt](11, 2.5) -- (11, 3);
                \draw [tau0, line width=0.6pt](11, 2.5) -- (11.5,3);
                \draw [tau2, line width=0.6pt](11.5, 3) -- (12,3);
                \draw [tau2, line width=0.6pt](11.5, 3) -- (12,3.5);
                \draw [tau2, line width=0.6pt](12, 3.5) -- (12.5,3.5);
                \draw [tau2, line width=0.6pt](12, 3) -- (12.5,3.5);
                \draw[tau0] (12.5, 3.5) -- (13,3.5);
                \draw[tau0] (13, 4) -- (13,3.5);
                \draw[tau0, tower, line width=0.6pt] (13, 4) --(13,4.4);
                \draw [tau2, line width=0.6pt](12, 3) -- (12,3.5);

            \draw (8.4, 4.2) node[scale=0.7]{$E^{\calA^\bbR(1)}_\infty$, $cw\equiv 2 \pmod 4$};

    \begin{scope}[yshift=-0.65cm]
    \draw[step=1cm, black!20, very thin] (0, -2) grid (6,-6);
			\foreach \x  in {0,2, ..., 12}
				\draw (\x/2, -6.6) node[scale=0.7]{\x};
			\foreach \y in {0, 2,..., 8}
				\draw (-0.3, -6+\y/2) node[scale=0.7]{\y};

            \draw (0.7, -2.5) node[scale=0.7]{$\bullet\mathbb F_2[\tau^4]/\tau^\infty$};

				\draw (0, -6) node[scale=0.8, label={$\frac{\theta}{\tau}$}]{$\color{blue}\bullet$};
                \draw (0.5, -6) node[scale=0.8]{$\color{blue}\bullet$};
                \draw (0.5, -5.5) node[scale=0.8]{$\color{blue}\bullet$};
                \draw (1, -5.5) node[scale=0.8]{$\color{blue}\bullet$};
                \draw [tau2, line width=0.6pt](0, -6) -- (0.5,-6);
                \draw [tau2, line width=0.6pt](0.5, -5.5) -- (0,-6);
                \draw [tau2, line width=0.6pt](0.5, -5.5) -- (1,-5.5);
                \draw [tau2, line width=0.6pt](0.5, -6) -- (1,-5.5);
                \draw [tau2, line width=0.6pt](0.5, -6) -- (0.5,-5.5);

                \draw (4, -4) node[scale=0.8, label={$\frac{\theta}{\tau}b$}]{$\color{blue}\bullet$};
                \draw (4.5, -4) node[scale=0.8]{$\color{blue}\bullet$};
                \draw (4.5, -3.5) node[scale=0.8]{$\color{blue}\bullet$};
                \draw (5, -3.5) node[scale=0.8]{$\color{blue}\bullet$};
                \draw [tau2, line width=0.6pt] (4, -4) -- (4.5,-4);
                \draw [tau2, line width=0.6pt](4.5, -3.5) -- (4,-4);
                \draw [tau2, line width=0.6pt](4.5, -3.5) -- (5,-3.5);
                \draw [tau2, line width=0.6pt](4.5, -4) -- (5,-3.5);
                \draw [tau2, line width=0.6pt](4.5, -4) -- (4.5,-3.5);

            \draw (1.3, -1.8) node[scale=0.7]{$E^{NC}_\infty$, $cw\equiv 1 \pmod 4$};

    \draw[step=1cm, black!20, very thin] (7, -2) grid (13,-6);
			\foreach \x  in {0,2, ..., 12}
				\draw (\x/2+7, -6.6) node[scale=0.7]{\x};
			\foreach \y in {0, 2,..., 8}
				\draw (6.7, -6+\y/2) node[scale=0.7]{\y};

            \draw (7.7, -2.5) node[scale=0.7]{$\bullet\mathbb F_2[\tau^4]/\tau^\infty$};

				\draw (7, -6) node[scale=0.8, label={$\theta$}]{$\color{blue}\bullet$};
                \draw (7, -5.5) node[scale=0.8]{$\color{blue}\bullet$};
                \draw (7.5, -5.5) node[scale=0.8]{$\color{blue}\bullet$};
                \draw (8, -5.5) node[scale=0.8]{$\color{blue}\bullet$};
                \draw (8, -5) node[scale=0.8]{$\color{blue}\bullet$};
                \draw (8.5, -5) node[scale=0.8]{$\color{blue}\bullet$};
                \draw (9, -5) node[scale=0.8]{$\color{gray!70}\bullet$};
                \draw (9, -4.5) node[scale=0.8]{$\color{gray!70}\bullet$};
                \draw[tau2, tower, line width=0.6pt] (7, -5.5) --(7,-5.1);
                \draw [tau2, line width=0.6pt](7, -6) -- (7,-5.5);
                \draw [tau2, line width=0.6pt](7, -6) -- (7.5,-5.5);
                \draw [tau2, line width=0.6pt](7.5, -5.5) -- (8,-5.5);
                \draw [tau2, line width=0.6pt](7.5, -5.5) -- (8,-5);
                \draw [tau2, line width=0.6pt](8, -5) -- (8.5,-5);
                \draw [tau2, line width=0.6pt](8, -5.5) -- (8.5,-5);
                \draw[tau0, line width=0.6pt] (8.5, -5) -- (9,-5);
                \draw[tau0, line width=0.6pt] (9, -4.5) -- (9,-5);
                \draw[tau0, tower, line width=0.6pt] (9, -4.5) --(9,-4.1);
                \draw [tau2, line width=0.6pt](8, -5) -- (8,-5.5);

                \draw (11, -4) node[scale=0.8, label={$\theta b$}]{$\color{gray!70}\bullet$};
                \draw (11, -3.5) node[scale=0.8]{$\color{gray!70}\bullet$};
                \draw (11.5, -3.5) node[scale=0.8]{$\color{blue}\bullet$};
                \draw (12, -3.5) node[scale=0.8]{$\color{blue}\bullet$};
                \draw (12, -3) node[scale=0.8]{$\color{blue}\bullet$};
                \draw (12.5, -3) node[scale=0.8]{$\color{blue}\bullet$};
                \draw (13, -3) node[scale=0.8]{$\color{gray!70}\bullet$};
                \draw (13, -2.5) node[scale=0.8]{$\color{gray!70}\bullet$};
                \draw[tau0, tower, line width=0.6pt] (11, -3.5) --(11,-3.1);
                \draw [tau0, line width=0.6pt](11, -4) -- (11, -3.5);
                \draw [tau0, line width=0.6pt](11, -4) -- (11.5,-3.5);
                \draw [tau2, line width=0.6pt](11.5, -3.5) -- (12,-3.5);
                \draw [tau2, line width=0.6pt](11.5, -3.5) -- (12,-3);
                \draw [tau2, line width=0.6pt](12, -3) -- (12.5,-3);
                \draw [tau2, line width=0.6pt](12, -3.5) -- (12.5,-3);
                \draw [tau0, line width=0.6pt](12.5, -3) -- (13,-3);
                \draw [tau0, line width=0.6pt](13, -2.5) -- (13,-3);
                \draw[tau0, tower, line width=0.6pt] (13, -2.5) --(13,-2.1);
                \draw [tau2, line width=0.6pt](12, -3.5) -- (12,-3);

            \draw (8.3, -1.8) node[scale=0.7]{$E^{NC}_\infty$, $cw\equiv 2 \pmod 4$};

    \end{scope}

    \begin{scope}[yshift=-1.30cm]
    \draw[step=1cm, black!20, very thin] (0, -8) grid (6,-12);
			\foreach \x  in {0,2, ..., 12}
				\draw (\x/2, -12.6) node[scale=0.7]{\x};
			\foreach \y in {2,4,..., 8}
				\draw (-0.3, -12+\y/2) node[scale=0.7]{\y};

        \foreach \x in {0, ..., 8}
            \draw (0+\x/2, -12+\x/2) node[scale=0.8]{$\color{blue}\bullet$};
        \foreach \x in {0, ..., 8}
            \draw[tau2, tower, line width=0.6pt] (0+\x/2, -12+\x/2) --(-0.4+\x/2, -12+\x/2);
            
        \foreach \x in {4, ..., 9}
            \draw (0.5+\x/2, -12.5+\x/2) node[scale=0.8]{$\color{blue}\bullet$};
        \foreach \x in {4, ..., 9}
            \draw (1+\x/2, -12.5+\x/2) node[scale=0.8]{$\color{blue}\bullet$};
        \foreach \x in {4, ..., 9}
            \draw (1.5+\x/2, -12.5+\x/2) node[scale=0.8]{$\color{blue}\bullet$};
        \foreach \x in {5, ..., 8}
            \draw (2+\x/2, -12.5+\x/2) node[scale=0.8]{$\color{blue}\bullet$};

        \foreach \x in {0,...,7}
            \draw [tau2, line width=0.6pt](0+\x/2, -12+\x/2) -- (0.5+\x/2, -11.5+\x/2);

        \foreach \x in {3,...,7}
            \draw [tau2, line width=0.6pt](1+\x/2, -12+\x/2) -- (1.5+\x/2, -11.5+\x/2);
        \foreach \x in {3,...,7}
            \draw [tau2, line width=0.6pt](1.5+\x/2, -12+\x/2) -- (2+\x/2, -11.5+\x/2);
        \foreach \x in {3,...,7}
            \draw [tau2, line width=0.6pt](2+\x/2, -12+\x/2) -- (2.5+\x/2, -11.5+\x/2);
        \foreach \x in {4,...,6}
            \draw [tau2, line width=0.6pt](2.5+\x/2, -12+\x/2) -- (3+\x/2, -11.5+\x/2);

        \foreach \x in {4,...,7,8}
            \draw [tau2, dashed, line width=0.6pt](0+\x/2, -12+\x/2) -- (0.5+\x/2, -12.5+\x/2);
        \foreach \x in {3,...,7,8}
            \draw [tau2, line width=0.6pt](1+\x/2, -12+\x/2) -- (1.5+\x/2, -12+\x/2);
        \foreach \x in {3,...,8}
            \draw [tau2, line width=0.6pt](1.5+\x/2, -12+\x/2) -- (2+\x/2, -12+\x/2);
        \foreach \x in {4,...,7}
            \draw [tau2, line width=0.6pt](2+\x/2, -12+\x/2) -- (2.5+\x/2, -12+\x/2);

            \draw (0, -11.5) node[scale=0.8]{$\color{blue}\bullet$};
            \draw (0, -11) node[scale=0.8]{$\color{blue}\bullet$};
            \draw [tau2, line width=0.6pt](0, -11.5) -- (0, -12);
            \draw [tau2, line width=0.6pt](0, -11.5) -- (0, -11);
            \draw[ tau2, tower, line width=0.6pt] (0, -11) --(0, -10.6);

            \draw (6, -9) node[scale=0.8]{$\color{gray!70}\bullet$};
            \draw (6.1, -8.6) node[scale=0.8]{$\color{gray!70}\bullet$};
            \draw (6.3, -8.8) node[scale=0.7]{$\frac{\theta}{\tau^4}ab$};
            \draw (4, -10.5) node[scale=0.8]{$\color{gray!70}\bullet$};
            \draw (4.1, -10.1) node[scale=0.8]{$\color{gray!70}\bullet$};
            \draw (4.3, -10.3) node[scale=0.7]{$\frac{\theta}{\tau^2}b$};
            \draw (2, -11) node[scale=0.8, label={$Qh_1^3$}]{$\color{gray!70}\bullet$};
            \draw (2, -10.5) node[scale=0.8]{$\color{gray!70}\bullet$};

        \draw [tau0, line width=0.6pt](2, -10.5) -- (2, -11);
        \draw [tau0, line width=0.6pt](4, -10.5) -- (4.1, -10.1);
        \draw [tau0, line width=0.6pt](6, -9) -- (6.1, -8.6);
        \draw [tau0, dashed, line width=0.6pt](2, -11) -- (1.5, -10.5);
        \draw [tau0, line width=0.6pt](2, -11) -- (2.5, -10.5);
        \draw [tau0, line width=0.6pt](4, -10.5) -- (3.5, -10.5);
        \draw [tau0, line width=0.6pt](4, -10.5) -- (4.5, -10);
        \draw [tau0, line width=0.6pt](6, -9) -- (5.5, -9);
        \draw [tau0, dashed, line width=0.6pt](6, -9) -- (6.3, -8.8);
        \draw [tau2, dashed, line width=0.6pt](6, -8) -- (6.3, -8);
        \draw [tau2, dashed, line width=0.6pt](6, -8.5) -- (6.3, -8.2);

        \draw[tau0, tower, line width=0.6pt] (2, -10.5) --(2, -10.1);
        \draw[tau0, tower, line width=0.6pt] (4.1, -10.1) --(4.1, -9.7);
        \draw[tau0, tower, line width=0.6pt] (6.1, -8.6) --(6.1, -8.1);

        \draw (0.3, -8.5) node[scale=0.7]{$\bullet\mathbb F_2$};

        \draw (0.9, -7.8) node[scale=0.7]{$E^{\calA^{C_2}(1)}_\infty$, $cw=0$};

    \draw[step=1cm, black!20, very thin] (7, -8) grid (13,-12);
			\foreach \x  in {0,2, ..., 12}
				\draw (7+\x/2, -12.6) node[scale=0.7]{\x};
			\foreach \y in {2,4,..., 8}
				\draw (6.7, -12+\y/2) node[scale=0.7]{\y};

        \foreach \x in {0, ..., 8}
            \draw (7+\x/2, -12+\x/2) node[scale=0.8]{$\color{gray!70}\bullet$};
        \foreach \x in {0, ..., 8}
            \draw[tau0, tower, line width=0.6pt] (7+\x/2, -12+\x/2) --(6.6+\x/2, -12+\x/2);
            
        \foreach \x in {4, ..., 8}
            \draw (7.5+\x/2, -12+\x/2) node[scale=0.8]{$\color{gray!70}\bullet$};
        \foreach \x in {4, ..., 8}
            \draw (8+\x/2, -12+\x/2) node[scale=0.8]{$\color{gray!70}\bullet$};
        \foreach \x in {4, ..., 8}
            \draw (8.5+\x/2, -12+\x/2) node[scale=0.8]{$\color{gray!70}\bullet$};
        \foreach \x in {5, ..., 8}
            \draw (9+\x/2, -12+\x/2) node[scale=0.8]{$\color{gray!70}\bullet$};

        \foreach \x in {0,...,7}
            \draw [tau0, line width=0.6pt](7+\x/2, -12+\x/2) -- (7.5+\x/2, -11.5+\x/2);
        \foreach \x in {4,...,7}
            \draw [tau0, line width=0.6pt](7.5+\x/2, -12+\x/2) -- (8+\x/2, -11.5+\x/2);
        \foreach \x in {4,...,7}
            \draw [tau0, line width=0.6pt](8+\x/2, -12+\x/2) -- (8.5+\x/2, -11.5+\x/2);
        \foreach \x in {4,...,7}
            \draw [tau0, line width=0.6pt](8.5+\x/2, -12+\x/2) -- (9+\x/2, -11.5+\x/2);
        \foreach \x in {5,...,7}
            \draw [tau0, line width=0.6pt](9+\x/2, -12+\x/2) -- (9.5+\x/2, -11.5+\x/2);

        \foreach \x in {4,...,7,8}
            \draw [tau0, line width=0.6pt](7+\x/2, -12+\x/2) -- (7.5+\x/2, -12+\x/2);
        \foreach \x in {4,...,7,8}
            \draw [tau0, line width=0.6pt](7.5+\x/2, -12+\x/2) -- (8+\x/2, -12+\x/2);
        \foreach \x in {4,...,7,8}
            \draw [tau0, line width=0.6pt](8+\x/2, -12+\x/2) -- (8.5+\x/2, -12+\x/2);
        \foreach \x in {5,...,8}
            \draw [tau0, line width=0.6pt](8.5+\x/2, -12+\x/2) -- (9+\x/2, -12+\x/2);

            \draw (7, -11.5) node[scale=0.8]{$\color{blue}\bullet$};
            \draw (7, -11) node[scale=0.8]{$\color{blue}\bullet$};
            \draw [tau0, line width=0.6pt](7, -11.5) -- (7, -12);
            \draw [tau2, line width=0.6pt](7, -11.5) -- (7, -11);
            \draw[ tau2, tower, line width=0.6pt] (7, -11) --(7, -10.6);

            \draw (13, -9) node[scale=0.8]{$\color{gray!70}\bullet$};
            \draw (13, -8.5) node[scale=0.8]{$\color{gray!70}\bullet$};
            \draw (13.2, -8.7) node[scale=0.7]{$\theta ab$};
            \draw (13, -8) node[scale=0.8]{$\color{gray!70}\bullet$};
            \draw (11, -10) node[scale=0.8, label={$b$}]{$\color{gray!70}\bullet$};
            \draw (11.1, -9.6) node[scale=0.8]{$\color{gray!70}\bullet$};
            \draw (9, -10.5) node[scale=0.8, label={$\tau^2 a$}]{$\color{gray!70}\bullet$};
            \draw (9.1, -10.1) node[scale=0.8]{$\color{gray!70}\bullet$};

        \draw [tau0, line width=0.6pt](9, -10.5) -- (9.1, -10.1);
        \draw [tau0, line width=0.6pt](11, -10) -- (11.1, -9.6);
        \draw [tau0, line width=0.6pt](13, -9) -- (13, -8.5);
        \draw [tau0, line width=0.6pt](9, -10.5) -- (8.5, -10.5);
        \draw [tau0, line width=0.6pt](9, -10.5) -- (9.5, -10);
        \draw [tau0, line width=0.6pt](11, -10) -- (10.5, -10);
        \draw [tau0, line width=0.6pt](11, -10) -- (11.5, -9.5);
        \draw [tau0, dashed, line width=0.6pt](13, -9) -- (12.5, -8.5);
        \draw [tau0, dashed, line width=0.6pt](13, -9) -- (13.3, -8.7);
        \draw [tau0, dashed, line width=0.6pt](13, -8) -- (13.3, -8.3);

        \draw[tau0, tower, line width=0.6pt] (9.1, -10.1) --(9.1, -9.7);
        \draw[tau0, tower, line width=0.6pt] (11.1, -9.6) --(11.1, -9.2);
        \draw[tau0, tower, line width=0.6pt] (13, -8.5) --(13, -8.1);

        \draw (7.3, -8.5) node[scale=0.7]{$\bullet\mathbb F_2$};

        \draw (7.9, -7.8) node[scale=0.7]{$E^{\calA^{C_2}(1)}_\infty$, $cw=4$};

    \end{scope}
\end{tikzpicture}
    \caption{Hurewicz image of $ko_{C_2}$ at coweight $\equiv 0, 1, 2 \pmod 4$ }
    \label{fig:hurimcw12}
\end{figure}
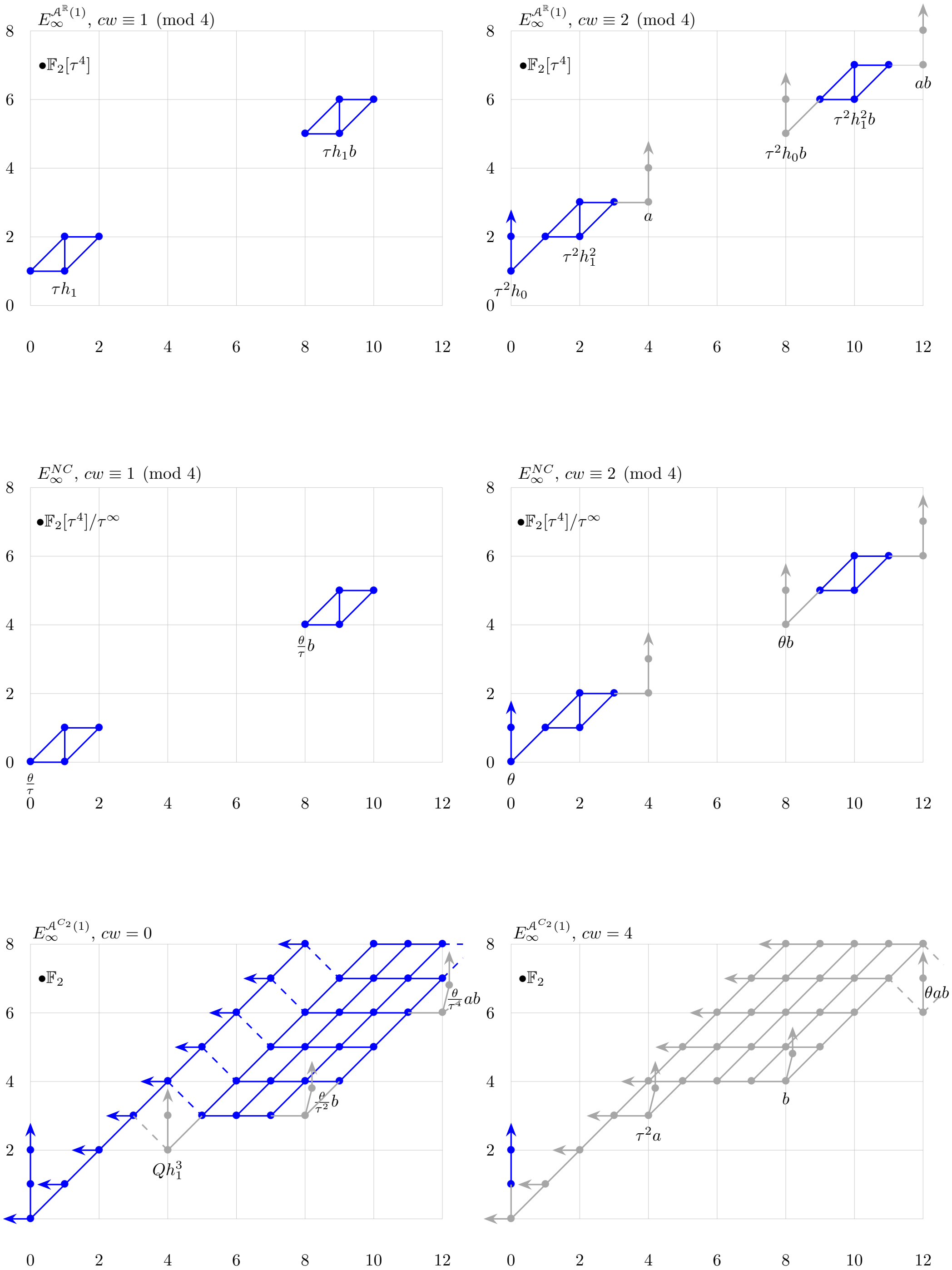

Here $h_1$ is the element in the $C_2$-equivariant Adams spectral sequence that detects the $C_2$-equivariant Hopf map $\eta_{C_2}$ \cite{guillouhillisaksenravenel2020cohomology}.

The calculation is illustrated in \cref{fig:hurimcw12} and \cref{fig:hurimcw3}, represented on the $E_\infty$-page of the genuine Adams spectral sequence of $ko_{C_2}$ \cite{guillouhillisaksenravenel2020cohomology}. Each blue dot represents an $\bbF_2$-generator in the Hurewicz image, while each gray dot represents an $\bbF_2$-generator that is not in the Hurewicz image. Lines of slope 1 indicate $h_1$-extensions, while horizontal lines indicate $\rho$-extensions from right to left.

The inequality $i(s_2)\leq s_1$ is needed so that the displayed class lives in the $E_2$-page of the Adams spectral sequence of $ko_{C_2}$. In particular, when $s_2=0$, \cref{thm:mainkoc2Hurewicz} recovers \cite[Theorem~A]{gllmwxyz2026hurewicz} that the element $\frac{\theta}{\rho^k\tau^n}$ lies in the $H\underline{\bbF_2}$-Hurewicz image if and only if $S^n$ admits $k$ linearly independent vector fields. 

As a consequence, we obtain the following corollary.
\begin{cor}\label{cor:unboundedorders}
For every $n\geq3$, $k\geq0$, and $s\geq\psi(2^n)$, there
exists a class
\[
    x\in \pi_{s,s+2^n(2k+1)+1}^{C_2}S^0
\]
of order at least $2^{n+1}$. In particular, $ko_{C_2}$ detects elements of unbounded finite order in the $RO(C_2)$-graded equivariant stable stems.
\tqed
\end{cor}

The proof for \cref{thm:mainkoc2Hurewicz} at coweight congruent to $0, 1, 2 \pmod 4$ is relatively straightforward. Using the factorization in \cref{eq: kotokR}, we obtain the results by comparing with the $k\bbR$-Hurewicz image computed in \cite{mashixuyangzhang2026kr} and the Bredon--Landweber region computed in \cite{guillouisaksen2020bredon}. 

For negative coweights congruent to $3\pmod4$, we have identifications \cite{behrensshah2020c2,ma2026borel,guillouhillisaksenravenel2020cohomology}
\[
\begin{tikzcd}
{\pi_{s, w}^{C_2}S^0} \arrow[r, "\simeq"] \arrow[d, "\iota_{ko_{C_2}}"'] & \pi_{s-w}(\bbR P^\infty_{-w}) \arrow[d, "{\iota_{ko}}_*"] \\
{\pi_{s,w}^{C_2}ko_{C_2} } \arrow[r, "\simeq"]                & ko_{s-w}(\bbR P_{-w}^{\infty})                           
\end{tikzcd}
\]
which reduces the $C_2$-equivariant Hurewicz image problem into determining the Hurewicz map on the connective $K$-theory of stunted real projective spectra. The factorization through the connective image-of-$J$ spectrum $j$, together with the Adams operation
$\psi^3-1$, gives an upper bound on the order of classes in the image. By \cite{federgitlerlam1977composition,
milgramstruttzvengrowski1977projective}, we determine the proper truncation of stunted projective spectra such that they admit factorizations of image-of-$J$ elements, which gives the lower bound on the order.

\subsection{Genuine $C_2$-Adams differentials at non-negative filtrations}\label{sec:subsec2}
By \cref{thm:mainkoc2Hurewicz}, the classes
\[\frac{\theta}{\rho^{s_1}\tau^{2^{n}-1+i\cdot 2^{n+1}}}h_1^{s_2} \]
with $s_1= \psi(2^{n+s_2})-s_2$ do not survive to the $E_\infty$-page of the genuine $C_2$-equivariant Adams spectral sequence. In particular, when $s_2=0$, namely at filtration 0, the authors have proved in \cite[Theorem~1.4]{gllmwxyz2026hurewicz} that these classes support $d_{n-1}$-differentials if $n\geq 5$. 

In this paper, we extend the investigation to $s_2\geq 1$ and show that, for $n\geq 3$, these classes all support $d_{n-1}$-differentials. In particular, the length of the differential does not depend on the filtration $s_2$. As a result, we extend the existence of differentials of arbitrary length to arbitrarily large filtration in the genuine $C_2$-equivariant Adams spectral sequence of the sphere as in \cref{thm:mainarbitrary}.

More precisely, we prove:
\begin{theorem}[\cref{thm:arbitrarylongdiff}]\label{thm:mainarbitrarylongdiff}
    For any $n\geq 3, s_2\geq 1$, and $(n, s_2)\neq (3, 1)$, there exists class in $\Ext_{C_2}$ satisfying
    \begin{enumerate}
        \item its image in $\Ext_{\calA^{C_2}(1)}$ is
        \[\frac{\theta}{\rho^{s_1}\tau^{2^{n}-1+i\cdot 2^{n+1}}}h_1^{s_2} \] 
        where $s_1=\psi(2^{n+{s_2}})-s_2$, and
        \item it supports a nontrivial $d_{n-1}$ differential in the genuine $C_2$-equivariant Adams spectral sequence.
    \end{enumerate}
\end{theorem}

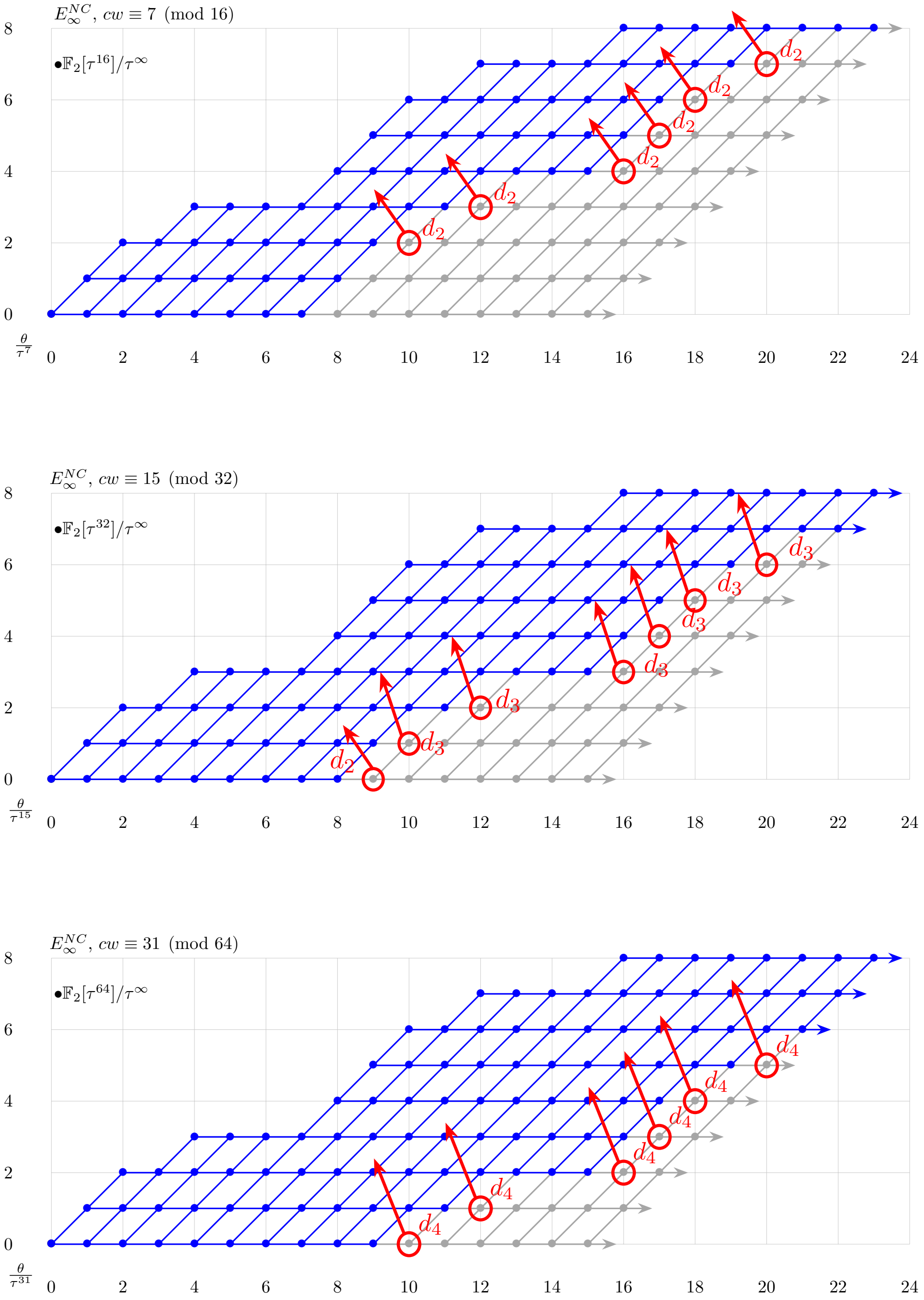
\begin{figure}[!p]
\centering
\newcommand{\NCPanelBase}[3]{

    \draw[step=1cm,black!20,very thin]
        (0,4) grid (12,0);

    \foreach \x in {0,2,...,24}{
        \draw (\x/2,-0.6)
            node[scale=0.7] {$\x$};
    }

    \foreach \y in {0,2,...,8}{
        \draw (-0.6,\y/2)
            node[scale=0.7] {$\y$};
    }

    \draw (0.7,3.5) node[scale=0.7]
        {$\bullet\mathbb F_2[\tau^{#1}]/\tau^\infty$};

    \draw (0,0) node[scale=0.8] {$\bullet$};

    \node[anchor=north east,scale=0.75]
        at (-0.15,-0.18)
        {$\frac{\theta}{\tau^{#3}}$};

    \draw (1.3,4.2) node[scale=0.7]
        {$E^{NC}_\infty$, $cw\equiv #2\pmod{#1}$};
}

\newcommand{\NCHorizontals}[1]{%
    \foreach \r/\first/\bmax in {#1}{
        \foreach \k in {\first,...,14}{
            \ifnum\k<\bmax\relax
                \draw[tau2,line width=0.6pt]
                    ({(\r+\k)/2},{\r/2}) --
                    ({(\r+\k+1)/2},{\r/2});
            \else
                \draw[tau0,line width=0.6pt]
                    ({(\r+\k)/2},{\r/2}) --
                    ({(\r+\k+1)/2},{\r/2});
            \fi
        }
    }
}

\newcommand{\NCSlopes}[1]{%
    \foreach \k/\rstart/\rend/\isblue in {#1}{
        \foreach \r in {\rstart,...,\rend}{
            \ifnum\isblue=2\relax
                \draw[tau2,line width=0.6pt]
                    ({(\r+\k)/2},{\r/2}) --
                    ({(\r+\k+1)/2},{(\r+1)/2});
            \else
                \draw[tau0,line width=0.6pt]
                    ({(\r+\k)/2},{\r/2}) --
                    ({(\r+\k+1)/2},{(\r+1)/2});
            \fi
        }
    }
}

\newcommand{\NCNewSlopes}[1]{%
    \foreach \r/\first/\bmax/\nextfirst in {#1}{
        \foreach \k in {\first,...,15}{
            \ifnum\k<\nextfirst\relax
            \else
                \ifnum\k>\bmax\relax
                    \draw[tau0,line width=0.6pt]
                        ({(\r+\k)/2},{\r/2}) --
                        ({(\r+\k+1)/2},{(\r+1)/2});
                \else
                    \draw[tau2,line width=0.6pt]
                        ({(\r+\k)/2},{\r/2}) --
                        ({(\r+\k+1)/2},{(\r+1)/2});
                \fi
            \fi
        }
    }
}

\newcommand{\NCTowerArrows}[1]{%
    \foreach \r in {0,...,8}{
        \ifnum\r<#1\relax
            \draw[tau0,tower,line width=0.6pt]
                ({7.5+\r/2},{\r/2}) --
                ({7.9+\r/2},{\r/2});
        \else
            \draw[tau2,tower,line width=0.6pt]
                ({7.5+\r/2},{\r/2}) --
                ({7.9+\r/2},{\r/2});
        \fi
    }
}

\newcommand{\NCDots}[1]{%
    \foreach \r/\first/\bmax in {#1}{
        \foreach \k in {\first,...,15}{
            \ifnum\k>\bmax\relax
                \draw ({(\r+\k)/2},{\r/2})
                    node[scale=0.8]
                    {$\color{gray!70}\bullet$};
            \else
                \draw ({(\r+\k)/2},{\r/2})
                    node[scale=0.8]
                    {$\color{blue}\bullet$};
            \fi
        }
    }
}

\begin{tikzpicture}[
    x=1cm,
    y=1cm,
    >=stealth,
    label distance=0.00001cm,
    label position=below,
    every label/.style={
        inner sep=0,
        scale=0.7
    },
    every path/.style={very thin},
    tau0/.style={
        draw=gray!70,
        fill=gray!70
    },
    tau2/.style={
        draw=blue,
        fill=blue
    },
    tower/.style={-{Stealth}}
]

\begin{scope}

    \NCPanelBase{16}{7}{7}

    \NCHorizontals{
        0/0/7,
        1/0/7,
        2/0/7,
        3/1/8,
        4/4/11,
        5/4/11,
        6/4/11,
        7/5/12,
        8/8/15
    }

    \NCSlopes{
         0/0/1/2,
         1/0/2/2,
         2/0/2/2,
         3/0/2/2,
         4/0/5/2,
         5/0/6/2,
         6/0/6/2,
         7/0/6/2,
         8/0/2/0,  8/3/7/2,
         9/0/3/0,  9/4/7/2,
        10/0/3/0, 10/4/7/2,
        11/0/3/0, 11/4/7/2,
        12/0/6/0, 12/7/7/2,
        13/0/7/0,
        14/0/7/0,
        15/0/7/0
    }

    \NCTowerArrows{9}

    \NCDots{
        0/0/7,
        1/0/7,
        2/0/7,
        3/1/8,
        4/4/11,
        5/4/11,
        6/4/11,
        7/5/12,
        8/8/15
    }

    \foreach \sx/\sy/\lx/\ly in {
        5/1/5.20/1.4,
        6/1.5/6.20/1.9,
        8/2/8.20/2.4,
        8.5/2.5/8.70/2.9,
        9/3/9.20/3.4,
        10/3.5/10.20/3.9
    }{
        \draw[red,line width=1.25pt]
            (\sx,\sy) ellipse [x radius=0.15,y radius=0.16];

        \draw[red,line width=1.25pt,
              -{Stealth[length=2.5mm,width=1.8mm]}]
            ({\sx-0.07},{\sy+0.15}) --
            ({\sx-0.49},{\sy+0.75});

        \node[red,inner sep=0.8pt,font=\normalsize]
            at (\lx+0.15,\ly-0.2) {$d_2$};}

\end{scope}

\begin{scope}[shift={(0,-6.5)}]

    \NCPanelBase{32}{15}{15}

    \NCHorizontals{
        0/0/8,
        1/0/8,
        2/0/9,
        3/1/12,
        4/4/12,
        5/4/12,
        6/4/13,
        7/5/15,
        8/8/15
    }

    \NCSlopes{
         0/0/1/2,
         1/0/2/2,
         2/0/2/2,
         3/0/2/2,
         4/0/5/2,
         5/0/6/2,
         6/0/6/2,
         7/0/6/2,
         8/0/7/2,
         9/0/1/0,  9/2/7/2,
        10/0/2/0, 10/3/7/2,
        11/0/2/0, 11/3/7/2,
        12/0/2/0, 12/3/7/2,
        13/0/5/0, 13/6/7/2,
        14/0/6/0, 14/7/7/2,
        15/0/6/0, 15/7/7/2
    }

    \NCTowerArrows{7}

    \NCDots{
        0/0/8,
        1/0/8,
        2/0/9,
        3/1/12,
        4/4/12,
        5/4/12,
        6/4/13,
        7/5/15,
        8/8/15
    }

    \foreach \x/\y in {4.5/0,5/0.5,6/1,8/1.5,8.5/2,9/2.5,10/3}{
        \draw[red,line width=1.25pt]
            (\x,\y) ellipse [x radius=0.14,y radius=0.15];
    }

    \draw[red,line width=1.25pt,-{Stealth[length=2.7mm,width=2.0mm]}]
        (4.50,0.135) -- (4.075,0.760);
    \node[red,font=\large] at (4.075,0.260) {$d_2$};

    \draw[red,line width=1.25pt,-{Stealth[length=2.7mm,width=2.0mm]}]
        (4.9,0.6) -- (4.6,1.5);
    \node[red,font=\large] at (5.335,0.510) {$d_3$};

    \draw[red,line width=1.25pt,-{Stealth[length=2.7mm,width=2.0mm]}]
        (5.9,1.1) -- (5.6,2);
    \node[red,font=\large] at (6.390,1.105) {$d_3$};

    \draw[red,line width=1.25pt,-{Stealth[length=2.7mm,width=2.0mm]}]
        (7.9,1.6) -- (7.6,2.5);
    \node[red,font=\large] at (8.465,1.600) {$d_3$};

    \draw[red,line width=1.25pt,-{Stealth[length=2.7mm,width=2.0mm]}]
        (8.4,2.1) -- (8.1,3);
    \node[red,font=\large] at (8.990,2.235) {$d_3$};
    
    \draw[red,line width=1.25pt,-{Stealth[length=2.7mm,width=2.0mm]}]
        (8.9,2.6) -- (8.6,3.5);
    \node[red,font=\large] at (9.490,2.735) {$d_3$};

    \draw[red,line width=1.25pt,-{Stealth[length=2.7mm,width=2.0mm]}]
        (9.9,3.1) -- (9.6,4);
    \node[red,font=\large] at (10.490,3.235) {$d_3$};

\end{scope}

\begin{scope}[shift={(0,-13)}]

    \NCPanelBase{64}{31}{31}

    \NCHorizontals{
        0/0/9,
        1/0/10,
        2/0/13,
        3/1/13,
        4/4/13,
        5/4/14,
        6/4/15,
        7/5/15,
        8/8/15
    }

    \NCNewSlopes{
        0/0/9/0,
        1/0/10/0,
        2/0/13/1,
        3/1/13/4,
        4/4/13/4,
        5/4/14/4,
        6/4/15/5,
        7/5/15/8
    }

    \NCTowerArrows{6}

    \NCDots{
        0/0/9,
        1/0/10,
        2/0/13,
        3/1/13,
        4/4/13,
        5/4/14,
        6/4/15,
        7/5/15,
        8/8/15
    }

    \foreach \sx/\sy/\lx/\ly in {
        5/0/5.20/0.58,
        6/0.5/6.20/1.08,
        8/1/8.20/1.58,
        8.5/1.5/8.70/2.08,
        9/2/9.20/2.58,
        10/2.5/10.20/3.08
    }{
        \draw[red,line width=1.25pt]
            (\sx,\sy) ellipse [x radius=0.15,y radius=0.16];

        \draw[red,line width=1.25pt,
              -{Stealth[length=2.5mm,width=1.8mm]}]
            ({\sx-0.07},{\sy+0.15}) --
            ({\sx-0.49},{\sy+1.20});

        \node[red,inner sep=0.8pt,font=\normalsize]
            at (\lx+0.1,\ly-0.3) {$d_4$};}

\end{scope}

\end{tikzpicture}

\caption{Differentials at each filtration at coweight $\equiv3\pmod4$.}
\label{fig:diff}
\end{figure}

\cref{thm:mainarbitrarylongdiff} is illustrated in \cref{fig:diff}. The element in \cref{thm:mainarbitrarylongdiff} is circled in red, which is the first element at a fixed filtration not in the $ko_{C_2}$-Hurewicz image, and the differential it supports depends on the 2-adic valuation of coweight plus 1, with some exceptions at filtration 0 and $(n, s_2)=(3, 1)$. Note that the coweight of a target of a $C_2$-genuine differential is one less than the source, so they are not drawn in the same chart.

To prove \cref{thm:mainarbitrary} and \cref{thm:mainarbitrarylongdiff}, we use the correspondence between the genuine Adams spectral sequence and the classical Adams spectral sequence of stunted real projective spectra established by the second author \cite{ma2026borel}. The problem is reduced to determine a family of differentials in the image-of-$J$ towers in the classical Adams spectral sequence of stunted real projective spectra. In the course of the proof, we also establish the following theorem for the differentials supported by the class one $h_0$-step below the class detecting the image-of-$J$ generator at every stem congruent to $7 \pmod 8$ in the classical Adams spectral sequence of $\bbR P^\infty_m$ for any $m$, generalizing the result of \cite[Theorem~5.1]{gllmwxyz2026hurewicz}.

\begin{theorem}[\cref{thm:RPimJdiff}]
For any $m\equiv 7,6,5$ or $3 \pmod8$ and $k\neq 0$, which satisfy $8k-9\ge m+2\max\{1,v_2(k)\}$, let $f$ be the integer such that
\[8k-1-m=\psi(2^{v_2(k)+3+f}).\]
Then, there exists a class $a'_{8k-1}\in E_2^{8k-1,f}(\bbR P_m^\infty)$ such that
\begin{enumerate}
    \item $d_{n-1}(a'_{8k-1})\ne0$ in the Adams spectral sequence of $\bbR P_m^\infty$;
    \item $a_{8k-1}=h_0a'_{8k-1}$ is a permanent cycle detecting the generator $\bar\alpha_{8k-1}$ of $j_{8k-1}(\bbR P_m^\infty)$.
\end{enumerate}
\end{theorem}

Using James periodicity \cite{brunermaymccluresteinberger1986hinfinity} and the isomorphism of \cite{belmontguillouisaksen2021c2}, we can push the differentials of \cref{thm:mainarbitrary} to the $\bbR$-motivic Adams spectral sequence in \cref{thm:mainrmotivicdiff}.

Throughout this paper, let $\AF(a)$ denote the Adams filtration of the class $a$. 

\subsection{Organization} We first review some background on $C_2$-equivariant Adams spectral sequences in \cref{sec:prelim}. The proof of \cref{thm:mainkoc2Hurewicz} occupies the next two sections. \cref{sec:cw012} treats coweight congruent to $0$, $1$, and $2 \pmod 4$, and \cref{sec:cw3} treats coweight congruent to $3 \pmod 4$.  In \cref{sec:c2diff}, we study the genuine Adams differentials and prove \cref{thm:mainarbitrarylongdiff} and \cref{thm:mainarbitrary}. We extend the results to the $\bbR$-motivic Adams spectral sequence and prove \cref{thm:mainrmotivicdiff} in \cref{sec:Rmotdiff}.

\subsection{Acknowledgments}
The first author is supported by ``the Fundamental Research Funds for the Central Universities'' No. 226-2025-00092 (China). The third author is partially supported by the AMS Centennial Research Fellowship and NSF Grant DMS-2506247. The fourth author gratefully acknowledges that this research is supported in part by the Pacific Institute for the Mathematical Sciences.

\section{Preliminaries on \texorpdfstring{$C_2$-equivariant}{C2 equivariant} homotopy}\label{sec:prelim}

We review the basics of the $\bbR$-motivic, genuine $C_2$-equivariant, and Borel $C_2$-equivariant Adams spectral sequences; references for this material may be found in \cite{duggerisaksen2010motivic,duggerisaksen2017low, guillouhillisaksenravenel2020cohomology, ma2026borel, gllmwxyz2026hurewicz}.

Let $H\bbF_2^\bbR$ and $H\bbF_2^h$ denote the $\bbR$-motivic and Borel $C_2$-equivariant Eilenberg--MacLane spectra with $\bbF_2$-coefficients, respectively; let $\mathcal{A}^{\bbR}$, $\mathcal{A}^{C_2}$, and $\mathcal{A}^{h}$ denote the $\bbR$-motivic, genuine $C_2$-equivariant, and Borel $C_2$-equivariant Steenrod algebras, respectively. Then, the $\bbR$-motivic, genuine $C_2$-equivariant, and Borel $C_2$-equivariant Adams spectral sequences of the spheres are
\begin{align*}
\leftindex^{\bbR}E_2^{s, f, w}&=\Ext_{\bbR}^{s,f,w}:=\Ext_{\calA^{\bbR}}^{s,f,w}({H\bbF_2}^\bbR_{*, *}, {H\bbF_2}^\bbR_{*, *})\implies (\pi_{s,w}^\bbR)^\wedge_2\\
\leftindex^{C_2}E_2^{s, f, w}&= \Ext_{C_2}^{s,f,w}:=\Ext_{\calA^{C_2}}^{s,f,w}({H\underline{\bbF_2}}_{*, *}, {H\underline{\bbF_2}}_{*, *}) \implies (\pi_{s,w}^{C_2})^\wedge_2\\
\leftindex^{h}E_2^{s,f,w} &= \Ext_{h}^{s,f,w} := \Ext_{\calA^h}^{s,f,w}({H\bbF_2}^h_{*, *}, {H\bbF_2}^h_{*, *})\implies (\pi_{s,w}^{C_2})^\wedge_2
\end{align*}
where $f$ denotes the Adams filtration, and $(s,w)$ in the equivariant case aligns with the chosen $RO(C_2)$-grading, while $(s, w)$ in the $\bbR$-motivic case is the pair of stem and motivic weight. Similarly, we use the grading $\Ext^{s, f}$ and $\Lambda^{s, f}$ for the classical $\Ext$-group and the Lambda algebra, where $s$ is the stem and $f$ is the Adams filtration. Our grading convention follows that of \cite{duggerisaksen2010motivic, isaksenwangxu2023stable}.

\begin{prop}[\cite{guillouhillisaksenravenel2020cohomology, belmontxuzhang2024reduced}]\label{rhobockstein}
~\begin{enumerate}
    \item The splitting $H\underline{\bbF_2}_{*, *}  \cong {H\bbF_2}^\bbR_{*, *} \oplus NC$ induces a splitting
    \[\Ext_{C_2}=\Ext_\bbR\oplus \Ext_{NC}\]
    where $\Ext_{NC} = \Ext_{\mathcal{A}^{C_2}}(H\underline{\bbF_2}_{*, *} , NC)$.
    \item There is a $\rho$-Bockstein spectral sequence converging to $\Ext_{C_2}$ such that under the splitting in part (1), the spectral sequence decomposes as
    \[E_1^+=\Ext_\bbC[\rho]\implies \Ext_\bbR\]
    \[E_1^-\implies \Ext_{NC}\] 
    where $\Ext_\bbC$ is the $E_2$-page of the $\bbC$-motivic Adams spectral sequence. A Bockstein differential $d_r$ takes a class $x$ of degree $(s,f,w)$ to a class $d_r(x)$ of degree $(s-1, f+1, w)$.
    \item $E_1^-$ is generated over $\bbF_2$ by elements of the following two types:
    \begin{itemize}
        \item Elements of the form $\frac{\theta}{\rho^a \tau^b}x$ where $a, b \geq 0$, and $x$ is an element of $\Ext_\bbC$ that is $\tau$-free and not divisible by $\tau$. If $x$ has degree $(s, f, w)$ in $\Ext_\bbC$, then $\frac{\theta}{\rho^a \tau^b}x$ has degree $(s+a,f, w+a+b+2)$.
        \item Elements of the form $\frac{Q}{\rho^a \tau^b}x$ where $0\leq a, 0\leq b\leq k$, and $x$ is an element of $\Ext_\bbC$ that is $\tau$-torsion and divisible by $\tau^k$ but not $\tau^{k+1}$. If $x$ has degree $(s, f, w)$ in $\Ext_\bbC$, then $\frac{Q}{\rho^a \tau^b}x$ has degree $(s+a+1,f-1, w+a+b+1)$. \tqed
\end{itemize}
\end{enumerate}
\end{prop}

The relationship between the genuine and the Borel $C_2$-equivariant Adams spectral sequences is as follows.

\begin{prop}[{\cite[Theorem~6.2]{ma2026borel}}]\label{genuinevsborel}
    \[\Ext_{h}^{s,f,w}\cong H\left(\Ext_{\bbR}^{s,f,w}\oplus\Ext_{NC}^{s,f-1,w},\delta\right),\]
    where $\delta$ is the composition map
    \[\Ext_{NC}^{s,f-1,w}\hookrightarrow\Ext_{C_2}^{s,f-1,w}\xrightarrow{d_2}\Ext_{C_2}^{s-1,f+1,w}\to\Ext_{\bbR}^{s-1,f+1,w}. \tag*{$\triangleleft$}\]
\end{prop}

In particular, there is a natural map
\[\varphi:\Ext_{h}^{s,f,w}\to\Ext_{NC}^{s,f-1,w}.\]
When $w\ge s+2$, $\varphi$ is an isomorphism since both $\Ext_{\bbR}^{s,f,w}$ and $\Ext_{\bbR}^{s-1,f+1,w}$ are trivial. Furthermore, since $\Ext_{\bbR}^{s,f-1,w}$ is trivial as well, we have
\[\Ext_{h}^{s,f,w}\cong\Ext_{C_2}^{s,f-1,w}.\]

Let $j$ be the Borel completion map $H\underline{\bbF_2}\to H\bbF_2^h$. It induces a map
\[j_*:\leftindex^{C_2}E_1^{s,f,w}\to\leftindex^hE_1^{s,f,w},\]
between the $E_1$-pages of the genuine and Borel $C_2$-equivariant Adams spectral sequences, which is trivial when $w\ge s+2$. The differentials in the genuine and Borel Adams spectral sequences have the following correspondence.

\begin{prop}[{\cite[Theorem~6.4, 6.5]{ma2026borel}}]\label{d(NC)}
~\begin{enumerate}
        \item Let $z\in\leftindex^{C_2}{E}_1^{s,f,w}$ be an element with $j_*z=0$. Suppose $z$ supports a nontrivial differential $d_r^{C_2}([z])=[z']$, where $r\ge2$ and $z'\in\leftindex^{C_2}E_1^{s-1,f+r,w}$. Suppose further that $j_*z'=0$. Then there exists an element $x\in\leftindex^hE_1^{s,f+1,w}$ surviving to $\leftindex^hE_2$ with $\varphi([x])=[z]\in\leftindex^{C_2}E_2$, and an element $x'\in\leftindex^hE_1^{s-1,f+r+1,w}$ surviving to $\leftindex^hE_r$ with $\varphi([x'])=[z']\in\leftindex^{C_2}E_2$, such that $\leftindex^hd_r([x])=[x']$.
        \item Let $z\in\leftindex^{C_2}{E}_1^{s,f,w}$ be an element with $j_*z=0$. Suppose $z$ survives to $\leftindex^{C_2}E_{\infty}$ and detects $\hat{z}\in\pi^{C_2}_{s,w}$. Then there exists an element $x\in\leftindex^hE_1^{s,f+1,w}$ surviving to $\leftindex^hE_{\infty}$ and detecting $\hat{z}$, such that $\varphi([x])=[z]$. \tqed
\end{enumerate}
\end{prop}

On the other hand, the Borel Adams spectral sequence is related to the classical Adams spectral sequences for the stunted real projective spectra in the sense that the following two Mahowald squares are isomorphic, as shown in \cite[Section~3]{ma2026borel}:

\begin{equation}
    \begin{aligned}
\xymatrix@C=1cm{
 & \Ext_{\calA^h}\left({H\bbF_2}^h_{*,*}/\rho\right)[\rho] \ar@{=>}[rd]|{\textbf{algebraic }\mathbf{\rho-}\textbf{Bockstein SS}} \ar@{=>}[ld]|{\textbf{Borel Adams SS}} & \\
\pi_{*,*}^{C_2}\left(S^0/\rho\right)^\wedge_2[\rho] \ar@{=>}[rd]|{\textbf{topological }\mathbf{\rho-}\textbf{Bockstein SS}} & & \Ext_{\calA^h}\left({H\bbF_2}^h_{*,*}\right) \ar@{=>}[ld]|{\textbf{Borel Adams SS}}\\
 & \pi_{*,*}^{C_2}(S^0)^\wedge_2. & \\
}
\end{aligned}
\end{equation}

\begin{equation}\label{eq:mahowaldsq}
    \begin{aligned}
\xymatrix@!C@=1cm{
 & \bigoplus\Ext(\bbF_2) \ar@{=>}[rd]|{\textbf{algebraic Atiyah-Hirzebruch SS}} \ar@{=>}[ld]|{\textbf{Adams SS}} & \\
\bigoplus\pi_*\mathbb{S}^\wedge_2 \ar@{=>}[rd]|{\textbf{topological Atiyah-Hirzebruch SS}} & & \Ext(\varprojlim\limits_kH_*\bbR P_{-k}^{-w-1}) \ar@{=>}[ld]|{\textbf{Adams SS}}\\
 & \left(\pi_*\bbR P_{-\infty}^{-w-1}\right)^\wedge_2. & \\
}\end{aligned}
\end{equation}

Furthermore, for the lower right spectral sequences in the above squares, we have the following description.

\begin{prop}[{\cite[Theorem~3.3,~4.1,~4.2]{ma2026borel}}]\label{prop:BorelandRPAdams}
The Borel Adams spectral sequence of the $C_2$-equivariant sphere
\[
    \Ext_{h}^{s,f,w}\implies\pi_{s,w}^{C_2}(S^0)^\wedge_2
\]
is either isomorphic to the classical Adams spectral sequence of the stunted real projective spectra
\[\Ext^{s-w,f-1}\left(\Sigma\bbR P_{-\infty}^{-w-1}\right)\implies \left(\pi_{s-w}\Sigma\bbR P_{-\infty}^{-w-1}\right)^\wedge_2\]
when $w>0$, or isomorphic to
\[\Ext^{s-w,f-1}\left(\bbR P_{-w}^{\infty}\right)\oplus\Ext^{s-w,f}\implies\left(\pi_{s-w}\bbR P_{-w}^{\infty}\right)^\wedge_2\oplus\pi_{s-w}S^\wedge_2\]
when $w\le0$.
\tqed
\end{prop}

The cofiber sequence
\[\bbR P_{-\infty}^\infty\to\bbR P_{-w}^\infty\to\Sigma\bbR P_{-\infty}^{-w-1},\]
and Lin's theorem \cite{lin1980on} imply that we have the 2-adic equivalence $\tau_{\le-2}(\Sigma\bbR P_{-\infty}^{-w-1})\simeq\tau_{\le-2}(\bbR P_{-w}^\infty)$. In particular, when $w\ge\max\{s+2,0\}$, we have
\[\Ext^{s-w,f-1}\left(\Sigma\bbR P_{-\infty}^{-w-1}\right)\cong\Ext^{s-w,f-1}\left(\bbR P_{-w}^\infty\right).\]

\section{Hurewicz image at coweight 0, 1, or 2
\texorpdfstring{$\pmod4$}{modulo 4}}
\label{sec:cw012}

In this section, we determine the Hurewicz image in coweights congruent to $0, 1, 2 \pmod 4$ by comparing the computation of $\pi_\star^{C_2} ko_{C_2}$ \cite{guillouhillisaksenravenel2020cohomology} with the Bredon--Landweber region of \cite{guillouisaksen2020bredon} and the $k\bbR$-Hurewicz image in \cite{mashixuyangzhang2026kr}.

We use the notation $\theta$ as in \cite{gllmwxyz2026hurewicz, mashixuyangzhang2026kr}. Recall from \cite{guillouhillisaksenravenel2020cohomology} that there are two classes
\[
    |a|=(4,3,2), \qquad |b|=(8,4,4)
\]
in the Adams spectral sequence of $ko_{C_2}$. Consequently, multiplication by $b^\ell$ raises the coweight by $4\ell$.

\subsection{Coweight congruent to zero}
At coweights divisible by $4$, we use notations $\rho$, $\eta$, $\alpha$, $\beta$, and $\omega$ of
\cite[Section~11]{guillouhillisaksenravenel2020cohomology} for the corresponding homotopy classes in $\pi_\star^{C_2} ko_{C_2}$, whose bidegrees are
\[
    |\rho|=(-1,-1),\qquad
    |\eta|=(1,1),\qquad
    |\alpha|=(4,4),\qquad
    |\beta|=(8,8),\qquad
    |\omega|=(0,0).
\]
The classes $\eta$, $\alpha$, $\beta$, and $\omega$ are
detected by
\[
    h_1,\qquad
    Qh_1^3,\qquad
    \frac{Qh_1^4}{\rho^3},\qquad
    h_0,
\]
in the Adams spectral sequence, respectively. They satisfy
\begin{equation}\label{eq:cw0-homotopy-relations}
    \omega=2+\rho\eta,\qquad
    \rho\omega=\eta\omega=0,\qquad
    \rho\alpha=\eta^3,\qquad
    \rho^3\beta=\eta\alpha,\qquad
    \alpha^2=4\beta.
\end{equation}

We first consider the coweight-0 case.

\begin{prop}\label{prop:cw=0}
The Hurewicz image of $ko_{C_2}$ at coweight zero is
summarized in Table~\ref{table:cw=0}. Here, $\ell\geq 0$.

\begin{table}[htbp]
    \centering
    \setlength{\tabcolsep}{5pt}
    \renewcommand{\arraystretch}{1.4}
    \begin{tabular}{@{}lcc@{}}
        \toprule
        Stem $s$
        & $\pi_{s,s}^{C_2}ko_{C_2}$
        & $\im(\iota_{ko_{C_2}})_{s,s}$\\
        \midrule

        $s<0$
        & $\bbZ\{\rho^{-s}\}$
        & $\bbZ\{\rho^{-s}\}$\\

        $s=0$
        & $A(C_2)$
        & $A(C_2)$\\

        $8\ell,\ \ell\geq1$
        & $\bbZ\{\beta^\ell, \rho\eta\beta^\ell\}$
        & $\bbZ\{\rho\eta\beta^\ell\}$\\

        $8\ell+r,\ 1\leq r\leq3$
        & $\bbZ\{\eta^r\beta^\ell\}$
        & $\bbZ\{\eta^r\beta^\ell\}$\\

        $8\ell+4$
        & $\bbZ\{\alpha\beta^\ell, \eta^4\beta^\ell\}$
        & $\bbZ\{\eta^4\beta^\ell\}$\\

        $8\ell+r,\ 5\leq r\leq7$
        & $\bbZ\{\rho^{8-r}\beta^{\ell+1}\}$
        & $\bbZ\{\rho^{8-r}\beta^{\ell+1}\}$\\
        \bottomrule
    \end{tabular}
    \vspace{0.2cm}
    \caption{The Hurewicz image in coweight zero.}
    \label{table:cw=0}
\end{table}
\end{prop}

\begin{proof}
The homotopy groups $\pi_{s, s}^{C_2}ko_{C_2}$ follow from
\cite[Proposition~11.13]
{guillouhillisaksenravenel2020cohomology}.
In particular, every group is torsion-free.

The case $s\leq 0$ follows from the factorization in \cref{eq: kotokR} and the $k\bbR$-Hurewicz image. The case $s=0$ follows from the identification $\pi_{0,0}^{C_2}S^0\cong A(C_2)$. 

For $s>0$, by \cite[Proposition~10.18]{guillouhillisaksenravenel2020cohomology}, 
\[\Phi^{C_2}(ko_{C_2})=\bigvee_{k\geq 0}\Sigma^{4k} H\bbZ.\]
Therefore, by \cref{eq:cw0-homotopy-relations}, we have
\begin{equation}\label{eq:geofixalphabeta}
    \Phi^{C_2}(\rho)=1,\qquad
    \Phi^{C_2}(\eta)=-2,\qquad
    \Phi^{C_2}(\alpha)=-8,\qquad
    \Phi^{C_2}(\beta)=16.
\end{equation}
By \cite{bredon1968equivariant,landweber1969equivariant,guillouisaksen2020bredon}, for $s>0$, the image of the geometric fixed-point
\[
    \Phi^{C_2}:\pi_{s,s}^{C_2}S^0\longrightarrow\pi_0S^0
\]
is the ideal generated by
\[
    \begin{cases}
        2^{4\ell+1} , &s=8\ell,\ \mathrm{or}\ 8\ell +1\\
        2^{4\ell+2}, &s=8\ell+2,\\
        2^{4\ell+3}, &s=8\ell+3,\\
        2^{4\ell+4}, &s=8\ell+j,\ 4\leq j\leq7.
    \end{cases}
\]

When $s$ is not divisible by $4$, $\pi_{s,s}^{C_2}ko_{C_2}$ has rank 1, and therefore the $\Phi^{C_2}$ is injective on $\pi_{s,s}^{C_2}ko_{C_2}$. Comparing the images in the commutative diagram
\[\begin{tikzcd}
{\pi_{s, s}^{C_2}S^0} \arrow[r, "\Phi^{C_2}"] \arrow[d, "\iota_{ko_{C_2}}"'] & \pi_0 S^0 \arrow[d, "\iota_{H\bbZ}"] \\
{\pi_{s, s}^{C_2}ko_{C_2}} \arrow[r, "\Phi^{C_2}"]                           & \pi_0 H\bbZ,                         
\end{tikzcd}\]
the generators in \cref{table:cw=0} map, up to sign, to the corresponding generator of the geometric fixed-point image of the sphere. Therefore, each element is in the $ko_{C_2}$-Hurewicz image.

When $s>0$ is divisible by $4$, consider the commutative diagram induced by $\Res^{C_2}_e$
\[\begin{tikzcd}
{\pi_{s, s}^{C_2}S^0} \arrow[r, "\Res^{C_2}_e"] \arrow[d, "\iota_{ko_{C_2}}"'] & \pi_s S^0 \arrow[d, "\iota_{ko}"] \\
{\pi_{s, s}^{C_2}ko_{C_2}} \arrow[r, "\Res^{C_2}_e"]                           & \pi_s ko.                         
\end{tikzcd}\]
We know that $\iota_{ko}$ is trivial in these degrees. Therefore, any classes in $\pi_{s,s}^{C_2}ko_{C_2}$ whose restriction is nontrivial must not be in the $ko_{C_2}$-Hurewicz image. By \cite{guillouhillisaksenravenel2020cohomology}, the kernels of restriction are
\[
\begin{aligned}
\ker\left(\Res^{C_2}_e:\pi_{8\ell,8\ell}^{C_2}ko_{C_2}\longrightarrow\pi_{8\ell}ko\right)&=\bbZ\{\rho\eta\beta^\ell\},
        &&\ell\geq1,\\
    \ker\left( \Res^{C_2}_e:\pi_{8\ell+4,8\ell+4}^{C_2}ko_{C_2}\longrightarrow\pi_{8\ell+4}ko \right) &= \bbZ\{\eta^4\beta^\ell\}, &&\ell\geq0.
\end{aligned}
\]
Therefore, the geometric fixed point map is injective on the kernels.
By \cref{eq:geofixalphabeta}
\[\Phi^{C_2}(\rho \eta\beta^\ell)=-2^{4\ell+1}, \qquad \Phi^{C_2}(\eta^4\beta^{\ell})=2^{4\ell+4}.\]
Comparing with the above image of the geometric fixed point on $\pi_{s, s}^{C_2}S^0$, the classes $\rho \eta\beta^\ell$ and $\eta^4\beta^{\ell}$ are all in the $ko_{C_2}$-Hurewicz images.
\end{proof}

We now consider nonzero coweights. We use the same notation
\[
    \tau^4\in\pi_{0,-4}^{C_2}ko_{C_2}
\]
as in \cite{guillouhillisaksenravenel2020cohomology}.

\begin{prop}\label{prop:cw0-nonzero}
The Hurewicz image of $ko_{C_2}$ at nonzero coweight divisible by 4 is summarized in Table~\ref{table:cwneq0}. Here, $\ell\geq 0$. In particular, the nontrivial Hurewicz image is concentrated at stem 0.
\begin{table}[htbp]
    \centering
    \setlength{\tabcolsep}{5pt}
    \renewcommand{\arraystretch}{1.4}
    \begin{tabular}{@{}lcc@{}}
        \toprule
        Stem $s$
        & $\pi_{s,w}^{C_2}ko_{C_2}$
        & $\im(\iota_{ko_{C_2}})_{s,w}$\\
        \midrule
        \multicolumn{3}{@{}l}{
            Positive coweight: $s-w=4k$, with $k\geq1$.
        }\\
        \midrule

        $s<0$
        & $\bbZ\{\tau^{4k}\rho^{-s}\}$
        & $0$\\

        $s=0$
        & $\bbZ\{\tau^{4k}, \tau^{4k}h_0\}$
        & $\bbZ\{\tau^{4k}h_0\}$\\

        $8\ell,\ \ell\geq1$
        & $
            \bbZ\{\tau^{4k}\beta^\ell
            , \tau^{4k}\rho\eta\beta^\ell\}
          $
        & $0$\\

        $8\ell+r,\ 1\leq r\leq3$
        & $\bbZ\{\tau^{4k}\eta^r\beta^\ell\}$
        & $0$\\

        $8\ell+4$
        & $
            \bbZ\{\tau^{4k}\alpha\beta^\ell
            ,\tau^{4k}\eta^4\beta^\ell\}
          $
        & $0$\\

        $8\ell+r,\ 5\leq r\leq7$
        & $\bbZ\{\tau^{4k}\rho^{8-r}\beta^{\ell+1}\}$
        & $0$\\

        \midrule
        \multicolumn{3}{@{}l}{
            Negative coweight: $s-w=-4k$, with $k\geq1$.
        }\\
        \midrule

        $s=0$
        & $\bbZ\left\{\frac{\theta}{\tau^{4k-2}}\right\}$
        & $\bbZ\left\{\frac{\theta}{\tau^{4k-2}}\right\}$\\

        $8\ell,\ \ell\geq1$
        & $\bbZ\left\{
            \frac{\theta}{\tau^{4(k+\ell)-2}}b^\ell
          \right\}$
        & $0$\\

        $8\ell+4$
        & $\bbZ\left\{
            \frac{\theta}{\tau^{4(k+\ell)}}ab^\ell
          \right\}$
        & $0$\\

        Otherwise
        & $0$
        & $0$\\

        \bottomrule
    \end{tabular}
    \vspace{0.2cm}
    \caption{The Hurewicz image in nonzero coweights
    divisible by $4$.}
    \label{table:cwneq0}
\end{table}
\end{prop}

\begin{proof}
The homotopy groups $\pi_{s, w}^{C_2}ko_{C_2}$ follow from
\cite[Propositions~11.17 and~11.20]
{guillouhillisaksenravenel2020cohomology}. In particular, all the homotopy groups under consideration are torsion-free.

Since $\pi_{s,w}^{C_2}S^0$ is torsion unless $s=0$ or
$s-w=0$ \cite{greenleesquigley2023ranks, belmontxuzhang2024reduced}, the Hurewicz map in these degrees must have trivial image unless at stem 0.

For stem 0, the claim follows from \cref{eq: kotokR} and comparison with \cite{gllmwxyz2026hurewicz, mashixuyangzhang2026kr}.
\end{proof}

\subsection{Coweights congruent to one}

\begin{prop}\label{prop:cw=1}
The Hurewicz image of $ko_{C_2}$ at coweight congruent to $1$ modulo $4$ is summarized in \cref{table:cw1}. Here, $k, \ell \geq 0$. In particular, the map
\[
    \iota_{ko_{C_2}}\colon
    \pi_{s,w}^{C_2}S^0
    \longrightarrow
    \pi_{s,w}^{C_2}ko_{C_2}
\]
is surjective whenever $s-w\equiv1\pmod4$.

\begin{table}[htbp]
    \centering
    \setlength{\tabcolsep}{5pt}
    \renewcommand{\arraystretch}{1.4}
    \begin{tabular}{@{}lcc@{}}
        \toprule
        Stem $s$
        & $\pi_{s,w}^{C_2}ko_{C_2}$
        & $\im(\iota_{ko_{C_2}})_{s,w}$\\
        \midrule
        \multicolumn{3}{@{}l}{
            Positive-cone representatives:
            $s-w=4(k+\ell)+1$.
        }\\
        \midrule

        $8\ell$
        & $\bbF_2\{\rho\tau^{4k+1}h_1b^\ell\}$
        & $\bbF_2\{\rho\tau^{4k+1}h_1b^\ell\}$\\

        $8\ell+1$
        & $
            \bbF_2\big\{\{\tau^{4k+1}h_1b^\ell\},
            \{\rho\tau^{4k+1}h_1^2b^\ell\}\big\}
         $
        & $
            \bbF_2\big\{\{\tau^{4k+1}h_1b^\ell\},
            \{\rho\tau^{4k+1}h_1^2b^\ell\}\big\}
         $\\

        $8\ell+2$
        & $\bbF_2\{\tau^{4k+1}h_1^2b^\ell\}$
        & $\bbF_2\{\tau^{4k+1}h_1^2b^\ell\}$\\

        \midrule
        \multicolumn{3}{@{}l}{
            Negative-cone representatives:
            $s-w=4(\ell-k)-3$.
        }\\
        \midrule

        $8\ell$
        & $\bbF_2\{
            \frac{\theta}{\tau^{4k+1}}b^\ell
          \}$
        & $\bbF_2\{
            \frac{\theta}{\tau^{4k+1}}b^\ell
          \}$\\

        $8\ell+1$
        & $
            \bbF_2\big\{\{
                \frac{\theta}{\rho\tau^{4k+1}}b^\ell
              \},
            \{
                \frac{\theta}{\tau^{4k+1}}h_1b^\ell
              \}\big\}
          $
        & $\bbF_2\big\{\{
                \frac{\theta}{\rho\tau^{4k+1}}b^\ell
              \},
            \{
                \frac{\theta}{\tau^{4k+1}}h_1b^\ell
              \}\big\}$\\

        $8\ell+2$
        & $\bbF_2\left\{
            \frac{\theta}{\rho\tau^{4k+1}}h_1b^\ell
          \right\}$
        & $\bbF_2\left\{
            \frac{\theta}{\rho\tau^{4k+1}}h_1b^\ell
          \right\}$\\

        \midrule
        Otherwise
        & $0$
        & $0$\\

        \bottomrule
    \end{tabular}
    \vspace{0.2cm}
    \caption{The Hurewicz image in coweights congruent
    to $1$ modulo $4$.}
    \label{table:cw1}
\end{table}
\end{prop}

\begin{proof}
The homotopy groups $\pi_\star^{C_2} ko_{C_2}$ are given by \cite[Proposition~11.22]{guillouhillisaksenravenel2020cohomology}.

First consider the positive-cone representatives.
By \cite{mashixuyangzhang2026kr}, the classes
\[
    \{\tau^{4k+1}P^\ell h_1\}
        \in\pi_{8\ell+1,4\ell-4k}^{C_2}S^0
\]
have nonzero $k\bbR$-Hurewicz images. Under the factorization of \cref{eq: kotokR}, their $ko_{C_2}$-Hurewicz images are therefore of the form
\begin{equation}\label{eq:cw1-positive-lift}
    \{\tau^{4k+1}h_1b^\ell\} + \epsilon\{\rho\tau^{4k+1}h_1^2b^\ell\}, \qquad \epsilon\in\bbF_2.
\end{equation}
Since $\{\rho h_1\}$ is in the Hurewicz image by \cref{prop:cw=0}, multiplying it by $\tau^{4k+1}h_1 b^\ell+\epsilon \rho\tau^{4k+1}h_1^2b^\ell$ shows that
\[
    \{\rho\tau^{4k+1}h_1^2b^\ell\}
\]
is also in the $ko_{C_2}$-Hurewicz image. Hence
$\{\rho\tau^{4k+1}h_1^2b^\ell\}$ and $\{\tau^{4k+1}h_1b^\ell\}$ are both in the $ko_{C_2}$-Hurewicz image. Multiplication by $\rho$ and $\eta$ then implies $ \{\rho\tau^{4k+1}h_1b^\ell\}, \{\tau^{4k+1}h_1^2b^\ell\}$ are in the $ko_{C_2}$-Hurewicz image as well. This proves the claim for the positive-cone family.

For the negative-cone family, by \cite{mashixuyangzhang2026kr},
\[
    c_*\bigl(
        \{
            \frac{\theta}{\rho\tau^{4k+1}}b^\ell
        \}
    \bigr)
\]
are in the $k\bbR$-Hurewicz image for all $k,\ell\geq0$. Consequently, the $ko_{C_2}$-Hurewicz images contain classes of the form
\begin{equation}\label{eq:cw1-negative-lift}
    \{
        \frac{\theta}{\rho\tau^{4k+1}}b^\ell
    \} + \epsilon
    \{
        \frac{\theta}{\tau^{4k+1}}h_1b^\ell
    \},
    \qquad \epsilon\in\bbF_2.
\end{equation}
The same argument shows that
\[\{\frac{\theta}{\tau^{4k+1}}h_1b^\ell\},\ \{\frac{\theta}{\rho\tau^{4k+1}}b^\ell\},\ \{\frac{\theta}{\tau^{4k+1}}b^\ell \},\ \mathrm{and}\ \{\frac{\theta}{\rho\tau^{4k+1}}h_1b^\ell\}\]
are in the $ko_{C_2}$-Hurewicz images.
\end{proof}

\subsection{Coweights congruent to two}

\begin{prop}\label{prop:cw=2}
The Hurewicz image of $ko_{C_2}$ at coweight congruent to $2$ modulo $4$ is summarized in \cref{table:cw2}. Here $k, \ell\geq 0$.
\end{prop}

\begin{table}[htbp]
    \centering
    \setlength{\tabcolsep}{5pt}
    \renewcommand{\arraystretch}{1.4}
    \begin{tabular}{@{}lcc@{}}
        \toprule
        Stem $s$
        & $\pi_{s,w}^{C_2}ko_{C_2}$
        & $\im(\iota_{ko_{C_2}})_{s,w}$\\
        \midrule
        \multicolumn{3}{@{}l}{
            Positive-cone representatives:
            $s-w=4(k+\ell)+2$.
        }\\
        \midrule

        $0\;(\ell=0)$
        & $\bbZ\{\tau^{4k+2}h_0\}$
        & $\bbZ\{\tau^{4k+2}h_0\}$\\

        $8\ell,\ \ell\geq1$
        & $\bbZ\{\tau^{4k+2}h_0b^\ell\}$
        & $0$\\

        $8\ell+1$
        & $\bbF_2\{\rho\tau^{4k+2}h_1^2b^\ell\}$
        & $\bbF_2\{\rho\tau^{4k+2}h_1^2b^\ell\}$\\

        $8\ell+2$
        & $\bbF_2\big\{\{\tau^{4k+2}h_1^2b^\ell\},
            \{\rho\tau^{4k+2}h_1^3b^\ell\}\big\}$
        & $\bbF_2\big\{\{\tau^{4k+2}h_1^2b^\ell\},
            \{\rho\tau^{4k+2}h_1^3b^\ell\}\big\}$\\

        $8\ell+3$
        & $\bbF_2\{\tau^{4k+2}h_1^3b^\ell\}$
        & $\bbF_2\{\tau^{4k+2}h_1^3b^\ell\}$\\

        $8\ell+4$
        & $\bbZ\{\tau^{4k}ab^\ell\}$
        & $0$\\

        \midrule
        \multicolumn{3}{@{}l}{
            Negative-cone representatives:
            $s-w=4(\ell-k)-2$.
        }\\
        \midrule

        $0\;(\ell=0)$
        & $\bbZ\left\{\frac{\theta}{\tau^{4k}}\right\}$
        & $\bbZ\left\{\frac{\theta}{\tau^{4k}}\right\}$\\
        
        $8\ell,\ \ell\geq1$
        & $\bbZ\left\{
            \frac{\theta}{\tau^{4k}}b^\ell
          \right\}$
        & $0$\\

        $8\ell+1$
        & $\bbF_2\left\{
            \frac{\theta}{\tau^{4k}}h_1b^\ell
          \right\}$
        & $\bbF_2\left\{
            \frac{\theta}{\tau^{4k}}h_1b^\ell
          \right\}$\\

        $8\ell+2$
        & $
            \bbF_2\big\{\{\frac{\theta}{\rho\tau^{4k}}h_1b^\ell\},
            \{\frac{\theta}{\tau^{4k}}h_1^2b^\ell\}\big\}
          $
        & $
            \bbF_2\big\{\{\frac{\theta}{\rho\tau^{4k}}h_1b^\ell\},
            \{\frac{\theta}{\tau^{4k}}h_1^2b^\ell\}\big\}
          $\\

        $8\ell+3$
        & $\bbF_2\left\{
            \frac{\theta}{\rho\tau^{4k}}h_1^2b^\ell
          \right\}$
        & $\bbF_2\left\{
            \frac{\theta}{\rho\tau^{4k}}h_1^2b^\ell
          \right\}$\\

        $8\ell+4$
        & $\bbZ\left\{
            \frac{\theta}{\rho^2\tau^{4k}}h_1^2b^\ell
          \right\}$
        & $0$\\

        \midrule
        Otherwise
        & $0$
        & $0$\\

        \bottomrule
    \end{tabular}
    \vspace{0.2cm}
    \caption{The Hurewicz image in coweights congruent
    to $2$ modulo $4$.}
    \label{table:cw2}
\end{table}

\begin{proof}
The homotopy groups follow from \cite[Proposition~11.25]{guillouhillisaksenravenel2020cohomology}.
For the torsion-free generators, combining \cite{belmontxuzhang2024reduced} and the results of \cite{gllmwxyz2026hurewicz, mashixuyangzhang2026kr}, we have that the only classes in the $ko_{C_2}$-Hurewicz images are
\[
    \{\tau^{4k+2}h_0\},
    \qquad
    \left\{\frac{\theta}{\tau^{4k}}\right\}.
\]

All the torsion generators are in the $ko_{C_2}$-Hurewicz images. This follows from \cref{prop:cw=1} and considering multiplication with $\rho, h_1$ or $\tau h_1$.
\end{proof}

\section{Hurewicz image at coweight 3 \texorpdfstring{$\pmod 4$}{(mod 4)}}\label{sec:cw3}

We turn to the calculation for coweight congruent to $3\pmod 4$, which underlies the last part of \cref{thm:mainkoc2Hurewicz}.

The calculation of \cite{guillouhillisaksenravenel2020cohomology} shows that the homotopy groups of $ko_{C_2}$ vanish at positive coweights congruent to $3\pmod 4$. Therefore, we only need to focus on negative coweights. 

By \cite[Remark~11.27]{guillouhillisaksenravenel2020cohomology}, for $s-w\leq -2, w\geq 1$,
\[\pi_{s, w}ko_{C_2} \cong ko_{s-w}(\bbR P^\infty_{-w}) \cong ko^{w-s-1}(\bbR P^{w-1}).\]
Moreover, the last group is computed to be the following.

\begin{lemma}\label{lem:korp}
For $k\geq 1$ and $n\geq 4k$,
    \[ko^{4k}(\bbR P^n)=\begin{cases}
        \bbZ/2^{4l+1} \quad &\mathrm{if} \ n-4k=8l  \\
        \bbZ/2^{4l+2} \quad &\mathrm{if} \ n-4k=8l+1  \\
        \bbZ/2^{4l+3} \quad &\mathrm{if} \ n-4k=8l+2  \\
        \bbZ/2^{4l+3} \quad &\mathrm{if} \ n-4k=8l+3  \\
        \bbZ/2^{4l+4} \quad &\mathrm{if} \ n-4k=8l+4  \\
        \bbZ/2^{4l+4} \quad &\mathrm{if} \ n-4k=8l+5  \\
        \bbZ/2^{4l+4} \quad &\mathrm{if} \ n-4k=8l+6  \\
        \bbZ/2^{4l+4} \quad &\mathrm{if} \ n-4k=8l+7  \\
    \end{cases}\]
\end{lemma}
\begin{proof}
    See \cite{davismahowald1984spectrum, guillouhillisaksenravenel2020cohomology}.
\end{proof}

We first record the following factorization proved in \cite{federgitlerlam1977composition, milgramstruttzvengrowski1977projective}.

\begin{lemma}\label{lem:projectivestems}
    Consider the following diagram
    \[\begin{tikzcd}
                                                    & S^{-m-1} \arrow[d, dashed] \arrow[rd, "j_{\psi(k)-1}"] &                \\
\bbR P^{\infty}_{-m-\psi(k)-1} \arrow[r, two heads] & \bbR P^{\infty}_{-m-\psi(k)} \arrow[r]     & S^{-m-\psi(k)}
\end{tikzcd}\]
where the bottom row is the canonical cofiber sequence of stunted projective spectra and $j_{\psi(k)-1}$ denotes the generator of the image-of-$j$ at stem $\psi(k)-1$.

Then, $j_{\psi(k)-1}$ factors through $\bbR P^\infty_{-m-\psi(k)}$ if
\begin{enumerate}
    \item $3\leq v_2(m)\leq v_2(k)$,
    \item or $v_2(m)=2, v_2(k)\geq 6$,
    \item or $v_2(m)=2$, and $j_{8}=\eta\sigma$ is replaced by $\epsilon$ or $j_9$ is replaced by $\eta\epsilon$.
\end{enumerate}
\end{lemma}
\begin{proof}
    ~\begin{enumerate}
        \item After taking the Spanier--Whitehead dual, this is a restatement of \cite[Theorem~7.1]{federgitlerlam1977composition}.
        \item The base cases for $v_2(k)=6, 7$ are shown in \cite[Table~II]{milgramstruttzvengrowski1977projective}. Inductively, assume the claim holds for $v_2(k)\leq q$. 

        If $q\equiv 0, 3 \pmod 4$, then for any $k'$ with $v_2(k')=q+1$, \[j_{\psi(k')-1}=j_{\psi(\frac{k'}{2})-1}\cdot \eta.\] 
        By \cite[Theorem~5.1]{federgitlerlam1977composition}, $j_{\psi(\frac{k'}{2})-1}$ admitting a factorization implies $j_{\psi(k')-1}$ also does.

        If $q\equiv 1 \pmod 4$, then for any $k'$ with $v_2(k')=q+1$, there is a Toda bracket 
        \[\langle j_{\psi(\frac{k'}{2})-1}, \eta, 2\rangle \ni j_{\psi(k')-1}.\]
        By \cite[Theorem~6.3]{federgitlerlam1977composition}, $j_{\psi(\frac{k'}{2})-1}$ admitting a factorization implies $j_{\psi(k')-1}$ also does.

        If $q\equiv 2 \pmod 4$, then for any $k'$ with $v_2(k')=q+1$, there is a Toda bracket 
        \[\langle j_{\psi(\frac{k'}{16})-1}, 8\sigma, 2\rangle \ni j_{\psi(k')-1}.\]
        By \cite[Theorem~6.2]{federgitlerlam1977composition}, $j_{\psi(\frac{k'}{16})-1}$ admitting a factorization implies $j_{\psi(k')-1}$ also does.
        
        \item This is given in \cite[Table~II]{milgramstruttzvengrowski1977projective}.
    \end{enumerate}
\end{proof}

Recall that there exists a factorization
    
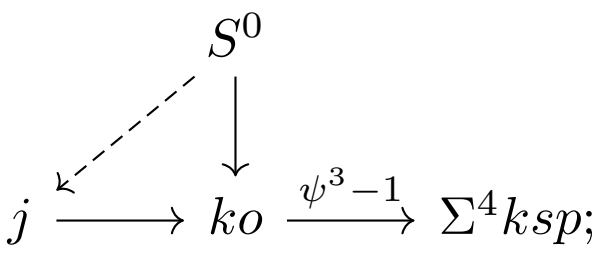
\begin{equation}\label{eq:jkoksp}
        \begin{tikzcd}
            & S^0 \arrow[d] \arrow[ld, dashed] &              \\
j \arrow[r] & ko \arrow[r, "\psi^3-1"]       & \Sigma^4 ksp;
\end{tikzcd}
    \end{equation}
see, for example, \cite{brunerrognes2021adams}. The bottom cofiber sequence induces a long exact sequence
    \[\cdots \overset{\psi^3-1}{\to} (\Sigma^4ksp)_{-m}(\bbR P^\infty_{-m-\psi(k)}) \overset{p_*}{\to} j_{-m-1}(\bbR P^\infty_{-m-\psi(k)})\overset{i_*}{\to} ko_{-m-1}(\bbR P^\infty_{-m-\psi(k)})\overset{\psi^3-1}{\to}  \cdots\]
which splits as the short exact sequence
\begin{equation}\label{eq:sesofjkoksp}
0\to \coker(\psi^3-1) \overset{p_*}{\to} j_{-m-1}(\bbR P^\infty_{-m-\psi(k)})\overset{i_*}{\to} \ker (\psi^3-1) \to 0.
\end{equation}

\begin{lemma}\label{lem:mapinducedbyj}
    Assume that $m\equiv 0\pmod 4$ and $\ker (\psi^3-1)$ in \cref{eq:sesofjkoksp} at the relevant degrees is nontrivial.
    Assume further that $j_{\psi(k)-1}$ factors as
    \[S^{-m-1} \overset{f}{\to} \bbR P^\infty_{-m-\psi(k)}\overset{\delta}{\to} S^{-m-\psi(k)}\]
    as in \cref{lem:projectivestems}, and consider the induced map on $j_*$-homology 
    \[f_*: j_{-m-1}(S^{-m-1})\to j_{-m-1}(\bbR P^\infty_{-m-\psi(k)}).\]
    Then $i_*(f_*(1))$ maps to the generator of $\ker(\psi^3-1)$.
\end{lemma}
\begin{proof}
    If $\psi(k)\not\equiv 0\pmod 4$, by \cite{balderrama2026c2}, $j_{-m-1}(\bbR P^\infty_{-m-\psi(k)})$ is a cyclic group. Since $\delta\circ f=j_{\psi(k)-1}$ is the generator of $\pi_{\psi(k)-1}j$, $f_*(1)$ must be the generator of $j_{-m-1}(\bbR P^\infty_{-m-\psi(k)})$. By surjectivity, $i_*(f_*(1))$ must be the generator of $\ker(\psi^3-1)$.

    If $\psi(k)\equiv 0\pmod 4$, by \cite{balderrama2026c2}, $j_{-m-1}(\bbR P^\infty_{-m-\psi(k)})$ is the direct sum of two cyclic groups of 2-power orders. We claim that $f_*(1)$ does not lift through $p_*$ in \cref{eq:sesofjkoksp}, and thus $i_*(f_*(1))$ must also be the generator of $\ker(\psi^3-1)$.

    Suppose that $f_*(1)$ does lift through $p_*$, then we have a commutative diagram
    \[\begin{tikzcd}
\Sigma^4 ksp_{-m}(\bbR P^\infty_{-m-\psi(k)}) \arrow[r, "p_*"] \arrow[d, "\delta_*"] & j_{-m-1}(\bbR P^\infty_{-m-\psi(k)}) \arrow[d, "\delta_*"] \\
\Sigma^4 ksp_{-m}(S^{-m-\psi(k)}) \arrow[r]                              & j_{-m-1}(S^{-m-\psi(k)}).
\end{tikzcd}\]
    Note that by our degree assumption, $\Sigma^4 ksp_{-m}(S^{-m-\psi(k)}) \cong \bbZ$ and the bottom horizontal map is a surjection. Moreover, the image $\delta_*(f_*(1))=j_{\psi(k)-1}$ is the generator, so 
    \begin{equation}\label{eq:imofdeltaf1}
        \delta_*\bigl(p^{-1}(f_*(1))\bigr) =1\in \Sigma^4 ksp_{-m}(S^{-m-\psi(k)}).
    \end{equation}

    On the other hand, consider the long exact sequence 
    \[\cdot \to \Sigma^4 ksp_{-m}(\bbR P^\infty_{-m-\psi(k)}) \overset{\delta_*}{\to} \Sigma^4 ksp_{-m}(S^{-m-\psi(k)}) \overset{\iota_*}{\to} \Sigma^4 ksp_{-m}(\Sigma\bbR P^\infty_{-m-\psi(k)-1}) \to \cdots .\]
    By Spanier--Whitehead duality, we have identifications
    \[\Sigma^4 ksp_{-m}(\Sigma\bbR P^\infty_{-m-\psi(k)-1}) \cong \Sigma^4 ksp_{-m}(\Sigma\bbR P^{-m}_{-m-\psi(k)-1}) \cong \Sigma^4 ksp^{m}(\bbR P^{m+\psi(k)}_{m-1}),\]
    and $\iota_*$ can be identified as
    \[\iota_*: \Sigma^4 ksp^m (S^{m+\psi(k)}) \to \Sigma^4 ksp^m(\bbR P^{m+\psi(k)}_{m-1}) \]
    induced by projection of the top cell. By \cite{adams1966on, adams1962vector}, the generators of the Atiyah--Hirzebruch spectral sequence of $\Sigma^4 ksp^m(\bbR P^{m+\psi(k)}_{m-1})$ precisely lie in dimensions congruent to $ 1, 2, 4$ or $0 \pmod 8$ if $m\equiv 0\pmod 8$, or in dimensions congruent to $4,5, 6$ or $0\pmod 8$ if $m\equiv 4\pmod 8$. Since $m+\psi(k)\equiv 4$ or $0\pmod 8$ by assumption, $S^{m+\psi(k)}$ does contribute to a generator in all cases, which means $\iota_*(1)\neq 0$. By exactness, this contradicts \cref{eq:imofdeltaf1}.
\end{proof}

\begin{prop}\label{prop:cw3}
    For $n\geq 2$, $s_2\geq 0$, $s-w=-2^{n}-1-i\cdot 2^{n+1}\leq -5$, the element
    \[\{\frac{\theta}{\rho^{s_1}\tau^{2^{n}-1+i\cdot 2^{n+1}}}h_1^{s_2}\} \in \im(\iota_{ko_{C_2}})\]
    if and only if $i(s_2)\le s_1 < \psi(2^{n+s_2})-s_2$, with an exception when $(n, s_2)=(2,1)$. Here $i(s_2)$ is as defined in \cref{thm:mainkoc2Hurewicz}. For the exception when $(n, s_2)=(2, 1)$, 
    \[\frac{\theta}{\rho^{s_1}\tau^{8i+3}}h_1 \in \im(\iota_{ko_{C_2}})\]
    if and only if $0\leq s_1\leq 5$. 

    Equivalently, for $s-w\equiv 2^{n}-1 \pmod {2^{n+1}}$ and $(n, s)\neq (2, 7)$,
    \[\im(\iota_{ko_{C_2}})_{s, w}=\begin{cases}
        \pi_{s, w}ko_{C_2} \quad & \mathrm{if}\ s< \psi(2^n)\\
        \bbZ/2^{n+1} \quad & \mathrm{if}\ s\geq \psi(2^n). \\
    \end{cases}\]
    For the exception when $(n, s)=(2, 7)$
    \[\im(\iota_{ko_{C_2}})_{7, 12+8i}=\bbZ/4.\]
\end{prop}
\begin{proof}
    At the degree considered, the Hurewicz map 
    \[{\iota_{ko_{C_2}}}: \pi_{s, w}^{C_2}S^0 \to \pi_{s,w}ko_{C_2}\] 
    can be identified with the map
    \[
        \pi_{s-w}(\bbR P^{\infty}_{-w}) \cong \pi^{w-s-1} (\bbR P^{w-1}) \longrightarrow ko_{s-w}(\bbR P^\infty_{-w})\cong ko^{w-s-1}(\bbR P^{w-1}).
    \]
    By \cref{lem:korp}, $ko^{w-s-1}(\bbR P^{w-1})$ is always a cyclic group of order some power of 2.
    
    Recall the commutative diagram in \cref{eq:jkoksp}
    \begin{equation}
        \begin{tikzcd}
            & S^0 \arrow[d] \arrow[ld, dashed] &              \\
j \arrow[r] & ko \arrow[r, "\psi^3-1"]       & \Sigma^4 ksp.
\end{tikzcd}
    \end{equation}
    Smashing with $\bbR P^{w-1}$, we have that the Hurewicz map factors through \begin{equation}\label{eq:RPhurewiczmap}
        \pi^{w-s-1}(\bbR P^{w-1}) \longrightarrow j^{w-s-1}(\bbR P^{w-1})\longrightarrow ko^{w-s-1}(\bbR P^{w-1}).
    \end{equation}

    Since $s-w\equiv 2^n-1 \pmod {2^{n+1}}$, $w-s-1\equiv 2^n\pmod{2^{n+1}}$, and therefore, $v_2(\psi^3-1)=v_2(3^{2^{n-1}}-1)=n+1$. By \cite{adams1966on, bachmannhopkins2021eta}, this implies $\psi^3-1$ acts by multiplication by $2^{n+1}$, so any element in $ko^{w-s-1}(\bbR P^{w-1})$ of order greater than $2^{n+1}$ maps non-trivially to $(\Sigma^4ksp)(\bbR P^{w-1})$, so it has no preimage in $j^{w-s-1}(\bbR P^{w-1})$, and thus in $\pi^{w-s-1}(\bbR P^{w-1})$.

    It is enough to show that the other elements of order less than or equal to $2^{n+1}$ are indeed in the Hurewicz image. Write $m=w-s-1$, and let $k_1$ be some power of $2$ such that $\psi(\frac{k_1}{2})<s+1\leq \psi(k_1)$. 
    \begin{itemize}
        \item If $n=v_2(m)\geq 3$, let $K=\max\{k_1, 2^n\}$; if $n=v_2(m)=2$, we restrict attention to $s\geq 10$, and let $K:=k_1$. Under these numerical conditions, by \cref{lem:projectivestems}, the lift exists in the following diagram
    \[\begin{tikzcd}
                                                    & S^{-m-1} \arrow[d, "f", dashed] \arrow[rd, "j_{\psi(K)-1}"] &                \\
    \bbR P^{\infty}_{-m-\psi(K)-1} \arrow[r, two heads] & \bbR P^{\infty}_{-m-\psi(K)} \arrow[r, "\delta"]     & S^{-m-\psi(K)}.
    \end{tikzcd}\]
    By \cref{lem:mapinducedbyj}, 
    \[j_{s-w}(S^{-m-1})\overset{f_*}{\to} j_{s-w}(\bbR P^\infty_{-m-\psi(K)})\overset{i_*}{\to}  \ker(\psi^3-1)\]
    is a surjection. Note that we have a commutative square
    \[\begin{tikzcd}
\bbZ \cong \pi_{s-w}(S^{-m-1}) \arrow[d, "\simeq"'] \arrow[r] & \pi_{s-w}(\bbR P^\infty_{-m-\psi(K)}) \arrow[d] \\
\bbZ \cong j_{s-w}(S^{-m-1}) \arrow[r]                        & j_{s-w}(\bbR P^\infty_{-m-\psi(K)}).           
\end{tikzcd}\]
    
    Any element $a\in ko_{s-w}(\bbR P^\infty_{-m-\psi(K)})$ of order $2^i$ for $i\leq n+1$ must lie in $\ker(\psi^3-1)$, and because of surjectivity and the commutative square above, $a$ must be in the image of the composite
    \[\pi_{s-w}(S^{-m-1})\to \pi_{s-w}(\bbR P^\infty_{-m-\psi(K)})\to j_{s-w}(\bbR P^\infty_{-m-\psi(K)})\to ko_{s-w}(\bbR P^\infty_{-m-\psi(K)}).\]

    Next, consider the commutative diagram
    \[\begin{tikzcd}
\pi_{s-w}(\bbR P^\infty_{-m-\psi(K)}) \arrow[r, "\iota_{-m-\psi(K)}"] \arrow[d, "p_*"'] & ko_{s-w}(\bbR P^\infty_{-m-\psi(K)}) \arrow[d, "ko_*(p)"] \\
\pi_{s-w}(\bbR P^\infty_{-w}) \arrow[r, "\iota_{-w}"]                           & ko_{s-w}(\bbR P^\infty_{-w})                             
\end{tikzcd}\]
    where the vertical maps are induced by the projection \[p:\bbR P^\infty_{-m-\psi(K)} \to \bbR P^\infty_{-m-\psi(K)+(\psi(K)-s-1)}=\bbR P^\infty_{-w}.\] 
    If $s\geq \psi(2^n)$, since we choose $\psi(\frac{k_1}{2})<s+1$ and $s\geq 10$ when $n=2$, by \cref{lem:korp}, $ko_*(p)$ is an isomorphism, which implies $\im(\iota_{-m-\psi(K)})\subseteq \im (\iota_{-w})$. But we know any element of order $>2^{n+1}$ is not in the Hurewicz image. So
    \[\im(\iota_{-m-\psi(K)})= \im (\iota_{-w}).\]
    If $s<\psi(2^n)$, by \cite{gllmwxyz2026hurewicz}, $\frac{\theta}{\rho^s\tau^{2^n-1+k\cdot 2^{n+1}}}$ is in $H\underline{\bbF_2}$-Hurewicz image. Since $\iota_{H\underline{\bbF_2}}$ factors through $ko_{C_2}$, these filtration-0 classes must lie in $\im (\iota_{ko_{C_2}})$ as well. Since $\pi_{s, w}^{C_2}ko_{C_2}$ is cyclic, the Hurewicz map is surjective in these bidegrees. 
    
    As a consequence, the claims in the proposition hold for the cases for $(n, s_2)$ with $n\geq 3$, or $n=2, s_2\geq 4$.

    \item By \cref{lem:projectivestems}, for $n=v_2(m)=2$, $\epsilon$ and $\eta\epsilon$ also admit similar factorizations through $\bbR P^\infty_{-m-\psi(K)}$. Note that both $\epsilon$ and $\eta\epsilon$ have nontrivial Hurewicz image in $j$, which implies 
    \[j_{s-w}(S^{s-w})\to j_{s-w}(\bbR P^\infty_{-m-\psi(K)})\to j_{s-w}(S^{-m-\psi(K)})\]
    takes the generator to the generator as well. The rest of the proof follows similarly as above. This covers the cases for $(n, s_2)=(2, 3)$ or $(n, s_2)=(2,2)$.

    \item For $n=v_2(m)=2$, $s_2=0$, this filtration-0 phenomenon is proved in \cite[Theorem~1.2]{gllmwxyz2026hurewicz}.

    \item It remains to handle the last exceptional case when $(n, s_2)=(2, 1)$. By \cite{guillouisaksen2024c2}, there is a $\rho$-Bockstein differential 
    \[d_6(\frac{\theta}{\rho^6\tau^{8k+3}}h_1)=d_6(\frac{\theta}{\rho^6\tau^{8k+7}}\cdot \tau^4h_1)=\frac{\theta}{\rho^6\tau^{8k+7}}\cdot \rho^6\tau h_2^2=\frac{\theta}{\tau^{8k+6}}h_2^2.\] 
    In particular, $\frac{\theta}{\rho^6\tau^{8k+3}}h_1$ does not survive to the $C_2$-equivariant stable stems, while the classes $\frac{\theta}{\rho^i\tau^{8k+3}}h_1$ for $0\leq i\leq 5$ are surviving permanent cycles in the genuine $C_2$-equivariant Adams spectral sequence \cite{guillouisaksen2024c2}. The claim then follows by considering the map $\Ext_{C_2}\to \Ext_{\calA^{C_2}(1)}$ on the $E_2$-page.
    \end{itemize}
\end{proof}

\begin{proof}[Proof of \cref{thm:mainkoc2Hurewicz}]
    Combine \cref{prop:cw=0}, \cref{prop:cw0-nonzero}, \cref{prop:cw=1}, \cref{prop:cw=2}, and \cref{prop:cw3}.
\end{proof}

\section{Differentials in the \texorpdfstring{$C_2$-equivariant}{C2 equivariant} Adams spectral sequence}\label{sec:c2diff}

As suggested by the Hurewicz image computation and \cite{gllmwxyz2026hurewicz}, we should pay special attention to the fate of each element $x\in \leftindex^{C_2}E_2$ such that $x$ does not survive in the genuine $C_2$-equivariant Adams spectral sequence, whereas $\rho x$ is a surviving permanent cycle with nontrivial $ko_{C_2}$-Hurewicz image. By \cref{prop:cw3}, $x$ is of the form
\[\frac{\theta}{\rho^{s_1}\tau^{2^{n}-1+i\cdot 2^{n+1}}}h_1^{s_2} \]
with $s_1=\psi(2^{n+{s_2}})-s_2$. In this section, we show that the fate of such $x$ corresponds to the fate of a particular element
\[\Ext^{-2^n-1-i\cdot 2^{n+1}, s_2}(\bbR P^\infty_{-\psi(2^{n+s_2})-2^n-1-i\cdot 2^{n+1}}),\]
turning the problem into a computation in the classical Adams spectral sequence.

\subsection{The image-of-\texorpdfstring{$J$}{J} towers}

Fix $k\ne0$ and $m\le 8k-1$. The number $8k-1$ will be the stem we focus on. In particular, if $8k-1=-2^n-1-i\cdot 2^{n+1}$, then 
\[
 n=v_2(8k)=v_2(k)+3.
\]

\begin{prop}\label{lem:j*RP}
If $m \not\equiv 0 \pmod4$, the map
\[
 j_{8k-1}(\bbR P_m^\infty) \hookrightarrow ko_{8k-1}(\bbR P_m^\infty)
\]
is an injection into the subgroup annihilated by
$2^{4+v_2(k)}$. In particular, if $8k-7\geq m+2v_2(k)$, then
\[
 j_{8k-1}(\bbR P_m^\infty)\cong\bbZ/2^{4+v_2(k)}.
\]
\end{prop}
\begin{proof}
Consider the long exact sequence induced by \cref{eq:jkoksp}
\[\cdots \overset{\psi^3-1}{\to} (\Sigma^4ksp)_{8k}(\bbR P^\infty_{m}) \overset{p_*}{\to} j_{8k-1}(\bbR P^\infty_{m})\overset{i_*}{\to} ko_{8k-1}(\bbR P^\infty_{m})\overset{\psi^3-1}{\to}  \cdots\]
When $m\not \equiv 0 \pmod 4$, $p_*$ is an injection since
\[
(\Sigma^4ksp)_{8k}(\bbR P_m^\infty)\cong ko_{8k}(\bbR P_m^{8k-3})\cong {ko}^{2^N-8k-1}(\bbR P_{2^N-8k+2}^{2^N-1-m})=0,
\]
where the first isomorphism follows since $\Sigma^4ksp \simeq ko\langle 4\rangle $ is $4$-connective, the second follows from Spanier--Whitehead duality and James periodicity, and the last group vanishes by \cite[Table~3]{fujiiyasui1973k0}. The claim then follows from the computation of $j_*(\bbR P^\infty_m)$ in \cite{balderrama2026c2}. The inequality $8k-7\geq m+2v_2(k)$ guarantees the full image-of-$J$ tower appears.
\end{proof}

Note that since $\psi(2^N) \equiv 0, 1,2, 4 \pmod 8$, $-\psi(2^{n+s_2})-2^n-1 \equiv 7, 6, 5, 3 \pmod 8$. Therefore, we will now only focus on $\bbR P_m^\infty$ with $m\equiv7,6,5$ or $3\pmod8$.

\begin{lemma}\label{lem:AFofRPtopimJ}
At stem $8k-1$, the Adams $E_2$-page of $ko\wedge\bbR P_m^\infty$ consists of a single $h_0$-tower on a filtration-$0$ class $u_m$, and
\[\Ext^{8k-1, b}_{\calA(1)}(\bbR P^\infty_m) \cong \bbF_2\{h_0^b u_m\} \neq 0\]
if and only if $\psi(2^{b-1})\le 8k-1-m$.

Moreover, for any $m\le i\le 8k-1$, the natural projection $\bbR P_m^\infty\to\bbR P_i^\infty$ takes $u_m$
to $u_i$.
\end{lemma}
\begin{proof}
By \cite{ravenel1986complexcobordism,brunerrognes2021adams},
\[\Ext_{\calA(1)}^{s, f}(\bbF_2, \bbF_2)=\bbF_2[h_0, h_1, v, w]/(h_0h_1, h_1^3, h_1v, v^2-h_0^2w).\]
with $|h_0|=(0, 1), |h_1|=(1, 1), |v|=(4, 3), |w|=(8, 4)$.
Consider the algebraic Atiyah--Hirzebruch spectral sequence
\[E_1^{s, f, t}=\bigoplus_{t= m}^\infty \Ext_{\calA(1)}^{s, f}(\Sigma^t\bbF_2, \bbF_2) \implies \Ext_{\calA(1)}^{s, f}(H^*(\bbR P^\infty_m), \bbF_2).\]
There are $d_1$-differentials induced by multiplication by $h_0$. Therefore, at stem $8k-1$, for $a\geq 0$, the following classes survive to the algebraic Atiyah--Hirzebruch $E_2$-page:
\[
\begin{array}{c|c|c|c|c}
\text{class} & w^a [8k-1-8a]&w^ah_1 [8k-2-8a] & w^ah_1^2 [8k-3-8a] & w^av [8k-5-8a]\\ \hline
\text{filtration}& 4a & 4a+1 & 4a+2 & 4a+3.
\end{array}
\]
In particular, there is one entry in filtration zero and one in each positive filtration $b$ with $\psi(2^{b-1})\le8k-1-m$. By \cref{lem:korp},
\[
 ko_{8k-1}(\bbR P_m^\infty)
 \cong \bbZ/2^r,
\]
where $r$ exactly equals the number of classes in cells of dimension at least $m$ listed above. Hence, all entries survive both spectral sequences. This also forces the $h_0$-extension between each pair of classes in consecutive filtrations. The class $1[8k-1]$ is represented by $u_m$, which is preserved under the natural projection.
\end{proof}

Consider the generator $\bar\alpha_{8k-1}$ of $j_{8k-1}(\bbR P_m^\infty)$. We first locate the Adams filtration of $\bar\alpha_{8k-1}$. 

\begin{cor}\label{cor:AFofRPimJgen}
Suppose $8k-1-m=\psi(2^{n+f})$ for some $f\geq0$. Then, the image of $\bar\alpha_{8k-1}$ is detected by $h_0^{f+1}u_m$ in $\Ext_{\calA(1)}^{*, *}(\bbR P_m^\infty)$. In particular,
\[\AF(\bar\alpha_{8k-1})=f+1,\]
and $h_0^fu_m$ detects an element of order $2^{n+2}$ outside the image of $j$.
\end{cor}
\begin{proof}
By \cref{lem:AFofRPtopimJ}, the top class in the $h_0$-tower of $ko_{8k-1}(\bbR P^\infty_m)$ has filtration $n+f+1$, so $h_0^fu_m$ and $h_0^{f+1}u_m$ detect elements of orders $2^{n+2}$ and $2^{n+1}$, respectively. By \cref{lem:j*RP} the image of $j$ is the subgroup annihilated by $2^{n+1}$. The claim then follows.
\end{proof}

Explicitly, 
\begin{itemize}
    \item If $m\equiv 7\pmod 8$, then $\AF(\overline\alpha_{8k-1})=\frac{8k-1-m}{2}-3-v_2(k)$;
    \item If $m\equiv 6\pmod 8$, then $\AF(\overline\alpha_{8k-1})= \frac{8k-2-m}{2}-2-v_2(k)$;
    \item If $m\equiv 5\pmod 8$, then $\AF(\overline\alpha_{8k-1})=\frac{8k-3-m}{2}-1-v_2(k)$;
    \item If $m\equiv 3\pmod 8$, then $\AF(\overline\alpha_{8k-1})=\frac{8k-5-m}{2}-v_2(k)$.
\end{itemize}

Our goal is to show that $h_0^fu_m$ can be lifted to the Adams $E_{n-1}$-page of $\bbR P_m^\infty$, and it will support a $d_{n-1}$ differential landing in filtration $f+n-1$. We first rule out all higher targets.

\begin{lemma}\label{lem:RPtarget}
Suppose $8k-1-m=\psi(2^{n+f})$ for some $f\geq0$. There are no nonzero Adams differential in $\bbR P_m^\infty$ originating in stem $8k-1$ with target in filtration $\geq f+n$.
\end{lemma}
\begin{proof}
Consider the algebraic Atiyah--Hirzebruch spectral sequence
\[E_1^{s, f, t}=\bigoplus_{t=m}^\infty \Ext^{s, f}_{\calA}(\Sigma^t\bbF_2, \bbF_2)\implies \Ext^{s, f}_{\calA}(H^*(\bbR P^{\infty}_m), \bbF_2).\]
After taking account of the $d_1$-differentials induced by multiplication by $h_0$, the only classes contributing at stem
$8k-2$ and filtration $\geq f+n$ are the following:
\[
\begin{array}{c|c|c|c}
m\pmod 8 & 8k-1-m & f+n & \text{possible classes}\\ \hline
7&8\ell&4\ell-1&0\\
6&8\ell+1&4\ell&0\\
5&8\ell+2&4\ell+1&P^\ell h_1[m]\\
3&8\ell+4&4\ell+2&P^\ell h_1^2[m+1].
\end{array}
\]

As proved in \cite[Section~4]{gllmwxyz2026hurewicz}, the classes $P^\ell h_1[m]$ and $P^\ell h_1^2[m+1]$ maps nontrivially to $\Ext_{\calA(1)}^{*, *}(\bbF_2, \bbF_2)$, which, by \cref{lem:AFofRPtopimJ}, are permanent cycles in the Adams spectral sequence of $ko\wedge \bbR P_m^\infty$. Therefore, they cannot be hit by any differentials in the Adams spectral sequence of $\bbR P^\infty_m$.
\end{proof}

\begin{prop}\label{prop:RPcriterion}
Suppose $8k-1-m=\psi(2^{n+f})$ for some $f\geq0$. If $x\in E_{n-1}^{8k-1,f}(\bbR P_m^\infty)$ maps to $h_0^fu_m$ in the Adams spectral sequence of $ko\wedge \bbR P^\infty_m$, then 
\begin{enumerate}
    \item $d_{n-1}(x)\neq 0$, and
    \item $h_0x$ is a permanent cycle detecting $\bar\alpha_{8k-1}$.
\end{enumerate}
\end{prop}
\begin{proof}
Since the image of $x$ and $h_0x$ are surviving permanent cycles the Adams spectral sequence of $ko\wedge \bbR P^\infty_m$, the cannot be hit by any differentials. By \cref{lem:RPtarget} the only possible differential supported by $x$ is $d_{n-1}$. By \cref{lem:j*RP} and \cref{cor:AFofRPimJgen}, $x$ must not survive the Adams spectral sequence, so this nontrivial $d_{n-1}$ must occur.

Therefore, $h_0x$ must be a permanent cycle by \cref{lem:RPtarget}. Since it maps to $h_0^{f+1}u_m$, it detects the generator $\bar\alpha_{8k-1}$ by \cref{lem:j*RP} and \cref{cor:AFofRPimJgen}.
\end{proof}

\subsection{An inductive argument}

By \cref{prop:RPcriterion}, it is enough to construct an $x$ surviving to $E_{n-1}$-page and maps to $h_0^f u_m$. We will use the $H\bbF_2$-synthetic homotopy theory to obtain a finer analysis of choices of such $x$'s. We refer readers to \cite{burklundhahnsenger2023boundaries,linwangxu2025lastkervaire} for general properties of $H\bbF_2$-synthetic homotopy and Adams spectral sequences. Our grading convention of the synthetic homotopy agrees with that of \cite{linwangxu2025lastkervaire}.

For $\ell\in\bbZ$, consider the maps
\[
 \bbR P^\infty_{8\ell+7}\xrightarrow{f_3} \bbR P^\infty_{8\ell+6}\xrightarrow{f_2} \bbR P^\infty_{8\ell+5}\xrightarrow{f_1} \bbR P^\infty_{8\ell+3}
\]
of Mahowald in \cite[Lemma~7.15]{mahowald1982imageofj} with the same labels, and the map
\[
 f_4\colon\bbR P^\infty_{8\ell+7}\longrightarrow\bbR P^\infty_{8\ell-1}.
\]
of Davis--Mahowald in \cite[Proposition~2.1]{davismahowald1987telescopes}. Let $p_i$ denote the natural projection map which reverses the source and target of $f_i$. Then there are composites
\begin{equation}\label{eq:relationoffi}
    f_3p_3=2-\iota\bar{q},\qquad f_2p_2=2,\qquad f_1p_1=2,\qquad f_4p_4=16,
\end{equation}
where $\iota\colon S^{8\ell+6}\to\bbR P^\infty_{8\ell+6}$ is the inclusion of bottom cell and $\bar{q} \colon \bbR P^\infty_{8\ell+6} \to S^{8\ell+6}$ is the boundary map of $p_2$ satisfying $\bar {q}\iota=2$ \cite[p.~103]{mahowald1982imageofj}.

Since each $f_i$ is of Adams filtration at least $1$, by \cite[Lemma~9.15]{burklundhahnsenger2023boundaries}, $\nu f_i$ is $\lambda$-divisible. There are the following synthetic lifts.
\begin{equation}\label{eq:syntheticlifts}
\begin{aligned}
 \hat f_3&\colon\Sigma^{0,1}\nu\bbR P^\infty_{8\ell+7}\longrightarrow\nu\bbR P^\infty_{8\ell+6},\\
 \hat f_2&\colon\Sigma^{0,1}\nu\bbR P^\infty_{8\ell+6}\longrightarrow\nu\bbR P^\infty_{8\ell+5},\\
 \hat f_1&\colon\Sigma^{0,1}\nu\bbR P^\infty_{8\ell+5}\longrightarrow\nu\bbR P^\infty_{8\ell+3},\\
 \hat f_4&\colon\Sigma^{0,4}\nu\bbR P^\infty_{8\ell+7}\longrightarrow\nu\bbR P^\infty_{8\ell-1}.
\end{aligned}
\end{equation}
For $i=1,2,3$, $\hat f_i$ is defined as $\nu f_i/\lambda$. We also consider and $\hat q:=\nu\bar{q}/\lambda$. As the filtration-one lifts are unique \cite[Proposition~4.57]{pstragowski2023synthetic}, the first three relations in \cref{eq:relationoffi} lift to 
\[\hat f_3\circ(\Sigma^{0,1}\nu p_3) =\widehat 2-(\nu\iota)\hat q,\qquad  \hat f_2\circ(\Sigma^{0,1}\nu p_2) =\widehat 2, \qquad \hat f_1\circ(\Sigma^{0,1}\nu p_1) =\widehat 2,\]
and $\bar{q} p_2=0$ gives $\hat q \circ (\Sigma^{0,1}\nu p_2)=0$. For $\hat f_4$, by \cite[Corollary~9.20]{burklundhahnsenger2023boundaries},
$\pi_{s,s+4}(\nu\bbR P^\infty_{8\ell-1})=0$ for $s<8\ell+7$. Thus $\widehat {2}^4$ restricts trivially to $\Sigma^{0,4}\nu\bbR P_{8\ell-1}^{8\ell+6}$ and factors through $\Sigma^{0,4}\nu p_4$. Let $\hat f_4$ to be this factorization, namely,
\[\hat f_4\circ \Sigma^{0,4}\nu p_4 =\widehat {2}^4. \]

\begin{prop}\label{prop:induct}
Let $\hat f_i\colon \Sigma^{0,b} \nu\bbR P^\infty_{m'} \to \nu\bbR P^\infty_m$ be one of the maps in \eqref{eq:syntheticlifts} with $m'\le 8k-1$. Then in $\Ext_{\calA(1)}^{8k-1,b}(\bbR P_m^\infty)$, we have
\[(\hat f_i)_*u_{m'}=h_0^b u_m.\]

Consequently, if $x\in \Ext_{\calA}^{8k-1,a}(\bbR P^\infty_{m'})$ maps to $h_0^a u_{m'}\neq 0$ and survives to $E_r$-page, then $(\hat f_i)_*x\in \Ext_{\calA}^{8k-1,a+b}(\bbR P^\infty_m)$ maps to $h_0^{a+b}u_m\ne0$ and survives to $E_r$.
\end{prop}

\begin{proof}
By \cref{lem:AFofRPtopimJ}, $(p_i)_*u_m=u_{m'}$. Note that $\hat q_*u_{8\ell+6}=\hat q_*( p_2)_*u_{8\ell+5}=0$. Therefore, smashing the four synthetic relations with $\nu ko$ and modulo $\lambda$, we have \[(\hat f_i)_*u_{m'}=(\hat f_i)_*(p_i)_*u_m=h_0^b u_m.\] 

By \cref{lem:AFofRPtopimJ}, the order of $u_m$ is $2^b$ larger than that on $u_{m'}$, so $h_0^{a+b}u_m\neq 0$. Since $x$ survives to the $E_r$-page, it admits a lift
\[\widetilde{x}\in \pi_{8k-1,8k-1+a} (\nu\bbR P^\infty_{m'}/\lambda^{r-1}).\]
Thus, $(\hat f_i)_*x$ gives a lift in
\[\pi_{8k-1,8k-1+a+b} (\nu\bbR P^\infty_m/\lambda^{r-1}),\]
which implies $(\hat f_i)_*x$ does not support any $d_s$-differentials for $2\leq s<r$. Moreover, since $h_0^{a+b} u_m$ is a surviving permanent cycle by \cref{lem:AFofRPtopimJ}, $(\hat f_i)_*x$ cannot be hit by any differential by naturality.
\end{proof}

As a consequence, once we construct an initial case for some $m \equiv 7 \pmod8$, then \eqref{eq:syntheticlifts} and \cref{prop:induct} will give all other candidates for smaller $m$'s. 

Recall that $n=v_2(k)+3$, $j_{8k-1}(\bbR P^\infty_m)$ has order $2^{4+v_2(k)}$ if $8k-7\geq m+ 2v_2(k)$, and for $m\equiv 7\pmod 8$, the generator of $j_{8k-1}(\bbR P^\infty_m)$ has Adams filtration $\frac{8k-1-m}{2}-3-v_2(k)$.

\begin{lemma}\label{lem:RPinitial}
Suppose $v_2(k)\geq 1$. Let $m\equiv 7\pmod 8$ be the largest integer such that $8k-9 \geq m+ 2v_2(k)$. Equivalently, write $m=8k-1-8\ell$, where $\ell$ is the least integer satisfying $4\ell\geq v_2(k)+4$. Then, there exists a class
\[x\in E_2^{8k-1,4\ell-4-v_2(k)}(\bbR P_m^\infty),\]
which maps to $h_0^{4\ell-4-v_2(k)} u_m$ and survives to $E_{n-1}$.
\end{lemma}
\begin{proof}
Write $f:=4\ell-4-v_2(k)$. By assumption, since $\ell$ is the least, $0\leq f\leq 3$. Consider the cofiber sequence
\[
 \bbR P_m^{m+7}\hookrightarrow\bbR P_m^{8k-1} \twoheadrightarrow \bbR P_{m+8}^{8k-1} \xrightarrow{\delta}\Sigma\bbR P_m^{m+7}.
\]
Note that $\delta$ has Adams filtration $\geq 1$, so by \cite[Lemma~9.15]{burklundhahnsenger2023boundaries}, $\nu \delta$ is $\lambda$-divisible. We have a synthetic cofiber sequence
\[\nu\bbR P_m^{m+7}\to \nu\bbR P_m^{8k-1} \to \nu\bbR P_{m+8}^{8k-1} \xrightarrow{\nu\delta/\lambda} \Sigma^{1, 0}\nu\bbR P_m^{m+7}.\]
By \cite{brunermaymccluresteinberger1986hinfinity}, our chosen $m$ guarantees that the top cell of $\bbR P_{m+8}^{8k-1}$ splits off. We claim that there is an appropriate section $z\colon S^{8k-1}\to\bbR P_{m+8}^{8k-1}$ such that
\begin{equation}\label{eq:rp-filtered}
 \widehat 2^{f}\cdot (\nu\delta/\lambda) \cdot \nu z \ \in\ \lambda^{n-2} \cdot \pi_{8k-2,8k-2+(4\ell-2)}(\nu\bbR P_m^{m+7}),
\end{equation}
so that exactness allows us to lift $\widehat 2^f \nu z$ to $\nu \bbR P^{8k-1}_m$, which will be our candidate for $x$. 

We choose the section $z$ as follows. By James periodicity, for some large $N$,
\[\Sigma^{-2^N}\bbR P_m^{8k-1} \simeq\bbR P_{m-2^N}^{8k-1-2^N}, \quad \Sigma^{-2^N}\bbR P_{m+8}^{8k-1} \simeq\bbR P_{m+8-2^N}^{8k-1-2^N}.\]
Write $t:=2^N-8k$. Let $\xi$ be the tautological line bundle and $q\colon\bbR P^{8\ell}\to \bbR P^{8\ell}/\bbR P^{8\ell-8} \cong \Sigma^{8\ell-8}\bbR P^8$ be the collapse map.
By \cite[Theorem~7.4]{adams1962vector},
\[
 \widetilde{KO}^0(\bbR P^8) \cong \widetilde{KO}^0(\bbR P^{8\ell}/\bbR P^{8\ell-8}) \xrightarrow[\cong]{q^*} \bbZ/16\{2^{4\ell-4}(\xi-1)\}.
\]
Since $v_2(t)=n=(4\ell-4)+(3-f)$, we can choose a generator $\mu$ of the above $\widetilde{KO}$-group with 
\[q^*(2^{3-f}\mu)=t(\xi-1).\]
In particular, $2^{3-f}\mu$ pulls back to $t\xi$, which is trivial when restricted to $\bbR P^{8\ell-8}$. Since $\Th(t\xi; \bbR P^d)=\bbR P^{d+t}_t$, the trivialization gives a map
\[\Th(t\xi, \bbR P^{8\ell-8})=\Sigma^t(\bbR P^{8\ell-8}_+) \twoheadrightarrow S^t\]
which is dual to
\[z:S^{8k-1} \to  \bbR P^{8k-1}_{m+8},\]
as the chosen section. By \cite[Propositions~3.3 and Corollary~3.4]{federgitlerlam1977composition}, there is a cofiber sequence
\[S^t\longrightarrow
\Th(2^{3-f}\mu; \bbR P^{8\ell}/\bbR P^{8\ell-8}) \longrightarrow \Sigma^{t+8\ell-8}\bbR P^8 \xrightarrow{2^{3-f}\theta_{\mu}} S^{t+1}\]
such that 
\[\delta z=2^{3-f} \alpha \]
for some $\alpha \in\pi_{8k-2}(\bbR P_m^{m+7})$ that is dual to $\theta_\mu$. By \cite[Theorem~V.2.11]{brunermaymccluresteinberger1986hinfinity},
$J\colon\widetilde{KO}^0(\bbR P^{8\ell})\to J(\bbR P^{8\ell})$ is an isomorphism. Thus $q^*J(\mu)=J(q^*\mu)$ has order $16$, and so does $J(\mu)$. Since $J(r\mu)$ is trivial precisely when $r\theta_\mu=0$, $\theta_\mu$, and thus $\alpha$, have order $16$. In particular,
\[
 2^f\delta z=8\alpha \neq0.
\]
We have a candidate that maps nontrivially to $ko\wedge \bbR P^\infty_m$, and it remains to show that it survives to $E_{n-1}$-page.

Let $\iota: \Sigma^m \Cof(2)\simeq \bbR P_m^{m+1}\to\bbR P_m^{m+7}$ be the inclusion. We claim that there is a factorization
\begin{equation}\label{eq:rp-moore-factor}
 \widehat 2^{3}: \Sigma^{0,3}\nu\bbR P_m^{m+7} \xrightarrow{\widehat L}\nu(\Sigma^m \Cof(2)) \xrightarrow{\nu\iota}\nu\bbR P_m^{m+7}.
\end{equation}
This follows since by James periodicity, $\bbR P_{m+2}^{m+7} \simeq \Sigma^{m+1}\bbR P^6_1$ and $\Ext^{s, \geq 3}_{\calA}(\bbR P^6_1)=0$ for $s\leq 6$. Thus, $\pi_{s,s+3}(\nu\bbR P^6_1)=0$ for $s\le6$. Therefore, $\widehat 2^{3}$ on $\nu\bbR P^6$ must factor through the bottom $\nu(\Sigma^m \Cof(2))$.

Let $L: =\lambda^{-1}\widehat L: \bbR P^{m+7}_m \to \Sigma^m\Cof(2)$. By \cref{eq:rp-moore-factor}, $\iota L=8$, so $\iota_* L_* \alpha=8\alpha\neq 0$. Consider the composite
\[S^{8k-2} \xrightarrow{\alpha} \bbR P_m^{m+7} \xrightarrow{L} \Sigma^m \Cof(2).\]
Taking the Spanier--Whitehead dual, we get a map
\[\Sigma^{8\ell-2} \Cof(2) \xrightarrow{D(L)} \Sigma^{8\ell-9}\bbR P^8 \xrightarrow{\theta_\mu} S^0.\]
By \cite[Proposition~3.3]{federgitlerlam1977composition}, $\theta_\mu=\tilde J(\chi_\mu)$ for some $\chi_\mu:\Sigma^{8\ell-9}\bbR P^8 \to O$. By Freudenthal suspension theorem, we may represent $D(L)$ by a map of spaces $\Sigma^{8\ell-2} M(2) \to \Sigma^{8\ell-9}\mathbb RP^8$ and using the naturality of the reduced $\tilde J: O\to QS^0$, we have $\widetilde J(\chi_\mu\circ D(L))=\widetilde J(\chi_\mu)\circ D(L)\ne0$. By similar argument in the proof of \cite[Proposition~4.8]{federgitlerlam1977composition}, $\chi_\mu\circ D(L)$ can be factored as
\[
\begin{tikzcd}
\Sigma^{8\ell-2}M \arrow[r, "D(L)"] \arrow[d, "p"', two heads] & \Sigma^{8\ell-9}\bbR P^8 \arrow[d, "\chi_\mu"] \\
S^{8\ell-1} \arrow[r, "\beta"']                                & O                                             
\end{tikzcd}
\]
where $p$ is the natural projection and $\beta$ is a Bott generator of $\pi_{8\ell-1}O$. Thus,
\[\tilde J(\chi_\mu\circ D(L))=J(\beta)\circ p=j_{8\ell-1}\circ p\]
for some generator $j_{8\ell-1}$ of image-of-$j$ at stem $8\ell-1$. Dualizing back, we have
\[L_*\alpha=i_*j_{8\ell-1}\]
where $i\colon S^0\to M$ is the inclusion. Since $2i=0$ but $2^f\delta z\neq 0$, it follows that
\begin{equation}\label{eq:keyrelation}
    2^f\delta z=\iota_* L_*\alpha=\iota_*i_*j_{8\ell-1}\ne0.
\end{equation}

Since $8k-2>m+7$, $\alpha$ has a unique filtration-one lift $\widetilde\alpha$. We can now estimate the $\lambda$-divisibility of $\widehat L_* \widetilde{\alpha}$. Consider the synthetic cofiber sequence
\[\nu \Cof(2)\longrightarrow \nu\Cof(i_*j_{8\ell-1}) \xrightarrow{\nu p} S^{8\ell,8\ell} \xrightarrow{\partial}\Sigma^{1,0}\nu \Cof(2).\]
By \cite[Lemma~4.8]{gllmwxyz2026hurewicz}, the identity on the top cell of $\Cof(i_*j_{8\ell-1})$ survives to $E_{4\ell-2}$-page, so it admits a lift to $\nu\Cof(i_*j_{8\ell-1})/\lambda^{4\ell-3}$. Therefore, modulo $\lambda^{4\ell-3}$ is it in the image of $(\nu p)_*$, so $\partial_*(1)\equiv 0 \pmod{\lambda^{4\ell-3}}$. Thus,
\begin{equation}\label{eq:rp-bottom}
 \widehat{i_*j_{8\ell-1}} =\partial_*(1) =\lambda^{4\ell-3}y
\end{equation}
for some $y\in\pi_{8\ell-1,12\ell-3}(\nu \Cof(2))$.

Note that by definition of $\widehat L$ and \cref{eq:keyrelation}, 
\[\lambda^3 \widehat{L} \widetilde{\alpha}=\lambda^{4\ell -3}y.\]
Since there is no possible sources at stem $8l$ that can hit $(\widehat{L} \widetilde{\alpha} -\lambda^{4\ell-6}y)$, we have
\[\widehat{L} \widetilde{\alpha} =\lambda^{4\ell-6}y.\]
By the uniqueness of lifts in filtration one \cite[Proposition~4.57]{pstragowski2023synthetic}, we have
$(\nu\delta/\lambda)\cdot \nu z=2^{3-f}\widetilde\alpha$. Hence,
\[
 \widehat 2^{f}\frac{\nu\delta}{\lambda}\nu z =\lambda^{3-f}\widehat 2^{3}\widetilde\alpha =\lambda^{3-f}(\nu\iota)_*\widehat L_*\widetilde\alpha =\lambda^{4\ell-3-f}(\nu\iota)_* y.
\]
As $4\ell-3-f=n-2$, this proves \eqref{eq:rp-filtered}.

Finally, by exactness we can lift $\widehat 2^{f}\nu z$ modulo $\lambda^{n-2}$ to some $\tilde x\in\pi_{8k-1,8k-1+f}(\nu\mathbb RP_m^{8k-1}/\lambda^{n-2})$. Consider its image under
\begin{align*}
    \nu\bbR P_m^{8k-1}/\lambda^{n-2} &\to \nu\bbR P_m^{8k-1}/\lambda \to \nu(\bbR P^\infty_m)/\lambda\\
    \tilde x \qquad &\qquad \longmapsto \qquad \qquad x
\end{align*}
By naturality, $x$ survives to $E_{n-1}$-page. Since $z$ is a section of the top cell, the projection of $x$ to $\bbR P_{m+8}^\infty$ has $ko$-image $h_0^f u_{m+8}$, which is nonzero by \cref{lem:AFofRPtopimJ} as $f\le3\le4\ell-4$. Thus, $x$ maps to $h_0^f u_m \neq 0$.
\end{proof}

We need three more cases of $m$ that cannot be inductively obtained by \cref{lem:RPinitial}. Together with some of the filtration-$0$ differentials proved in \cite[Section~4]{gllmwxyz2026hurewicz}, they cover all the base cases for propagating the differentials to higher filtrations.

\begin{lemma}\label{lem:exceptionalcases}
If $(v_2(k), 8k-1-m, f)$ equals to either one of $(0, 10, 2)$, $(0, 16, 4)$, or $(1, 10, 1)$, then there exists a class $x\in \Ext_{\calA}^{8k-1,f}(\bbR P_m^\infty)$ mapping to $h_0^fu_m$ and surviving to the $E_{n-1}$-page.
\end{lemma}
\begin{proof}
The claim follows from Lin's Adams spectral sequence data \cite{lin2024plot} plus James periodicity.
\end{proof}

\subsection{The differentials}
Let us recall the key indices we have used for this section.
\begin{itemize}
    \item $k$: appearing in $8k-1$ to indicate the stem we are focusing on;
    \item $m$: the dimension of the bottom cell of $\bbR P^\infty_m$, only $\equiv 7, 6, 5, 3\pmod 8$;
    \item $n$: equal to $v_2(k)+3$, also appearing in the coweight $-2^n-1-i\cdot 2^{n+1}$;
    \item $f$: the filtration of the candidate that supports the desired differential, satisfying
    \[8k-1-m=\psi(2^{n+f}).\]
\end{itemize}

We are now ready to prove the general pattern of the top differential in the image-of-$j$ tower in any $\bbR P^\infty_m$.

\begin{theorem}\label{thm:RPimJdiff}
For any $m\equiv 7,6,5$ or $3 \pmod8$ and $k\neq 0$, which satisfy $8k-9\ge m+2\max\{1,v_2(k)\}$, there exists a class $a'_{8k-1}\in E_2^{8k-1,f}(\bbR P_m^\infty)$ such that
\begin{enumerate}
    \item $a'_{8k-1}$ maps to $h_0^fu_m$ in the Adams spectral sequence of $ko\wedge\bbR P_m^\infty$;
    \item $d_{n-1}(a'_{8k-1})\ne0$ in the Adams spectral sequence of $\bbR P_m^\infty$;
    \item $a_{8k-1}=h_0a'_{8k-1}$ is a permanent cycle detecting the generator $\bar\alpha_{8k-1}$ of $j_{8k-1}(\bbR P_m^\infty)$.
\end{enumerate}
\end{theorem}
\begin{proof}
Fix $k\neq 0$. Since $n=v_2(k)+3$, the condition gives $8k-1-m\geq \max\{10,2n+2\}$. By \cref{prop:RPcriterion}, it suffices to construct a class mapping to $h_0^fu_m$ and surviving to $E_{n-1}$. 

By \cref{prop:induct}, once we have a construction for $m'=8k-1-8\ell$, then the claim holds for all $m\leq m'$ congruent to $7, 6, 5, 3\pmod 8$. On the other hand, there are some initial $m$ within the range $8k-1-8\ell <m \leq 8k-1-\max\{10,2n+2\}$. 

If $v_2(k)=0$, \cref{lem:exceptionalcases} provides all the base cases needed for the induction.

If $v_2(k)=1$, \cref{lem:RPinitial} and \cref{lem:exceptionalcases} provide all the base cases needed for the induction.

For $v_2(k)\geq 2$, if $v_2(k)\equiv 0, 3\pmod 4$, then $m=8k-1-8\ell$ is indeed the starting case, so \cref{lem:RPinitial} suffices. If $v_2(k)\equiv 1\pmod 4$, there are $m=8k-9-2v_2(k)$ and $m=8k-11-2v_2(k)$ two more initial case. By \cite[Lemma~4.3]{gllmwxyz2026hurewicz}, there are filtration-$0$ classes satisfying the claim. Together with \cref{lem:RPinitial}, they serve as the base case. If $v_2(k)\equiv 2\pmod 4$, there is one more initial case $m=8k-9-2v_2(k)$. Similarly, by \cite[Lemma~4.5, 4,6]{gllmwxyz2026hurewicz}, there is a filtration-$0$ classes satisfying the claim. Together with \cref{lem:RPinitial}, they serves as the base case.

This constructs $a'_{8k-1}$ in all cases. The conclusion follows from \cref{prop:RPcriterion}.
\end{proof}

\begin{rmk}
    The conditions $k\neq 0$ and $8k-9\geq m+2\cdot \max\{1, v_2(k)\}$ guarantee \cref{lem:j*RP} holds with generators of image-of-$J$ in positive filtration, and the valid range of stems indeed starts from our base cases at the same time.
\end{rmk}

\begin{theorem}[\cref{thm:mainarbitrarylongdiff}]\label{thm:arbitrarylongdiff}
    For any $n\geq 3, s_2\geq 1$, and $(n, s_2)\neq (3, 1)$, there exists class in $\Ext_{C_2}$ satisfying
    \begin{enumerate}
        \item its image in $\Ext_{\calA^{C_2}(1)}$ is
        \[\frac{\theta}{\rho^{s_1}\tau^{2^{n}-1+i\cdot 2^{n+1}}}h_1^{s_2} \] 
        where $s_1=\psi(2^{n+{s_2}})-s_2$, and
        \item it supports a nontrivial $d_{n-1}$ differential in the genuine $C_2$-equivariant Adams spectral sequence.
    \end{enumerate}
\end{theorem}
\begin{proof}
    By \cref{d(NC)} and \cref{prop:BorelandRPAdams}, the genuine $C_2$ class in the statement of the theorem corresponds to the class 
    \[a_{-2^n-1-i\cdot 2^{n+1}}'\in \Ext_{\calA}^{-2^n-1-i\cdot 2^{n+1}, s_2}(\bbR P^\infty_{-\psi(2^{n+s_2})-2^n-1-i\cdot 2^{n+1}})\]
    in \cref{thm:RPimJdiff}, since these two classes have nontrivial images in the Adams spectral sequence of $ko\wedge \bbR P^\infty_{-\psi(2^{n+s_2})-2^n-1-i\cdot 2^{n+1}}$, or $\Ext_{\calA(1)}^{C_2}$, respectively. Note that $-\psi(2^{n+s_2})-2^n-1 \equiv 7,6,5$ or $3 \pmod 8$. By \cref{thm:RPimJdiff}, it does support a nontrivial $d_{n-1}$ differential. On the other hand, the case $(n, s_2)=(3,1)$ is excluded since it is not in the range of \cref{thm:RPimJdiff}. 
\end{proof}

\begin{rmk}
    For the exceptional case $(n, s_2)=(3, 1)$, according to Lin's data \cite{lin2024plot}, the classes 
    \[\frac{\theta}{\rho^8\tau^{7+16i}}h_1\]
    should support $\rho$-Bockstein differentials and do not survive to the Adams $E_2$-page. 
\end{rmk}

\begin{proof}[Proof of \cref{thm:mainarbitrary}]
    At $f\geq 1$, for some $s\geq 0$, \[\frac{\theta}{\rho^{s}\tau^{2^{n}-1+i\cdot 2^{n+1}}}h_1^{f}\] 
    supports a $d_{n-1}$-differential by \cref{thm:arbitrarylongdiff} as $n-1$ ranges over all integers greater than or equal to 2. The only exception is a $d_2$-differential at filtration 1, which we can obtain from the $C_2$-equivariant Hopf invariant one differential \cite{guillouisaksen2024c2}
    \[d_2(h_4)=h_0h_3^2.\]

    For the Borel $C_2$-equivariant Adams spectral sequence, by \cref{genuinevsborel} and \cref{d(NC)} a $d_r$-differential with both source and target in the negative cone corresponds to a $d_r$-differential in the Borel Adams spectral sequence, with the filtration of both source and the target raised up by 1. The claim then follows from the above genuine case plus the known filtration-$0$ case of \cite[Theorem~B]{gllmwxyz2026hurewicz}. The only exception is a $d_2$-differential at filtration 2. Since at $w=0$, by \cref{prop:BorelandRPAdams}
    \[\leftindex^h E_r^{s,f,0} \cong E_r^{s,f-1}(\mathbb RP_0^\infty) \oplus E_r^{s,f}(S^0).\]
    Since there is a filtration shift for the summand $\bbR P^\infty_0$, the classical Adams differential $d_2(h_4)=h_0h_3^2$ in the bottom cell of $\bbR P^\infty_0$ finishes the proof.
\end{proof}

\section{Differentials in the
\texorpdfstring{$\bbR$-motivic}{R-motivic}
Adams spectral sequence}
\label{sec:Rmotdiff}

We use James periodicity \cite{brunermaymccluresteinberger1986hinfinity} and the correspondence in \cref{sec:prelim} to transfer the negative-coweight differentials of \cref{thm:arbitrarylongdiff} to positive coweights in the genuine $C_2$-equivariant Adams spectral sequence, which is isomorphic to the $\bbR$-motivic Adams spectral sequence at particular ranges \cite{belmontguillouisaksen2021c2}. 

\begin{theorem}[\cref{thm:mainrmotivicdiff}]
\label{thm:Rmotiviclongdiff}
For each $f>0$ and any $r\geq 2$, there exists a nonzero differential 
\[
    d_r^\bbR:
    \leftindex^{\bbR}E_r^{s,f,w}
    \longrightarrow
    \leftindex^{\bbR}E_r^{s-1,f+r,w},
\]
in the $\bbR$-motivic Adams spectral sequence.
\end{theorem}

\begin{proof}
For any $f\geq 2$ and $r\geq2$ except $(f, r)=(2,2)$, \cref{thm:arbitrarylongdiff} provides a nonzero differential
\[
    \leftindex^{C_2}d_r(x)=y,
\]
where
\[
    x\in\leftindex^{C_2}E_r^{s,f-1,w},
    \qquad
    y\in\leftindex^{C_2}E_r^{s-1,f+r-1,w},
\]
with $s\geq0$, $s-w\leq-2$, and $s-w\equiv3\pmod4$. For $f=1$, the existence of arbitrarily long differentials follows from \cite[Theorem~B]{gllmwxyz2026hurewicz}. By \cref{prop:BorelandRPAdams,d(NC)}, we have nonzero classical Adams differentials
\begin{equation}\label{eq:negative-classical-differential}
    d_r(\overline x)=\overline y
\end{equation}
with
\[
    \overline x\in
        E_r^{s-w,f-1}(\bbR P_{-w}^{\infty}),
    \qquad
    \overline y\in
        E_r^{s-w-1,f+r-1}(\bbR P_{-w}^{\infty}).
\]
Choose an integer $b>s-w+r$. Then, the inclusion
\[
    \bbR P_{-w}^{b}\hookrightarrow\bbR P_{-w}^{\infty}
\]
induces isomorphisms through the $E_r$-page in the source and target degrees of \cref{eq:negative-classical-differential}. Thus, \cref{eq:negative-classical-differential} is already a nonzero differential in the Adams spectral sequence of $\bbR P_{-w}^{b}$.

By James periodicity, for $N$ equal to some large power of $2$, we have
\[
    \Sigma^N\bbR P_{-w}^{b} \simeq \bbR P_{-w+N}^{b+N},
\]
and this equivalence transfers \cref{eq:negative-classical-differential} to a nonzero Adams differential
\begin{equation}\label{eq:jamesperiodicitydiff}
    d_r(\tilde{x})=\tilde{y}
\end{equation}
for some 
\[\tilde{x}\in
        E_r^{s-w+N,f-1}(\bbR P_{-w+N}^{\infty}),
    \qquad
    \tilde{y}\in
        E_r^{s-w+N-1,f+r-1}(\bbR P_{-w+N}^{\infty}). \]

Take $N>w$, and put $w'=w-N<0$. Thus, by \cref{prop:BorelandRPAdams} this differential corresponds to a nonzero Borel $C_2$-equivariant Adams differential
\[
    \leftindex^hd_r(x^h)=y^h
\]
for some
\[
    |x^h|=(s,f,w'),
    \qquad
    |y^h|=(s-1,f+r,w').
\]

By \cref{rhobockstein}, $\Ext_{NC}^{*,*,w'}=0$ for $w'<0$. Hence, \cref{genuinevsborel} implies that the
genuine and the Borel comparison is an isomorphism at the relevant degrees starting from the $E_2$-page. In particular, the Borel Adams differential therefore gives a nonzero $C_2$-equivariant genuine Adams differential
\[
    d_r^{C_2}(x')=y'
\]
in the same tridegrees.

Finally, since $w'<0$ and $s\geq0$, the degrees of $x'$ and $y'$ both satisfy
\[
    2w'-s<5.
\]
Therefore, by \cite[Proposition~4.2]{belmontguillouisaksen2021c2}, the Betti realization
\[
    \leftindex^{\bbR}E_r^{s,f,w'}
    \longrightarrow
    \leftindex^{C_2}E_r^{s,f,w'}
\]
is an isomorphism in both degrees.
Naturality therefore gives a nonzero
$\bbR$-motivic differential
\[
    d_r^\bbR(\leftindex^{\bbR}{x'})
        =\leftindex^{\bbR}{y'}
\]
with
\[
    |\leftindex^{\bbR}{x'}|=(s,f,w'),
    \qquad
    |\leftindex^{\bbR}{y'}|=(s-1,f+r,w').
\]

For the exceptional case $(f, r)=(2, 2)$, by \cite{belmontisaksen2020rmotivic, balderramaculverquigley2025motivic}, there is a $d_2$-differential
\[d_2(h_0h_5)= h_0^2h_4^2\]
with source at filtration 2. This concludes the proof.
\end{proof}

\begin{rmk}\label{rmk:Rmot-filtration-zero}
The restriction to positive Adams filtration is
necessary. The filtration-zero part of the $\bbR$-motivic Adams $E_2$-page is $\bbF_2[\rho]$, and every power of $\rho$ is a permanent cycle. Thus no nonzero $\bbR$-motivic Adams differential is supported in filtration zero.
\end{rmk}

\begin{rmk}
    In \cite[Lemma~5.8]{guillouisaksen2016etainverted}, Guillou--Isaksen showed the existence of Adams differentials of any length in the $\eta$-inverted $\bbR$-motivic Adams spectral sequence. This does imply that there are differentials of the same lengths before inverting $\eta$, but does not prescribe the filtrations of the sources except for low dimensional cases. In particular, it does not imply the phenomenon at any filtration. Their proofs are also different in nature.
\end{rmk}

\begingroup
\raggedright
\bibliography{refs}
\bibliographystyle{alpha}
\endgroup

\end{document}